\documentclass{article}
\usepackage{graphicx} 
\usepackage{amsmath, amsthm, amssymb}
\usepackage[left=1in, bottom=1in, right=1in, top=1in]{geometry}
\usepackage{xcolor}
\usepackage[
    colorlinks=true,
    citecolor=blue, 
    linkcolor=red,  
    urlcolor=blue
]{hyperref}
\usepackage[capitalise,noabbrev]{cleveref}
\usepackage{todonotes}
\usepackage{bbm}
\usepackage{enumerate, enumitem}
\usepackage{algorithm}
\usepackage{algpseudocode}
\usepackage{mathtools}
\usepackage{physics}
\usepackage{booktabs}
\usepackage{placeins}
\usepackage{authblk}
\usepackage{setspace}
\usepackage{tikz} 
\usetikzlibrary{calc,arrows.meta,decorations.markings}
\usetikzlibrary{arrows.meta,decorations.pathreplacing}
\usepackage{xcolor}
\usepackage{cleveref}

\definecolor{plantedred}{HTML}{BB3E46}
\definecolor{noiseblue}{HTML}{176BC1}
\newcommand{\E}{\mathbb E}
\renewcommand{\P}{\mathbb P}

\newcommand{\nulll}{{\mathbb Q}}
\newcommand{\nullaux}{\widetilde{\mathbb{Q}}_s}
\newcommand{\nullcond}{{\mathbb Q}_s}
\newcommand{\plant}{{\mathbb P}}
\newcommand{\plantcond}{{\mathbb P}_m}
\newcommand{\plantaux}{\widetilde{\mathbb{P}}_m}
\newcommand{\1}{\mathbf 1}
\newcommand{\Var}{\operatorname{Var}}
\newcommand{\Cov}{\operatorname{Cov}}
\newcommand{\KL}{\operatorname{KL}}

\newtheorem{theorem}{Theorem}[section]
\newtheorem{proposition}{Proposition}
\newtheorem{corollary}{Corollary}[section]
\newtheorem{remark}{Remark}[section]
\newtheorem{lemma}{Lemma}[section]

\newcommand{\casebox}[1]{
    \tikz[baseline=(n.base)]{
        \node[inner sep=3pt] (n) {$#1$};
        \draw (n.south west) -- (n.south east) -- (n.north east);
    }
}

\title{Planted Matchings in Random Hypergraphs}

\author{Leo Villani\thanks{Email: \href{mailto:lv259@cornell.edu}{\texttt{lv259@cornell.edu}}}}
\author{Dana Yang\thanks{Email: \href{mailto:xy374@cornell.edu}{\texttt{xy374@cornell.edu}}}}
\affil{Department of Statistics and Data Science, Cornell University}

\date{}

\begin{document}

\maketitle

\begin{abstract}
This paper studies the $k$-multiway matching problem, where a perfect matching is uniformly planted in a $k$-partite, $k$-uniform Erd\"os-R\'enyi hypergraph, with $n$ vertices per part, and with edge probability $d/n^{k-1}$ ($k\ge 3$). We consider both unweighted graphs and weighted models with different planted and noise edge-weight distributions. We prove that both exact and almost exact recovery can be attained when $d$ is of constant order. We obtain possibility and impossibility conditions of recovery, which in the unweighted model, are nearly matching at the constant level. In the unweighted model, we show that the optimal normalized overlap gradually vanishes as $d\to\infty$. Our analysis reveals a distinctive geometry where the planted matching is separated from every other feasible matching by $\Theta(n)$ edges with high probability, making exact and almost-exact recovery information-theoretically equivalent. We also study two polynomial-time algorithms that achieve recovery for sufficiently small constant $d$. This guarantee matches the information-theoretic threshold scaling in $n$ but falls short at the level of constants, and we discuss a conjectured statistical-computational gap. Furthermore, for the related detection problem, we prove that strong detection is possible for $d=o(\sqrt{n})$ and impossible for $d=\Omega(\sqrt{n})$.
\end{abstract}

\section{Introduction}
\label{sec:introduction}
The \emph{$k$-multiway matching} problem seeks to align elements across $k$ disjoint populations of equal size into $k$-tuples containing exactly one element from each population. Graph-theoretically, this amounts to finding a perfect matching, or $1$-factor, in a $k$-uniform, $k$-partite hypergraph. We study a planted model in which a hidden perfect matching specifies the true groups, while additional random ``noise''-hyperedges create competing assignments.

The resulting inference problem asks when the hidden assignment is uniquely determined, when it can be recovered up to a vanishing fraction of errors, and how the space of feasible assignments is structured when such recovery is information-theoretically impossible.

We consider a model with $n$ vertices in each of the $k$ populations and
include noise hyperedges independently with probability $p_n =d/n^{k-1}$, for a fixed $k \ge 3$ and constant $d>0$. Under this scaling, $d$ is the limiting expected noise degree of each vertex, placing the system in the \emph{sparse} (bounded average degree) regime. We analyze two observational models:
\begin{enumerate}
    \item \textbf{Unweighted Model:} The observer sees only the hypergraph $G$, consisting of the planted perfect matching and the noise hyperedges.
    \item \textbf{Weighted Likelihood Model:} The observer sees $Y=(G, W)$, consisting of $G$ and the edge weights $(W_e)_{e\in E(G)}$. Each observed hyperedge $e \in E(G)$ carries weight $W_e$, drawn independently from $P$ if $e \in M^*$ (planted signal) and from $Q$ if $e \notin M^*$ (noise), with $P \ll Q$.
\end{enumerate}
Understanding recovery in both models amounts to studying the weighted partition function $\mathcal{Z}(Y) = \sum_{M \in \mathcal{M}(G)} w_Y(M)$, where $w_Y(M)$ is the likelihood of $G$-feasible perfect matching $M$ (uniform in the unweighted model), alongside the spatial geometry of the set of feasible matchings.

A defining structural feature of hypergraph matching $(k\ge 3)$ is that small exchanges disappear: for fixed $d$, the planted matching is separated from all other feasible matchings by a linear distance with high probability. Consequently, an estimate with sufficiently small errors can be projected onto the feasible set to recover the planted matching exactly. Hence, \emph{exact recovery} and \emph{almost-exact recovery} become information-theoretically equivalent and an exact-recovery converse yields a positive fraction of errors. Our work is done in the \(k\)-partite setting, but Appendix~\ref{app:unipartite-case}
outlines how the counting and change-of-measure arguments apply to the unipartite model.

We also briefly investigate the related detection problem, which is of independent interest and exhibits significantly different behavior and thresholds.

\subsection{Related Work}
Motivated by multi-frame particle tracking \cite{Chertkov_2010,saxton2008single,feng2011multiple,smal2015quantitative}, the planted matching problem has been studied in the graph setting ($k=2$) in \cite{Chertkov_2010,Semerjian_2020,moharrami2021planted,ding_2021_planted}, and in weighted hypergraph models in \cite{lenka_2022}. In the graph setting ($k=2$), \cite{moharrami2021planted} characterized the behavior of the minimum weight matching (also the maximum likelihood estimator) in a complete bipartite model with exponential edge weights. \cite{Semerjian_2020} used cavity methods to predict recovery thresholds for general edge-weight distributions, including sparse graphs. Subsequently \cite{ding_2021_planted} characterized the information-theoretic threshold for \emph{almost-perfect recovery} (i.e. recovery with vanishing errors). For hypergraphs ($k \ge 3$), the cavity analysis of \cite{lenka_2022} predicts a discontinuous algorithmic recovery transition and a gap between the information-theoretic recovery threshold and the threshold achieved by belief propagation. Our work establishes recovery thresholds in the hypergraph setting for both weighted and unweighted models. Although our model is a natural extension of the planted matching model for $k=2$, the cycle-based arguments for graphs do not extend to hypergraphs, since an alternating circuit in the symmetric-difference hypergraphs may not correspond to a legitimate matching. Instead, we develop a proof strategy that exploits the geometry of the space of feasible matchings, and combine tight precise combinatorial counting with a change-of-measure argument.

Our problem can also be viewed as a planted variant of Shamir's problem, which asks for the threshold for the existence of a perfect matching in a random $k$-uniform hypergraph. \cite{johansson2008factors} established that the threshold is of order $\log n/n^{k-1}$, a result that also follows from the more general expectation-threshold theorems of \cite{frankston2021thresholds,park2024proof}. Kahn \cite{kahn2023asymptotics,kahn2022hitting} subsequently determined the sharp threshold and proved that, with high probability, a perfect matching emerges precisely when the last isolated vertex disappears in the random hypergraph process. In the planted setting, isolated vertices are ruled out by construction, and the natural question becomes when a second perfect matching emerges. Our results show that planting eliminates the logarithmic factor: already at edge probability $O(n^{-(k-1)})$, exponentially many perfect matchings coexist with high probability.

More broadly, the inference of planted substructures in random graphs has been extensively studied. Examples include planted cliques\cite{alon1998finding}, planted coloring\cite{kuvcera1977expected}, planted dense subgraphs\cite{arias2014community,hajek2017information}, stochastic block model\cite{abbe2018community} among many others. Related questions have been studied for dense communities in hypergraphs, including analysis of the detection problem\cite{dhawan2025detection} and recovery problem\cite{liang2021information,luo2022tensor,fu2026low}. More recently, researchers have investigated sparse structures (with bounded degree) planted in Erd\"os-R\'enyi graphs , including trees\cite{massoulie2019planting}, $k$-factor graphs\cite{gaudio2026phase} and cycles\cite{gaudio2026finding}. Our paper extends this line of work to planted multiway matching in hypergraphs. Our analysis reveals a distinctive solution space geometry where each typical solution is linear-in-$n$ separated from all other solutions. This highly nonconvex and fragmented solution space may also underlie the conjectured statistical-computational gap in our model.

The shape of the optimal error curve can behave significantly differently across these planted models. For suitable families of sufficiently dense planted subgraphs, the optimal recovery error exhibits an all-or-nothing phase transition, jumping from $0$ to $1$ at a critical first-moment threshold\cite{mossel2023}. 
Related phenomena also arise in sparse linear regression and sparse tensor PCA\cite{reeves2019all,niles2020all}. Weighted graph models are also shown to exhibit all-or-nothing behavior, but at an exponential scale \cite{hou2026recovery}.
\cite{lee2025fundamental} extend this picture to recovery curves that are discontinuous and behave like step functions, when the planted subgraph is dense enough and unbalanced. A more gradual change in recoverability has been observed for some sparse planted subgraphs. In particular, \cite{gaudio2026phase} established an all-something-nothing phase diagram for planted $k$-factor graphs, where the optimal overlap only vanishes when the average noise degree diverges. Our hypergraph model exhibits a similar phenomenon with a nontrivial partial-recovery regime and a gradual transition from partial recovery to impossibility of recovery.

A related line of work studies geometric planted matchings, where the observations consist of geometric coordinates of a set of points, and one or more noisy permuted copies\cite{kunisky2021strong,wang2022random,schwengber2026geometric,wee2026geometric}. These models and their analysis feature edge dependence and local geometry, which are not present in our model.

For the related detection problem of testing between the planted matching model and the null model with only noisy edges, for $k=2$, \cite{berry2026} establish a detection threshold of order $\sqrt{n}$ in the average noise edge degree. \cite{wee2025cluster} obtain precise testing thresholds at this scale and show that signed-wedge counts attain the optimal limiting error. We study the testing problem for $k$-partite, $k$-uniform hypergraphs and establish the same $\sqrt{n}$ scale for the testing threshold. Our proof is heavily influenced by the arguments in \cite{berry2026}, and our degree statistic is closely related to the signed wedge counts used by \cite{wee2025cluster}.

The paper is organized as follows. We introduce the model, notation and main results
in the remainder of this introduction. Section~\ref{sec:warmup}
develops the combinatorial counting that yields the recovery bounds.
A surprisingly powerful \emph{change-of-measure} trick in
Section~\ref{sec:converse} yields the converse bounds, which
Section~\ref{sec:typical} sharpens using degree statistics. Section~\ref{sec:partial_inf} studies the MMSE curve
and the vanishing-overlap regime. Section~\ref{sec:algs} presents
efficient recovery algorithms and a heuristic belief-propagation
threshold. Section~\ref{sec:detection} establishes the detection
threshold, and Section~\ref{sec:conclusion} discusses open questions.

\subsection{Observation Models}
Let $V_1,\ldots,V_k$ be disjoint vertex sets of size $n$, and write $\mathcal{E}_n := V_1 \times \cdots \times V_k$, $N := |\mathcal{E}_n| = n^k$. Let $\mathcal{M}_n$ be the family of perfect matchings on these parts, with $B_n:= |\mathcal{M}_n| = (n!)^{k-1}$. Choose $M^*$ uniformly from $\mathcal M_n$. The observed hypergraph $G$ includes every edge of $M^*$ and independently each edge of $\mathcal{E}_n \setminus M^*$ with probability $p_n=d/n^{k-1}$. We take $k\ge 3$ fixed. Unless stated otherwise, $d_n = d >0$ is also fixed; the diverging-degree results explicitly allow $d_n \to \infty$. The \emph{unweighted model} observes only $G$.

In the \emph{weighted model}, each present edge has a weight $W_e$. Conditional on $(M^*, G)$ the weights are independent, with law $P$ for $e\in M^*$ and law $Q$ for $e\in E(G)\setminus M^*$. We observe $Y = (G,(W_e)_{e \in E(G)})$. We assume $P \ll Q$ and write
\[
L:= \frac{dP}{dQ}, \quad B(P,Q) := \E_Q \sqrt{L(W)}, \quad \Delta:= D_{\KL}(P \parallel Q) = \E_P \log L(W).
\]
The weight laws are fixed as $n\to\infty$. When $P=Q$, the weights carry no information about the plant and the weighted model reduces to the unweighted problem.

\begin{figure}[htbp]
    \centering
    \begin{tikzpicture}[
    x=1cm,y=1cm,
    vertex/.style={circle,fill=black,inner sep=2.1pt},
    planted/.style={red!75!black,line width=1.8pt},
    noise/.style={blue!70!black,line width=1.0pt},
    every node/.style={font=\small},
    line cap=round
]

\foreach \j/\x/\label in {1/0/1,2/2.4/2,3/7.2/{k-1},4/9.6/k} {
    \node at (\x,0.75) {$V_{\label}$};
    \foreach \i/\y in {1/0,2/-1,3/-2,4/-4,5/-5}
        \coordinate (v\j\i) at (\x,\y);
}
\node at (4.8,0.75) {$\cdots$};

\draw[planted] (v11)--(v21)--(v31)--(v41);
\draw[planted] (v12)--(v22)--(v32)--(v42);
\draw[planted] (v13)--(v23)--(v33)--(v43);
\draw[planted] (v14)--(v24)--(v34)--(v44);
\draw[planted] (v15)--(v25)--(v35)--(v45);

\draw[noise]
    (v12) -- (v23) -- (v32) -- (v43);
\draw[noise,preaction={draw=white,line width=3.4pt,solid}]
    (v13) -- (v22) -- (v33) -- (v42);

\foreach \j in {1,2,3,4}
    \foreach \i in {1,2,3,4,5}
        \node[vertex] at (v\j\i) {};

\foreach \label/\y in {1/0,2/-1,3/-2,{n-1}/-4,n/-5}
    \node[left,text=black!65] at (-0.35,\y) {$\label$};
\node[text=black!55] at (-0.55,-3) {$\vdots$};
\node[text=black!55] at (4.8,-3) {$\ddots$};

\end{tikzpicture}
    \caption{A $k$-partite hypergraph with $n$ vertices in each part. The bold red edges are planted and the solid blue edges are noise.}
\end{figure}
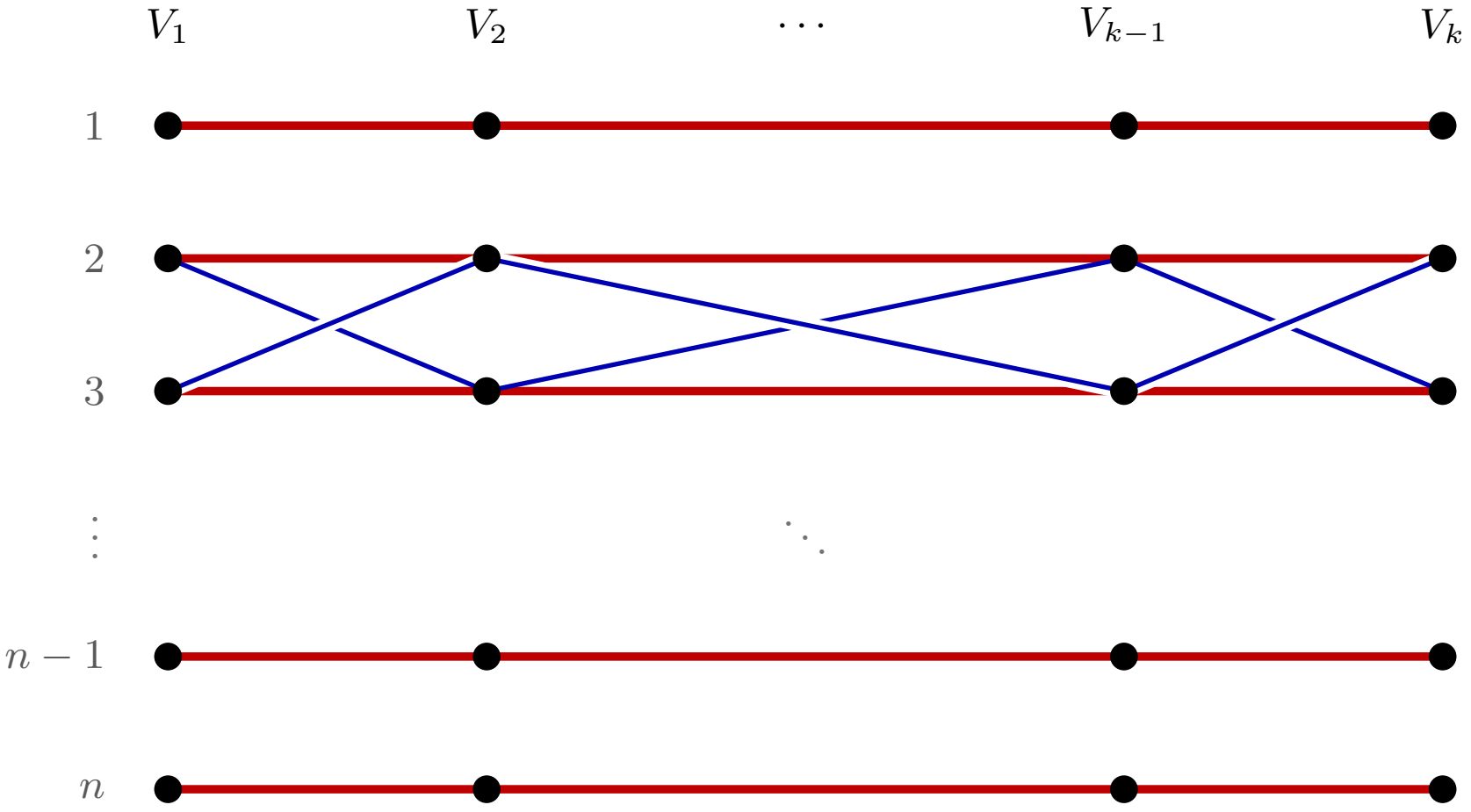

\subsection{Recovery Criteria and posterior distributions}
Write
\[
\mathcal M(G):=\{M\in\mathcal M_n:M\subseteq E(G)\},
\quad Z(G):=|\mathcal M(G)|.
\]
For edge sets $A,A' \subseteq \mathcal{E}_n$, define $\rho(A,A'):= \frac{1}{2}|A\triangle A'|$. For two sets of $n$ edges, $\rho(A,A') = n - |A\cap A'|$. A hard estimator returns a set $\widehat{M}$ of $n$ edges, and need not be a feasible matching. It achieves \emph{exact recovery} if $\Pr(\widehat M=M^*)\to1$, and \emph{almost-exact recovery} if
$\rho(\widehat M,M^*)/n\to0$ in probability. Its input is $G$ in the unweighted model and $Y$ in the weighted one. Estimators may be randomized but we will be able to simply condition this out. 

For soft estimation, let $X = (\1_{\{e\in M^*\}})_{e \in \mathcal{E}_n}$. For either observation $\mathcal{O} = G$ or $\mathcal{O} = Y$, define 
\begin{equation}
    \operatorname{MMSE}_n(\mathcal O)
    :=\frac1n\inf_{\widehat x}
      \mathbb E\|X-\widehat x(\mathcal O)\|_2^2
    =1-\frac1n\mathbb E\sum_{e\in\mathcal E_n}
       \pi_e(\mathcal O)^2,
    \label{eq:mmse-definition}
\end{equation}
where $\pi_e(\mathcal O):=\Pr\{e\in M^*\mid\mathcal O\}$ and the infimum
is over real-valued vector estimators. This normalization gives the $0$-estimator risk $1$. When the observation model is clear, we write simply $\operatorname{MMSE}_n$.
Under the uniform planted prior, the unweighted posterior is uniform on $\mathcal{M}(G)$. For $M \in \mathcal{M}(G)$, the weighted posterior is 
\begin{equation}
    \Pr\{M^*=M\mid Y\}
    =\frac{w_Y(M)}{\mathcal Z(Y)},\quad
    w_Y(M):=\prod_{e\in M}L(W_e),\quad
    \mathcal Z(Y):=\sum_{M\in\mathcal M(G)}w_Y(M).
    \label{eq:weighted-posterior-main}
\end{equation}
The posterior is zero for $M\notin\mathcal M(G)$. Thus $Z(G)$ counts
feasible matchings, while $\mathcal Z(Y)$ sums their
likelihood weights. If $M'$ is an independent posterior sample
conditional on the observation, then
\begin{equation}
    \operatorname{MMSE}_n
    =\mathbb E\frac{\rho(M',M^*)}{n}.
    \label{eq:posterior-mmse-main}
\end{equation}

\subsection{Main results}
Our main results establish sufficient and necessary conditions for exact and almost-exact recovery under both the unweighted and weighted models, with almost matching thresholds in the unweighted case. We also characterize the regime where partial recovery is possible.

\begin{theorem}[Recovery in unweighted model]\label{thm:main_unweighted}
In the unweighted model, there exist positive constants $d_{\mathrm{uw}}^-(k)$ and $d_{\mathrm{uw}}^+(k)$ only depending on $k$, such that
\begin{enumerate}
\item If $d<d_{\mathrm{uw}}^-(k)$, the maximum likelihood estimator achieves exact recovery (hence it also achieves almost-exact recovery):
\[
\mathbb{P} \left(\widehat{M}_{\mathrm{MLE}}=M^*\right)\to 1\quad \text{as }n\to\infty.
\]
\item If $d>d_{\mathrm{uw}}^+(k)$, almost-exact recovery is information-theoretically impossible (hence exact recovery is also impossible). That is, there exists $\epsilon>0$ such that
\[
\sup_{\widehat{M}} \mathbb{P}\left(\rho\left(\widehat{M}, M^*\right)\le \epsilon n\right)\to 0\quad\text{as }n\to\infty.
\]
\item For every fixed $d$, partial recovery is possible: $\limsup_{n\to\infty} \mathrm{MMSE}_n<1$. Conversely, if $d\to\infty$, then $\mathrm{MMSE}_n\to 1$ and partial recovery is impossible.
\end{enumerate}
\end{theorem}

The exact forms of the constants $d_{\mathrm{uw}}^-(k)$ and $d_{\mathrm{uw}}^+(k)$ in Theorem~\ref{thm:main_unweighted} will be given in Sections~\ref{sec:degree-recovery}
and~\ref{sec:edge-degree-converse}, respectively. The former bounds the number of competing matchings conditional on vertex degrees, and the latter uses degree statistics to sharpen a change-of-measure argument. These two constants almost match as $k$ grows. As we will show in Appendix~\ref{app:degree-converse-gap}, as $k\to\infty$,
\[
d_{\mathrm{uw}}^{\pm}(k) = e^{k-1}- \frac{1}{2}+O\left(ke^{-(k-1)}\right).
\]
In fact, 
\[
d_{\mathrm{uw}}^{+}(k)-d_{\mathrm{uw}}^{-}(k)
\le (1+o(1))\,\frac{k(k-1)}{2}\,e^{-2(k-1)}.
\]
In other words, the recovery scale grows exponentially in $k$, while the unresolved interval between our sufficient and necessary conditions shrinks exponentially in width. Table~\ref{tab:statistical-bounds} shows how quickly the gap disappears with $k$. \begin{table}[htbp]
\centering
\small
\setlength{\tabcolsep}{9pt}
\renewcommand{\arraystretch}{1.15}
\begin{tabular}{@{}crrr@{}}
\toprule
$k$ & $d_{\mathrm{uw}}^{-}(k)$ & $d_{\mathrm{uw}}^{+}(k)$
    & Remaining gap \\
\midrule
3 &   6.658493 &   6.730606 & 0.072113 \\
4 &  19.514501 &  19.526200 & 0.011698 \\
5 &  54.071729 &  54.073783 & 0.002054 \\
6 & 147.902542 & 147.902914 & 0.000372 \\
\bottomrule
\end{tabular}
\caption{Information-theoretic bounds for the unweighted model.
Exact recovery is possible for $d<d_{\mathrm{uw}}^{-}(k)$,
and almost-exact recovery is impossible for $d>d_{\mathrm{uw}}^{+}(k)$.
The last column gives the difference between the two endpoints,
computed before rounding.}
\label{tab:statistical-bounds}
\end{table}

The partial-recovery result in Theorem~\ref{thm:main_unweighted} has a simple explanation: for finite $d$ there is a constant proportion of degree-one vertices, revealing a constant fraction of planted hyperedges, detailed proof in Section \ref{sec:isolation-fixed}. The converse showing that every estimator has vanishing overlap with the planted matching when $d\to\infty$ is proven in Section \ref{sec:large_d}.

\begin{figure}
\centering
\begin{tikzpicture}[x=1cm,y=1cm,>=Stealth,font=\small]
  \definecolor{easygreen}{RGB}{35,135,80}
  \definecolor{gapyellow}{RGB}{205,160,35}
  \definecolor{partialred}{RGB}{185,55,55}
  \definecolor{overlapred}{RGB}{100,20,37}

  \draw[easygreen,line width=2pt] (0,0) -- (4,0);
  \draw[gapyellow,line width=2pt] (4,0) -- (7.9,0);
  \draw[partialred,line width=2pt] (7.9,0) -- (11.45,0);
  \draw[overlapred,line width=2pt,->] (11.45,0) -- (13.15,0);
  \node[right] at (13.15,0) {$d$};

  \foreach \x/\lab in {1.25/{\log k},4/{k},7.9/{e^{k-1}},11.45/{d\to\infty}}{
    \draw (\x,-.10) -- (\x,.10);
    \node[below=4pt] at (\x,0) {$\lab$};
  }
  \node[above=5pt] at (1.25,0) {P};
  \node[above=5pt] at (4,0) {GE};
  \node[above=5pt] at (5.95,0) {CH};
  \node[above=5pt] at (9.65,0) {PR};

  \draw[decorate,decoration={brace,amplitude=4pt}]
    (0,.65) -- (7.9,.65) node[midway,above=5pt] {ER};
  \node[above=5pt] at (12.3,0) {VO};
\end{tikzpicture}
\caption{Recovery in the unweighted model. The first three ticks mark
large-$k$ scales, with $n\to\infty$ first. ER denotes exact recovery,
P peeling, GE Gaussian elimination, and CH conjectured computational
hardness. In red, only partial recovery (PR) is possible at fixed $d$.
The final tick marks vanishing normalized overlap (VO) for fixed $k$
as $d=d_n\to\infty$.}
\label{fig:recovery-phase-diagram}
\end{figure}
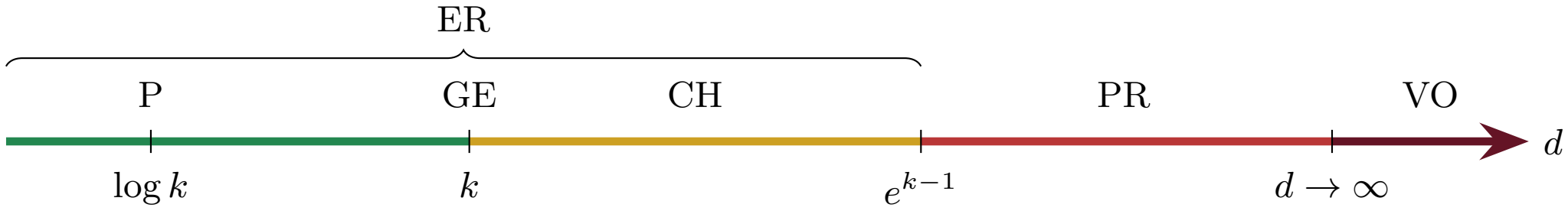

Together, the results in Theorem~\ref{thm:main_unweighted} give the all-something-nothing phase diagram for information-theoretic recovery depicted in Figure~\ref{fig:recovery-phase-diagram}, where the transition between the ``all" and ``something" regimes lies in the vanishing interval between the two constants $d_{\mathrm{uw}}^-(k)$ and $d_{\mathrm{uw}}^+(k)$.

We establish similar results for weighted graphs with general edge weight distributions.
\begin{theorem}[Recovery in weighted model]\label{thm:main_weighted}
Under the weighted model, there exists positive constants $d_\mathrm{wt}^-(k,B)$ that only depends on $k$ and $B(P,Q)$, and $d_\mathrm{wt}^+(k, \Delta)$ that only depends on $k$ and $D_{\mathrm{KL}}(P \parallel Q)$, such that
\begin{enumerate}
\item If $d<d_\mathrm{wt}^-(k,B)$, the maximum likelihood estimator achieves exact recovery:
\[
\mathbb{P} \left(\widehat{M}_{\mathrm{MLE}}=M^*\right)\to 1\quad \text{as }n\to\infty.
\]
\item If $d>d_\mathrm{wt}^+(k,\Delta)$, almost-exact recovery is information-theoretically impossible (hence exact recovery is also impossible). That is, there exists $\epsilon>0$ such that
\[
\sup_{\widehat{M}} \mathbb{P}\left(\rho\left(\widehat{M}, M^*\right)\le \epsilon n\right)\to 0\quad\text{as }n\to\infty.
\]
\item For every fixed $d$, partial recovery is possible: $\limsup_{n\to\infty} \mathrm{MMSE}_n<1$. 
\end{enumerate}
\end{theorem}

The definitions of the constants $d_\mathrm{wt}^-(k,B)$ and $d_\mathrm{wt}^+(k,\Delta)$ will be given in Sections~\ref{sec:weighted-recovery}
and~\ref{sec:edge-degree-converse}, respectively. 

Finding a perfect matching in a $k$-partite, $k$-uniform hypergraph is NP-hard in the worst case\cite{karp1972reducibility}. Therefore the next natural question is to study the performance of efficient algorithms. In Section \ref{sec:algs}, we analyze two algorithms: a peeling algorithm that iteratively removes hyperedges forced by degree-one vertices, and an incidence matrix algorithm that returns an estimator by solving a linear system of equations.

\begin{theorem}[Computationally efficient recovery algorithms]\label{thm:efficient}
Under both the weighted and unweighted models,
\begin{enumerate}
\item There exists a constant $d_{\mathrm{peel}}(k)$ depending only on $k$, such that if $d<d_{\mathrm{peel}}(k)$, the peeling algorithm achieves exact recovery.
\item If $d<(k-1)/4$, the incidence matrix algorithm achieves exact recovery.
\end{enumerate}
Both algorithms run in polynomial time.
\end{theorem}
The constant $d_{\mathrm{peel}}(k)$ will be defined in Section \ref{sec:peeling} and scales like $\log k$ for large $k$. For fixed $k$, both algorithms achieve exact recovery on the scale where the noise edge probability behaves like $n^{-(k-1)}$. In other words, they are $n$-rate-optimal in view of the information-theoretic thresholds. We conjecture that a statistical-computational gap persists at the level of constants, and that the information-theoretically optimal constant cannot be attained by polynomial time algorithms. Figure~\ref{fig:recovery-phase-diagram} depicts the statistical/computational phase diagram for the recovery problem.

Finally, we study the related testing problem between the planted model and the null model for unweighted hypergraphs, and characterize the sharp rate for detection. Let $\mathbb{P}_m$ be the planted distribution conditioned on $m$ noise edges; let $\mathbb{Q}_s$ be the uniform unplanted(null) distribution on hypergraphs with $s=n+m$ edges. For a statistical test between two distributions, saying it achieves strong detection means that it can distinguish the two distributions with both type I and type II error probability tending to zero.

\begin{theorem}\label{thm:detection}
Let $d=m/n$. We have
\begin{enumerate}
\item If $d=o(\sqrt{n})$, then
\[
d_{\mathrm{TV}}(\mathbb{P}_m, \mathbb{Q}_s)\to 1,
\]
and strong detection can be achieved with a polynomial-time algorithm.
\item If $d=\Omega(\sqrt{n})$, strong detection is impossible:
\[
\limsup_{n\to\infty} d_{\mathrm{TV}}(\mathbb{P}_m, \mathbb{Q}_s) <1.
\]
Furthermore, if $d=\omega(\sqrt{n})$, then
\[
d_{\mathrm{TV}}(\mathbb{P}_m, \mathbb{Q}_s)\to 0.
\]
\end{enumerate}
\end{theorem}

Theorem~\ref{thm:detection} identifies $\sqrt{n}$ as the sharp scale for strong detection. The $\sqrt{n}$ scaling of the noise degree agrees with the rate of detection in the planted matching model (i.e. $k=2$) established in \cite{wee2025cluster,berry2026}. Our proof uses degree-fluctuation tests and likelihood-ratio second moment bounds similar to those in \cite{berry2026}, and our degree statistic is closely related to the signed wedge counts used by \cite{wee2025cluster}. The full proof of Theorem~\ref{thm:detection} is given in Section \ref{sec:detection}.

\section{Recovery bounds and linear isolation}
\label{sec:warmup}

We begin by establishing linear isolation at every fixed noise degree identifying a key structural distinction between $k=2$ and $k\ge3$. We then derive sufficient recovery bounds by counting alternatives, first only looking at the number of noise edges and then also the vertex degrees. We also give the associated weighted recovery bounds.

Let $Z_t(G):=|\{M\in\mathcal M(G):\rho(M,M^*)=t\}|$ be the number of feasible matchings sharing $n-t$ edges with the planted matching $M^*$. Choosing $t$ planted hyperedges to replace and rematching their endpoints via $k-1$ permutation tuples yields the following upper bound on $\mathbb{E}Z_t(G)$:
\[
A_t := \binom nt (t!)^{k-1} \left(\frac{d}{n^{k-1}}\right)^t.
\]
For $k\ge3$, at most $t^{2-k}$ fraction of permutation tuples retain planted hyperedges, giving $(1-t^{2-k})A_t \le \mathbb E Z_t \le A_t$. Thus $\mathbb E Z_t \sim A_t$ as $t\to\infty$. 

\subsection{Linear isolation at every fixed noise degree}
\label{sec:isolation-fixed}
A defining feature of $k\ge3$ is that small local exchanges disappear in probability at any fixed noise degree $d > 0$. For a fixed exchange size $t \ge 2$, 
\[
\mathbb E Z_t = \Theta_{k,t}\!\left(d^t n^{-(k-2)t}\right) = o(1).
\]
In contrast, for unweighted graphs ($k=2$), two-edge exchanges appear with limiting probability $1-e^{-d^2/2}>0$. If $d$ is allowed to grow with $n$, the order-one first-moment scale for fixed-size exchanges is $d\asymp n^{k-2}$, equivalently $p_n\asymp1/n$.

To control exchanges whose sizes grow with $n$, choose $\beta \in (0,1)$ such that $r := d\beta^{k-2} < 1$. For $2 \le t < \lfloor\beta n\rfloor$, the ratio between successive bounds satisfies
\[
\frac{A_{t+1}}{A_t} = \frac{d(n-t)(t+1)^{k-2}}{n^{k-1}} \le r < 1.
\]
Summing this geometric decay bounds the existence of small alternative matchings:
\[
\Pr\!\left\{\exists M\in\mathcal M(G): 0 < \rho(M,M^*) \le \beta n\right\} \le \sum_{t=2}^{\lfloor\beta n\rfloor} A_t \le \frac{A_2}{1-r} = O_{k,d}\!\left(n^{-2(k-2)}\right) = o(1).
\]
Thus, for every fixed $d>0$, $M^*$ is isolated in a Hamming-ball of radius $\beta n$ with high probability. This structural property depends only on graph topology and holds in both the unweighted and weighted models.

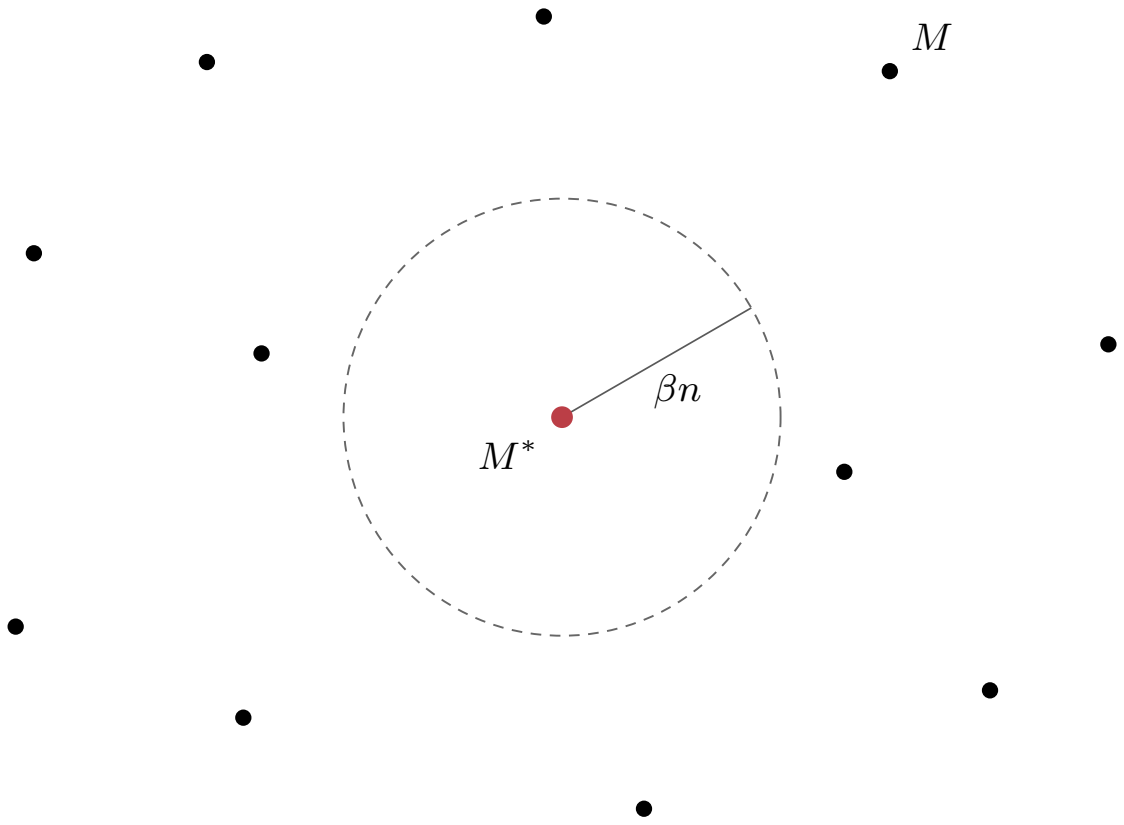
\begin{figure}[htbp]
    \centering
    \resizebox{0.45\linewidth}{!}{\begin{tikzpicture}[
    x=1.5cm,y=1.5cm,
    font=\small,
    matching/.style={circle,fill=black,inner sep=1.35pt}
]

\draw[black!60,line width=.45pt,dash pattern=on 2.5pt off 2pt]
        (0,0) circle[radius=1.2];
    \draw[black!65,line width=.4pt]
        (0,0) -- (30:1.2)
        node[pos=.61,below=2pt,text=black] {$\beta n$};
    \node[
        matching,
        fill=plantedred,
        inner sep=1.8pt,
        label=below left:$M^*$
    ] at (0,0) {};

    \foreach \x/\y in {
        -2.90/.90, -1.95/1.95, -.10/2.20, 1.80/1.90,
        3.00/.40, 2.35/-1.50, .45/-2.15, -1.75/-1.65,
        -3.00/-1.15, -1.65/.35, 1.55/-.30
    } {\node[matching] at (\x,\y) {};}
    \node[above right=2pt] at (1.80,1.90) {$M$};

\end{tikzpicture}}
    \caption{Linear isolation of the planted matching. With high
    probability, every other feasible matching (black) lies outside
    the ball of radius \(\beta n\) around \(M^*\) (red).}
    \label{fig:linear-isolation}
\end{figure}

\subsection{An elementary sufficient recovery bound}
\label{sec:elementary-recovery}
To rule out competing matchings at linear distances $t/n=\alpha\in[\beta,1]$, Stirling's formula gives
\[
\log\mathbb E Z_t
=\log A_t+o(1)
=n\varphi_{k,d}(\alpha)+O_k(\log n),
\]
where
\[
\varphi_{k,d}(\alpha)
=\alpha\log d+(k-2)\alpha\log\alpha
-(1-\alpha)\log(1-\alpha)-(k-1)\alpha,
\]
with $0\log0=0$.
This exponent is negative for every $\alpha>0$ when
\[
d<d_{\mathrm{FM}}(k)
:=\frac{1}{\alpha_k^{k-2}(1-\alpha_k)},
\quad
1-\alpha_k=e^{-(k-1)\alpha_k},\quad \alpha_k\in(0,1).
\]
Combining this linear-scale bound with the small-exchange isolation proves that $M^*$ is the unique feasible matching in $G$ with high probability whenever $d < d_{\mathrm{FM}}(k)$.

As we tighten this threshold in subsequent sections, $k=3$ serves as a concrete baseline to measure progress: here $d_{\mathrm{FM}}(3) \approx 6.17655$, with asymptotic scaling $d_{\mathrm{FM}}(k) \sim e^{k-1}$ as $k \to \infty$ (see Appendix~\ref{app:first-moment-threshold}). Note that positivity of $\varphi_{k,d}(\alpha)$ for $d > d_{\mathrm{FM}}(k)$ indicates an exponential abundance of candidate matchings in expectation, but does not by itself establish their existence.

\subsection{Conditioning on the number of noise edges}
\label{sec:conditional-recovery}

The unconditional first moment can be inflated by graphs with
atypically many noise edges. To sharpen the recovery bound, we
condition on their number $m$. Recall, $N=n^k$ and let
$\plantcond,\E_m$ denote the planted law and expectation
conditional on this count. Given $M^*$ and $m$, the noise edges
form a uniformly chosen $m$-subset of the $N-n$ nonplanted
hyperedges. Since
\[
m\sim\operatorname{Bin}(N-n,p_n),
\quad
\mathbb E m=dn+o(n),
\quad
\operatorname{Var}(m)=O(n),
\]
Chebyshev's inequality gives
$m/n\xrightarrow{\mathbb P}d$.

A candidate requiring $t$ specified noise hyperedges is now
present with probability $(m)_t/(N-n)_t$, rather than $p_n^t$.
Consequently,
\[
\E_m Z_t
\le A_{t,m}
:=\binom nt(t!)^{k-1}\frac{(m)_t}{(N-n)_t},
\]
where $(a)_t=a(a-1)\cdots(a-t+1)$, and the bound is zero
for $t>m$. If $m/n\to d>1$ and $t/n\to\alpha\in(0,1]$,
Stirling's formula gives
\[
\frac1n\log A_{t,m}
=\psi_{k,d}(\alpha)+o(1),
\]
where
\[
\psi_{k,d}(\alpha)
:=\varphi_{k,d}(\alpha)
+\int_0^\alpha\log(1-x/d)\,dx.
\]
The correction is strictly negative for $\alpha>0$:
each required noise edge depletes the fixed pool of available
edges. Conditioning therefore excludes alternatives beyond
the elementary recovery bound. Define
\[
d_{\mathrm{cond}}(k)
:=\inf\left\{
d>1:\ \psi_{k,d}(\alpha)\ge0
\text{ for some }\alpha\in(0,1]
\right\}.
\]
Fix \(1<d<d_{\mathrm{cond}}(k)\), and choose \(\beta>0\) as in
Section~\ref{sec:isolation-fixed}. Since \(\psi_{k,d}\) is strictly negative on the compact interval \([\beta,1]\), the uniform estimate in Appendix~\ref{app:log-refine} gives constants \(c,\eta>0\) such
that, for all sufficiently large \(n\), $A_{t,m}\le e^{-cn}$ whenever $|m/n-d|\le\eta$ and $\beta n\le t\le n$. Let \(E_n\) be the event that there is a feasible matching at distance
at least \(\beta n\) from \(M^*\). Summing the conditional first
moments over \(t\) and averaging over \(m\) gives
\[
 \P(E_n)
 \le \P(|m/n-d|>\eta)
   +\sup_{m:\,|m/n-d|\le\eta}\plantcond(E_n)
 \le \P(|m/n-d|>\eta)+ne^{-cn}=o(1).
\]
Section~\ref{sec:isolation-fixed} already rules out smaller exchanges
in the original model. Together with the elementary bound for
\(d\le1\), this proves exact recovery for \(d<d_{\mathrm{cond}}(k)\). For \(k=3\), this improves the sufficient recovery bound from \(d_{\mathrm{FM}}(3)\approx6.17655\) to \(d_{\mathrm{cond}}(3)\approx6.57457\); see Appendix~\ref{app:log-refine} for the calculation.

\subsection{Refinement using vertex degrees}
\label{sec:degree-recovery}
Conditioning on $m$, the number of noise edges, controls the expected count. We now also incorporate their distribution among vertices. The driving idea is that replacing a planted edge requires choosing a \emph{noise stub} at each of its vertices; these choices must then align to form valid hyperedges.

Label the planted edges by \(i\in[n]\), and let \(D_{ij}\) be the
noise degree of the vertex of planted edge \(i\) in \(V_j\).
Then \(w_i:=\prod_{j=1}^k D_{ij}\) counts the ways to choose one
noise stub at each vertex of planted edge \(i\). Hence
\[
e_t(w):=\sum_{\substack{S\subseteq[n]\\|S|=t}}\prod_{i\in S}w_i
\]
counts the possible stub selections associated with replacing
\(t\) planted edges.

For the calculation, work under \(\plantaux\), where the \(m\) noise
edges are sampled independently and uniformly with replacement.
Conditional on the degrees, the stubs in the first part are matched
to those in each other part by $k-1$ independent uniform bijections. A prescribed selection of $t$ stubs in each part aligns with probability
$(t!/(m)_t)^{k-1}$. Every feasible matching replacing exactly \(t\) planted edges gives
at least one aligned stub selection. Thus
\[
\widetilde{\E}_m[Z_t\mid(D_{ij})]
\le \left(\frac{t!}{(m)_t}\right)^{k-1}e_t(w).
\]
Using the generating-function bound
\(e_t(w)\le z^{-t}\prod_{i=1}^n(1+zw_i)\), valid for every \(z>0\),
gives
\[
    \frac{1}{n}\log\widetilde{\mathbb E}_m[Z_t\mid(D_{i,j})]
    \le \frac{k-1}{n}\log\frac{t!}{(m)_t}
    -\frac tn\log z
    +\frac1n\sum_{i=1}^n\log(1+zw_i).
\]
Let $X_1,\ldots,X_k$ be independent
$\operatorname{Pois}(d)$ variables and put
$W=\prod_{j=1}^kX_j$. When $m/n\to d$, the degree weights
satisfy
\[
\frac1n\sum_{i=1}^n\log(1+zw_i)
\xrightarrow{\plantaux}
\mathbb E\log(1+zW).
\]
For \(d>1\) and \(\alpha=t/n\), choosing
\(z=(\alpha/(d-\alpha))^{k-1}\) and applying Stirling's formula gives
\[
\frac1n\log\widetilde{\mathbb E}_m[Z_t\mid(D_{ij})]
\le U_{k,d}(\alpha)+o_{\plantaux}(1),
\]
where
\begin{equation}
U_{k,d}(\alpha)
:=(k-1)d\log\left(1-\frac{\alpha}{d}\right)
+\mathbb E\log\left[
1+W\left(\frac{\alpha}{d-\alpha}\right)^{k-1}
\right].
\label{eq:degree-rate-function}
\end{equation}
Appendix~\ref{app:degree-recovery} proves the empirical convergence
and shows that the error is uniform for \(\alpha\in[\beta,1]\) for
every fixed \(\beta>0\). Suppose \(U_{k,d}(\alpha)<0\) for every \(\alpha\in(0,1]\), and
choose \(\beta>0\) as in Section~\ref{sec:isolation-fixed}. By continuity, \(U_{k,d}\) has a strictly negative maximum on
\([\beta,1]\). Thus, with \(\plantaux\)-probability tending to one
over the degrees, all conditional first moments with
\(\beta n\le t\le n\) are at most \(e^{-cn}\) for some \(c>0\).
On this event, summing over \(t\) bounds the conditional probability
of any such alternative by \(ne^{-cn}\).

Lemma~\ref{lem:simplicity} transfers this high-probability conclusion
to \(\plantcond\). Removing the conditioning on \(m\) as in
Section~\ref{sec:conditional-recovery} rules out exchanges of size
at least \(\beta n\) in the original model. The isolation estimate
of Section~\ref{sec:isolation-fixed} rules out smaller exchanges.
Hence \(\mathbb P\{Z(G)=1\}\to1\). Together with the elementary bound for \(d\le1\), this proves
the possibility direction of Theorem~\ref{thm:main_unweighted}
with
\[
d_{\mathrm{uw}}^-(k)
:=\inf\left\{
d>1:\ U_{k,d}(\alpha)\ge0
\text{ for some }\alpha\in(0,1]
\right\}.
\]

\subsection{Weighted recovery bounds}
\label{sec:weighted-recovery}
Let \(\widetilde Z_t\) count the feasible matchings \(M\) that
replace exactly \(t\) planted edges and satisfy
\(w_Y(M)\ge w_Y(M^*)\). Applying a likelihood-ratio bound (Appendix~\ref{app:first-moment-threshold}) introduces a factor of $B(P,Q)^{2t}$ to each $t$-exchange expectation. Thus the unconditional first-moment bound holds with effective
noise parameter \(\lambda:=dB(P,Q)^2\):
\[
\E \widetilde Z_t \le A_t(\lambda) := \binom nt (t!)^{k-1} \left(\frac{\lambda}{n^{k-1}}\right)^t.
\]
Applying the small-scale ratio bound ($r_\lambda = \lambda\beta^{k-2} < 1$) and the linear-scale rate function $\varphi_{k,\lambda}(\alpha)$ directly to $A_t(\lambda)$ establishes that the maximum-likelihood estimator recovers $M^*$ exactly whenever
\[
dB^2(P,Q) < d_{\mathrm{FM}}(k).
\]
This proves the possibility direction of
Theorem~\ref{thm:main_weighted} with
\[
d_{\mathrm{wt}}^-(k,B):=\frac{d_{\mathrm{FM}}(k)}{B^2},
\quad B=B(P,Q).
\] 
The same likelihood-ratio bound applies to the refinements
in Sections~\ref{sec:conditional-recovery}
and~\ref{sec:degree-recovery}, since their conditioning
involves only the graph. Their weighted counterparts
therefore have exponents
\[
\psi_{k,d}(\alpha)+2\alpha\log B(P,Q),
\quad
U_{k,d}(\alpha)+2\alpha\log B(P,Q),
\]
respectively. For fixed $d>1$ and $B(P,Q)>0$, strict
negativity of either exponent for every $\alpha\in(0,1]$
is sufficient for exact recovery by maximum likelihood,
with small exchanges handled as above.

\section{Converse bounds via change of measure}
\label{sec:converse}

We now derive converse bounds by controlling the posterior
probability of the planted matching. In the unweighted model,
the posterior is uniform over feasible matchings, so it
suffices to show that their number is large. We first develop the change of measure technique, also called the ``planted trick''~\cite{mossel2023}, behind the converse argument;
the same identity will later apply to likelihood-weighted matching counts.

We begin by conditioning on the number $m$ of
noise edges, using the model introduced in
Section~\ref{sec:conditional-recovery}.

\subsection{The planted trick}
\label{sec:planting-trick}

Write $N=n^k$, $s=n+m$, and $B_n=(n!)^{k-1}$.
Let $\nullcond$ denote the uniform law on hypergraphs
with exactly $s$ edges. Under the planted law $\plantcond$,
each pair consisting of a planted matching and an $m$-element
noise set is equally likely. A fixed graph $G$ can arise
from exactly $Z(G)$ such pairs. Consequently,
\[
\plantcond(G)
=\frac{Z(G)}{B_n\binom{N-n}{m}},
\quad
\nullcond(G)=\frac{1}{\binom Ns}.
\]
Define the null first moment $\mu_{n,m} := \E_{\nullcond}[Z]=B_n \binom{s}{n} / \binom{N}{n}$. The preceding formulas yield the Radon--Nikodym derivative
\begin{equation}
    \frac{d\plantcond}{d\nullcond}(G) = \frac{\plantcond(G)}{\nullcond(G)} = \frac{Z(G)}{\mu_{n,m}}.
    \label{eq:planted-change-of-measure}
\end{equation}
Planting biases the null law proportionally to the number of feasible matchings. Equivalently, for every non-negative graph statistic $h$,
\[
\mathbb E_m[h(G)] = \frac{1}{\mu_{n,m}} \E_{\nullcond}[Z(G)h(G)].
\]
Taking $h = 1/Z$ on $\{Z > 0\}$ and zero otherwise cancels the factor introduced by planting:
\[
\mathbb E_m\!\left[\frac{1}{Z}\right] = \frac{\nullcond(Z>0)}{\mu_{n,m}} \le \frac{1}{\mu_{n,m}}.
\]
The restriction to $\{Z>0\}$ is necessary because graphs under the null law need not contain a perfect matching. The change of measure in \eqref{eq:planted-change-of-measure} also yields a direct lower-tail bound. For every $a > 0$,
\[
\plantcond\{Z \le a\mu_{n,m}\} = \E_{\nullcond}\left[ \frac{Z}{\mu_{n,m}} \mathbf1_{\{Z \le a\mu_{n,m}\}} \right] \le a \, \nullcond\{Z \le a\mu_{n,m}\} \le a.
\]
A null expectation therefore supplies a lower bound on the
matching count under planting. In particular, for every
$\eta>0$,
\[
\plantcond\left\{
Z\ge e^{-\eta n}\mu_{n,m}
\right\}
\ge1-e^{-\eta n}.
\]
This observation is a general planting principle, and we will use it again in the weighted case with the partition function $\mathcal{Z}(Y)$. Since \(\mu_{n,m}=(n!)^{k-1}(n+m)_n/(N)_n\) and
\(\log (N)_n=kn\log n+O(n^{2-k})\), Stirling's formula gives
\[
\log\mu_{n,m}
=(k-1)\log(n!)+\log\frac{(n+m)!}{m!}-kn\log n+O(n^{2-k})
=n[f(m/n)-k]+O_k(\log n),
\]
uniformly for $m/n$ near a fixed $d>0$ where $f(d):=(d+1)\log(d+1)-d\log d$. Since $m/n\xrightarrow{\mathbb P}d$, the lower-tail bound
implies at least $e^{cn}$ feasible matchings with high probability for every $0<c<f(d)-k$. This yields a baseline converse for $d>d_{\mathrm{DC}}(k)$, where $
f(d_{\mathrm{DC}}(k))=k$. For $k=3$, this gives
$d_{\mathrm{DC}}(3)\approx6.89470$.

\subsection{From posterior uncertainty to recovery impossibility}
\label{sec:posterior-impossibility}

We can now translate this counting bound into impossibility of
both exact and almost-exact recovery. All probabilities in this subsection refer to the unconditional planted model $\P$. Suppose that $\mathbb P\{Z(G)\ge e^{cn}\}\longrightarrow1$ for some $c>0$. Since $Z\ge1$ under planting,
\[
\mathbb E\!\left[\frac1Z\right]
\le e^{-cn}+\mathbb P\{Z<e^{cn}\}
=o(1).
\]
Under the uniform planted prior, the posterior given $G$ is
uniform over $\mathcal M(G)$. Thus, for every estimator
$\widehat M=\widehat M(G)$,
\[
\mathbb P\{\widehat M=M^*\mid G\}
=
\frac{\mathbf1_{\{\widehat M\in\mathcal M(G)\}}}{Z(G)}
\le\frac1{Z(G)}.
\]
Taking expectations gives
\[
\sup_{\widehat M}
\mathbb P\{\widehat M=M^*\}
\le\mathbb E[1/Z]
=o(1).
\]
Randomized estimators satisfy the same bound by conditioning
on their independent randomness. To upgrade exact recovery impossibility to almost-exact recovery impossibility, we leverage the linear isolation property established in Section~\ref{sec:isolation-fixed}. By linear isolation, there exists a constant $\beta > 0$ such that the event
\[
\mathcal I_n := \left\{ \rho(M,M^*) > \beta n \text{ for every } M \in \mathcal M(G) \setminus \{M^*\} \right\}
\]
occurs with probability tending to one. Let $\widehat M$ be any discrete estimator returning $n$ hyperedges, and let $\widetilde M \in \operatorname*{arg\,min}_{M \in \mathcal M(G)} \rho(M,\widehat M)$ be its projection onto the feasible set (using an arbitrary tie-breaking rule). By the triangle inequality,
\[
\rho(\widetilde M,M^*)
\le
\rho(\widetilde M,\widehat M)+\rho(\widehat M,M^*)
\le2\rho(\widehat M,M^*).
\]
On $\mathcal I_n$, making at most $\beta n / 2$ errors ($\rho(\widehat M, M^*) \le \beta n / 2$) forces $\widetilde M = M^*$. Consequently,
\[
\begin{aligned}
\sup_{\widehat M}
\mathbb P\!\left\{
\rho(\widehat M,M^*)\le\frac{\beta n}{2}
\right\}
&\le
\mathbb E[1/Z]+\mathbb P(\mathcal I_n^c)=o(1).
\end{aligned}
\]
Thus, every discrete estimator incurs a positive fraction of errors with high probability. Let \(M'\) be an independent posterior draw conditional on \(G\).
Since the posterior is uniform on the \(Z(G)\) feasible matchings,
\(\mathbb P\{M'=M^*\}=\mathbb E[1/Z(G)]=o(1)\).
On \(\mathcal I_n\), every feasible matching distinct from \(M^*\)
is at distance greater than \(\beta n\) from \(M^*\). Hence, by
\eqref{eq:posterior-mmse-main},
\[
\operatorname{MMSE}_n
\ge \beta\,\mathbb P\{\mathcal I_n,\ M'\ne M^*\}
= \beta(1-o(1)).
\]
The same isolation estimate also describes the feasible matchings
as a whole. Let \(F_\beta(G)\) be the fraction of feasible matchings
at distance greater than \(\beta n\) from every other feasible
matching. By posterior uniformity,
\(F_\beta(G)=\mathbb P(\mathcal I_n\mid G)\). Hence,
\[
\mathbb E[1-F_\beta(G)]
=\mathbb P(\mathcal I_n^c)=o(1),
\]
so \(F_\beta(G)\xrightarrow{\mathbb P}1\) by Markov's inequality.
This holds for every fixed \(d>0\). Whenever the converse gives
\(Z(G)\ge e^{cn}\) with high probability, it follows that for every
fixed \(\varepsilon\in(0,1)\), at least \((1-\varepsilon)e^{cn}\)
feasible matchings are isolated with high probability.

The preceding counting argument establishes these conclusions for $f(d)>k$ but any subsequent refinement also extends the same recovery impossibility
bounds to its corresponding range of $d$.

\subsection{Refinement by planted-typical events}
\label{sec:typical-principle}

The counting converse can be sharpened by restricting the
change-of-measure calculation to observations that are
typical under planting (and exponentially rare in the null model). Let $T$ be an event satisfying
$\plantcond(T)\to1$. Then, for every $a>0$,
\[
\begin{aligned}
\plantcond\{Z\le e^{an}\}
&\le
\plantcond(T^c)
+\plantcond\{Z\le e^{an},\,T\}\\
&=
\plantcond(T^c)
+\E_{\nullcond}\left[
  \frac{Z}{\mu_{n,m}}
  \mathbf1_{\{Z\le e^{an}\}}\mathbf1_{T}
\right]\\
&\le
\plantcond(T^c)
+\frac{e^{an}}{\mu_{n,m}}\nullcond(T).
\end{aligned}
\]
Compared with the unrestricted counting argument, we gain
the factor $\nullcond(T)$. If an event $T$ satisfies
\[
\plantcond(T^c)=o(1),
\quad
\nullcond(T)
\le \exp\{-nI(d)+o(n)\},
\]
then \(\plantcond\{Z\ge e^{an}\}\to1\) for every
\(0<a<f(d)-k+I(d)\). If these estimates hold along every
sequence \(m/n\to d\), removing the conditioning as in
Section~\ref{sec:conditional-recovery} gives the conclusions of
Section~\ref{sec:posterior-impossibility} whenever \(f(d)-k+I(d)>0\). This principle extends to multiple structural statistics. For $r$ planted-typical events $T = \bigcap_{j=1}^r T_j$, the null probability factors as
\[
\nullcond(T)
=
\nullcond(T_{1})
\prod_{j=2}^r
\nullcond\left(
T_{j}\,\middle|\,
\bigcap_{\ell<j}T_{\ell}
\right),
\]
with no independence assumption. One may bound the joint probability directly or bound the successive conditional probabilities. Section~\ref{sec:typical} applies this technique to vertex degree profiles and joint hyperedge degrees. While higher-order neighborhood statistics yield further refinements, their conditional probability estimates exhibit diminishing returns relative to their analytical complexity.

\subsection{The weighted converse}
\label{sec:weighted-converse}

We now extend the converse to the weighted model. Recall
the likelihood weights and posterior from
\eqref{eq:weighted-posterior-main}, and assume $\Delta:=D_{\mathrm{KL}}(P\Vert Q)<\infty$. Throughout this subsection, $\mathbb P_m$ denotes the law
of the full observation $Y$ conditional on $m$. 
Let $\mathbb Q_m$ be the reference law that chooses $G$
uniformly among $s$-edge hypergraphs and assigns every
present edge an independent weight with law $Q$.
For a fixed candidate plant, the weight likelihood ratio
is $w_Y(M)$. Averaging over the $B_n$ possible plants gives
\begin{equation}
\frac{d\mathbb P_m}{d\mathbb Q_m}(Y)
=
\frac{\binom Ns}{B_n\binom{N-n}{m}}
\sum_{M\in\mathcal M(G)}w_Y(M)
=
\frac{\mathcal Z(Y)}{\mu_{n,m}}.
\label{eq:weighted-change-of-measure}
\end{equation}
Thus the matching count in
\eqref{eq:planted-change-of-measure} is replaced by the
weighted partition function, and the normalizing constant $\mu_{n,m}$ remains unchanged. Indeed,
independence of the weights and $\mathbb E_Q L(W)=1$ give $\mathbb E_{\mathbb Q_m}[\mathcal Z(Y)\mid G]=Z(G)$, and thus obviously 
$\mathbb E_{\mathbb Q_m}\mathcal Z(Y)=\mu_{n,m}$.
Applying the planting principle from
Section~\ref{sec:planting-trick}, for every $\eta>0$,
\begin{equation}
\mathbb P_m\left\{
\log\mathcal Z(Y)\ge\log\mu_{n,m}-\eta n
\right\}
\ge1-e^{-\eta n}.
\label{eq:weighted-denominator-bound}
\end{equation}
Write $\Pi_Y(M)=\mathbb P\{M^*=M\mid Y\}$.
The weights on $M^*$ are independent samples from $P$, so
the law of large numbers gives
\[
\frac1n\log w_Y(M^*)
=
\frac1n\sum_{e\in M^*}\log L(W_e)
\xrightarrow{\mathbb P}\Delta.
\]
This statement is unaffected by conditioning on $m$.
Combining it with \eqref{eq:weighted-denominator-bound}
and the preceding asymptotic estimate for $\mu_{n,m}$,
we obtain, with probability tending to one,
\[
\begin{aligned}
\log\Pi_Y(M^*)
&=\log w_Y(M^*)-\log\mathcal Z(Y)\\
&\le
n\bigl[\Delta-f(m/n)+k+2\eta\bigr]
+O_k(\log n).
\end{aligned}
\]
Since $m/n\xrightarrow{\mathbb P}d$, it follows that whenever $f(d)-k>\Delta$,
for every $0<c<f(d)-k-\Delta$,
\begin{equation}
\mathbb P\left\{\Pi_Y(M^*)\le e^{-cn}\right\}
\longrightarrow1
\label{eq:weighted-small-posterior}
\end{equation}
under the original weighted model. The partition function
therefore dominates the likelihood weight of the true plant
by an exponential factor. The weighted posterior need not be uniform, so we first translate
\eqref{eq:weighted-small-posterior} into exact-recovery
impossibility. For any estimator $\widehat M(Y)$ and
$\delta>0$, conditioning on $Y$ gives
\[
\mathbb P\left\{
\widehat M=M^*,\ \Pi_Y(M^*)\le\delta
\right\}=
\mathbb E\left[
\Pi_Y(\widehat M)
\mathbf1_{\{\Pi_Y(\widehat M)\le\delta\}}
\right]
\le\delta.
\]
Taking $\delta=e^{-cn}$,
\[
\sup_{\widehat M}
\mathbb P\{\widehat M=M^*\}
\le
\mathbb P\{\Pi_Y(M^*)>e^{-cn}\}+e^{-cn}
=o(1).
\]
This also covers randomized estimators by conditioning
on their independent randomness. Adding weights leaves the joint law of \((G,M^*)\) unchanged. Thus, the isolation estimate of Section~\ref{sec:isolation-fixed}
and the projection argument of Section~\ref{sec:posterior-impossibility}
give
\[
\sup_{\widehat M}
\mathbb P\left\{
\rho(\widehat M,M^*)\le\frac{\beta n}{2}
\right\}
\longrightarrow0.
\]
Likewise, applying the posterior-sampling identity
\eqref{eq:posterior-mmse-main} and isolation yields $\liminf_{n\to\infty}\operatorname{MMSE}_n\ge\beta>0$.
Thus isolation converts posterior uncertainty into a positive
fraction of errors for hard estimates and a positive
normalized risk for soft estimates. Finally, let \(T\) be a planted-typical event depending only on \(G\).
By~\eqref{eq:weighted-change-of-measure}, for every \(a>0\),
\[
\plantcond\{\mathcal Z(Y)\le e^{an},\,T\}
\le \frac{e^{an}}{\mu_{n,m}}\mathbb Q_m(T).
\]
Since \(T\) depends only on \(G\), we have
\(\mathbb Q_m(T)=\nullcond(T)\). Thus a bound
\(\nullcond(T)\le e^{-nI(d)+o(n)}\) strengthens the weighted
converse condition to \(f(d)-k+I(d)>\Delta\).

\section{Typical Event Refinements}
\label{sec:typical}

We now apply the technique mentioned in Section~\ref{sec:typical-principle} to observable degree statistics. We begin with the degree product $W(G) = \prod_{v\in \cup_i V_i} \deg_G(v)$, which gives an initial simple improvement. Throughout, fix \(k\ge3\), condition on
\(m\) noise edges with \(m/n\to d>0\), and write \(s=n+m\).

\subsection{The degree product}
\label{sec:degree-product}

Under the planted model the empirical average of the log degrees satisfies
\[
\frac{1}{kn} \log W(G) \xrightarrow{\plantcond} \mathbb{E}_{X \sim \mathrm{Pois}(d)} [\log (1+X)] := \mathcal{L}(d).
\]
Indeed, in the with-replacement construction a vertex receives
\(\operatorname{Bin}(m,1/n)\) noise edges. Convergence of the empirical
average and the transfer to the simple planted model are detailed in
Appendix~\ref{app:typical-rigorous}. Choosing
\(\varepsilon_n\downarrow0\) sufficiently slowly, the event
\[
T_{\deg}=\{\log W(G)\ge kn[\mathcal L(d)-\varepsilon_n]\}
\]
satisfies \(\plantcond(T_{\deg})\to1\). We take \(\log 0=-\infty\). 

To bound its null probability, first sample \(s\) labeled hyperedges
independently and uniformly with replacement, under law $\nullaux$. In a fixed part \(V_j=\{v_1,\ldots,v_n\}\),
write \(X_{ij}\) for the endpoint of edge \(i\). Expanding the degrees gives
\[
\prod_{r=1}^n \deg(v_r)
=\sum_{i_1,\ldots,i_n\in[s]}\prod_{r=1}^n
 \mathbf{1}\{X_{i_r,j}=v_r\}.
\]
Tuples with repeated indices contribute zero because an edge cannot
contain two distinct vertices from the same part. Each of the
\((s)_n\) tuples of distinct indices contributes \(n^{-n}\) in expectation.
Since the endpoint sequences are independent across parts,
\[
\E_{\nullaux}[W(G)]
=\left(\frac{(s)_n}{n^n}\right)^k.
\]
Since $W(G) \ge 0$ we return to the simple law by Lemma~\ref{lem:simplicity}. Using Stirling's formula yields
\begin{equation}
\mathbb E_{\nullcond}W(G)
\le
(1+o(1))
\left(\frac{(s)_n}{n^n}\right)^k
=
\exp\{nk[f(d)-1]+o(n)\}.
\label{eq:null-degree-product-moment}
\end{equation}
Markov's inequality now yields
\[
\begin{aligned}
\nullcond(T_{\deg})
&\le
e^{-kn[\mathcal L(d)-\varepsilon_n]}
\E_{\nullcond}W(G)\\
&\le
\exp\{-nk[1+\mathcal L(d)-f(d)]+o(n)\}.
\end{aligned}
\]
Thus the degree product gives the bound
\(\nullcond(T_{\deg})\le \exp\{-nI_{\deg}(d)+o(n)\}\), where
\(I_{\deg}(d)=k[1+\mathcal L(d)-f(d)]\).
Adding this to the counting exponent gives
\begin{equation}
h_k(d)
:=f(d)-k+I_{\deg}(d)
=k\mathcal L(d)-(k-1)f(d).
\label{eq:degree-product-converse-exponent}
\end{equation}

By Section~\ref{sec:typical-principle}, for every \(0<a<h_k(d)\) and every sequence \(m/n\to d\), \(\plantcond\{Z(G)\ge e^{an}\}\to1\). Removing the conditioning on \(m\) as in Section~\ref{sec:conditional-recovery} gives \(\mathbb P\{Z(G)\ge e^{an}\}\to1\). Whenever $h_k(d)>0$, the recovery impossibility conclusions
of Section~\ref{sec:posterior-impossibility} therefore apply.

For $k=3$, numerically solving $h_3(d)=0$ gives
$d\approx6.77076$, improving the counting boundary
$d_{\mathrm{DC}}(3)\approx6.89470$.
By Section~\ref{sec:weighted-converse}, the corresponding
weighted converse condition is $h_k(d)>\Delta$. 

In the unweighted model, the elementary degree refinements leave an exponentially small gap. Let $d_{\mathrm{deg}}^-(k)$ and $d_{\mathrm{deg}}^+(k)$ denote the degree-refined bounds. Appendix~\ref{app:degree-converse-gap} shows that as $k \to \infty$
\[
d_{\mathrm{deg}}^+(k)-d_{\mathrm{deg}}^-(k)
\sim \frac{k(k-1)}{2}e^{-2(k-1)}
\]
after taking $n\to\infty$ for each fixed $k$. The joint degree refinements below tighten this gap further.

\subsection{Sanov interpretation}
The preceding exponent can also be heuristically derived through
Sanov's theorem. Let $\pi_d$ and $\nu_d$ denote the laws of
$1+\mathrm{Pois}(d)$ and $\mathrm{Pois}(d+1)$, which represent the
limiting planted and null degree distributions, respectively.
If the degrees were independent, the probability that their
empirical distributions resemble $\pi_d$ under the null model
would have exponential rate
\[
kD_{\mathrm{KL}}(\pi_d\|\nu_d)
=
k[1+\mathcal L(d)-f(d)]
=
I_{\deg}(d).
\]
This is exactly the exponent in the degree-product bound above.
Indeed, for $K\ge1$,
\[
\log\frac{\pi_d(K)}{\nu_d(K)}
=
\log K+1-\log d+K\log\frac{d}{d+1}.
\]
Taking the \(\pi_d\)-expectation gives the displayed divergence.
On graphs with positive degrees, summing these marginal log-likelihood
ratios over all vertices gives \(\log W(G)\) plus the deterministic
constant \(kn(1-\log d)+ks\log(d/(d+1))\), since
\(\sum_v\deg_G(v)=ks\). This explains why the degree product yields
the same exponent. To refine it, we compare a finer local statistic with
its null law conditional on the events already imposed.

\subsection{Joint degree profiles along hyperedges}
\label{sec:edge-degree-converse}

The degree histogram fixes how often each degree occurs in a vertex
part. We now record which degrees occur together on a hyperedge.
Let \(\widehat\pi_{n,j}\) be the empirical distribution of the
vertex degrees in \(V_j\). For fixed \(C>0\), set
\[
D_n=T_{\deg}\cap
\bigl\{\max_{j\le k}\|\widehat\pi_{n,j}-\pi_d\|_{\mathrm{TV}}
                         \le\varepsilon_n,\,
       \max_v\deg_G(v)\le C\log n\bigr\}.
\]
Note that \(D_n\subseteq T_{\deg}\) so the existing null-model probability bound is preserved. For each edge
\(e=(v_1,\ldots,v_k)\), record its excess-degree vector
\(X(e)=(\deg_G(v_1)-1,\ldots,\deg_G(v_k)-1)\), and write
\[
q(x)=e^{-d}\frac{d^x}{x!},
\quad
r(x)=\frac{xq(x)}d,
\quad x\ge0.
\]

Removing a planted edge leaves only noise edges at its endpoints,
giving the limiting law \(q^{\otimes k}\). Removing a noise edge leaves
one planted edge and the remaining noise edges at every endpoint,
giving \(r^{\otimes k}\), where \(r\) is the law of
\(1+\operatorname{Pois}(d)\). The fraction of planted edges is
\(n/s\to1/(1+d)\), so the planted joint profile converges to
\[
R=\frac{q^{\otimes k}+d\,r^{\otimes k}}{1+d}.
\]
\begin{figure}[htbp]
    \centering
    \begin{minipage}[c]{0.48\linewidth}
\centering
\begin{tikzpicture}[
    scale=1.15,
    edge/.style={
        line width=1.1pt,
        line cap=round,
        line join=round
    },
    noise/.style={edge, blue!65!black},
    planted/.style={edge, red!75!black},
    removed/.style={densely dashed, opacity=.5}
]

\path[use as bounding box] (-1.9,-1.9) rectangle (1.9,2.2);

\foreach \a in {0,144,216}{
    \draw[noise] (0,0) -- (\a:1.05);
    \draw[noise]
        ({\a-11}:1.65) -- (\a:1.05) -- ({\a+11}:1.65);
    \fill ({\a-11}:1.65) circle (1.6pt);
    \fill ({\a+11}:1.65) circle (1.6pt);
}

\draw[planted,removed] (0,0) -- (72:1.05);
\draw[planted,removed]
    (61:1.65) -- (72:1.05) -- (83:1.65);
\fill (61:1.65) circle (1.6pt);
\fill (83:1.65) circle (1.6pt);
\node at (72:1.95) {$e$};

\fill (0,0) circle (2.2pt);
\node[below right, inner sep=4pt] at (0,0) {$v$};
\end{tikzpicture}
\end{minipage}\hfill%
\begin{minipage}[c]{0.48\linewidth}
\centering
\begin{tikzpicture}[
    scale=1.15,
    edge/.style={
        line width=1.1pt,
        line cap=round,
        line join=round
    },
    noise/.style={edge, blue!65!black},
    planted/.style={edge, red!75!black},
    removed/.style={densely dashed, opacity=.5}
]
\path[use as bounding box] (-1.9,-1.9) rectangle (1.9,2.2);

\foreach \a in {0,144,216}{
    \draw[noise] (0,0) -- (\a:1.05);
    \draw[noise]
        ({\a-11}:1.65) -- (\a:1.05) -- ({\a+11}:1.65);
    \fill ({\a-11}:1.65) circle (1.6pt);
    \fill ({\a+11}:1.65) circle (1.6pt);
}

\draw[planted] (0,0) -- (288:1.05);
\draw[planted]
    (277:1.65) -- (288:1.05) -- (299:1.65);
\fill (277:1.65) circle (1.6pt);
\fill (299:1.65) circle (1.6pt);

\draw[noise,removed] (0,0) -- (72:1.05);
\draw[noise,removed]
    (61:1.65) -- (72:1.05) -- (83:1.65);
\fill (61:1.65) circle (1.6pt);
\fill (83:1.65) circle (1.6pt);
\node at (72:1.95) {$e$};

\fill (0,0) circle (2.2pt);
\node[below right, inner sep=4pt] at (0,0) {$v$};
\end{tikzpicture}
\end{minipage}
    \caption{
        Planted edges are red and noise edges are blue.
        Removing the dashed edge $e$ leaves only noise edges
        on the left, and one planted edge plus noise edges
        on the right, giving the limiting excess-degree laws
        $q=\mathrm{Pois}(d)$ and
        $r=1+\mathrm{Pois}(d)$, respectively.
    }
    \label{fig:excess-degree-laws}
\end{figure}
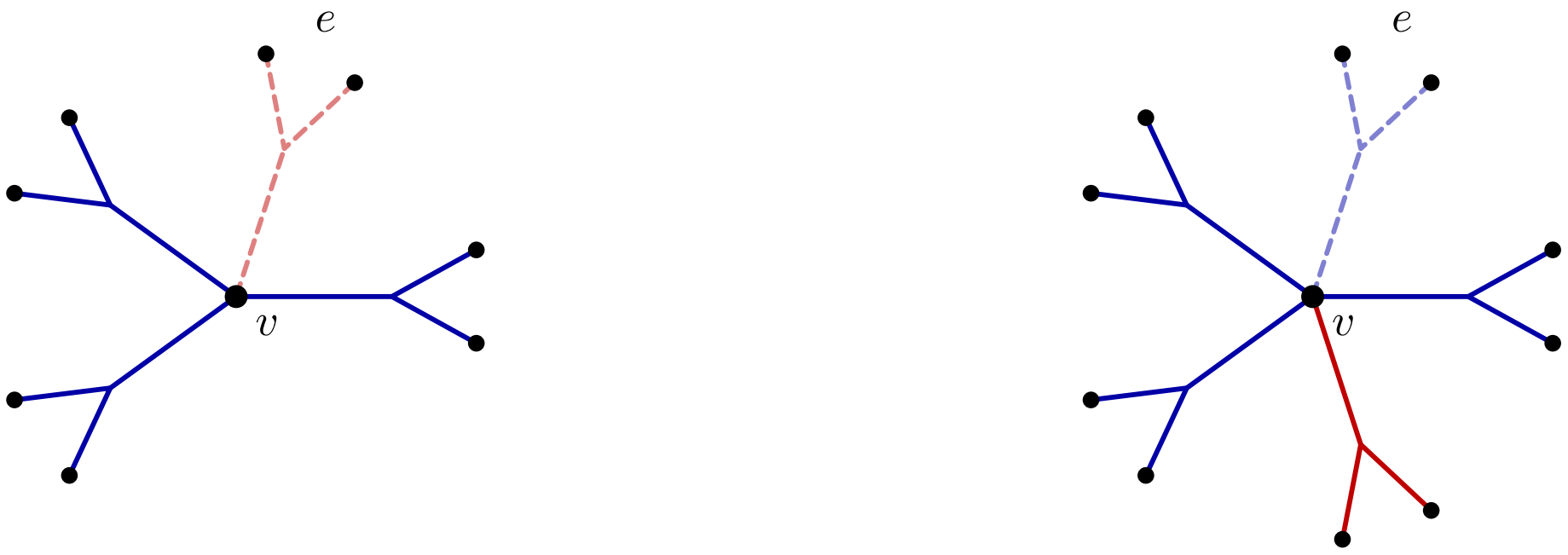

Conditionally on the degree sequence, a uniformly sampled endpoint in
a given part chooses a vertex proportionally to its degree. When the
vertex degree distribution approaches \(\pi_d\) with mean \(s/n\to1+d\),
the limiting distribution of its excess degree is
\[
c(x)=\frac{(x+1)q(x)}{1+d}
    =\frac{q(x)+d\,r(x)}{1+d}.
\]
In the with-replacement null model, random alignment of the endpoint lists gives the null
reference law $c^{\otimes k}$. Although $R$ and $c^{\otimes k}$
have the same marginals, under $R$ the endpoints share a common
hidden edge type, producing correlations among their degrees. 

Let $
 \widehat R_n=\frac1s\sum_{e\in E(G)}\delta_{X(e)}$, $
 A_n=\{\|\widehat R_n-R\|_{\mathrm{TV}}\le\varepsilon_n\}$.
Appendix~\ref{app:typical-rigorous} proves that, for tolerances decreasing
to zero sufficiently slowly, $\plantcond(D_n\cap A_n)\to1$ and
\[
\nullcond(D_n\cap A_n)
\le \exp\{-n[I_{\deg}(d)+I_{\mathrm{edge}}(d)]+o(n)\},
\]
where \(I_{\mathrm{edge}}(d)=(1+d)D_{\mathrm{KL}}(R\|c^{\otimes k})\) giving the refined converse condition \(H_k(d):=h_k(d)+I_{\mathrm{edge}}(d)>0\). By Section~\ref{sec:weighted-converse}, the corresponding
weighted condition is \(H_k(d)>\Delta\).
This proves the impossibility directions of
Theorems~\ref{thm:main_unweighted}
and~\ref{thm:main_weighted} with
\[
d_{\mathrm{uw}}^+(k):=\inf\{d>0:H_k(d)>0\},
\quad
d_{\mathrm{wt}}^+(k,\Delta):=\inf\{d>0:H_k(d)>\Delta\}.
\]
The conclusions extend to every larger noise degree by adding
independent noise edges, with weights drawn from \(Q\) in the
weighted model. For \(k=3\), \(H_3(d)\) crosses zero numerically at
\(d\approx6.73060625\). A finite-sum lower bound, evaluated with
interval arithmetic, gives
\(H_3(6.73061)>4.90448\times10^{-7}>0\).
Thus the unweighted conclusions of
Section~\ref{sec:posterior-impossibility} hold for every fixed
\(d\ge6.73061\).
\subsection{A Sanov prediction for stars}
\label{sec:star-converse}

The edge-profile bound only tracks single edges, whereas in the planted
model every vertex of degree \(K\ge1\) is incident to \emph{exactly one}
planted edge and \(K-1\) noise edges. To capture this added condition,
represent the \emph{star} around a degree-\(K\) vertex by recording, for
each of its \(K\) incident edges, the \((k-1)\)-tuple of excess degrees
at the other endpoints. Let \(a=q^{\otimes(k-1)}\),
\(b=r^{\otimes(k-1)}\) represent the associated planted and noise limiting laws of this tuple. Ordering the \(K\) incident
edges uniformly at random places the single planted edge in a uniform
slot \(i\in\{1,\dots,K\}\), and in the planted local limit the \(K\)
tuples are conditionally independent given \(i\) and \(K\). The
resulting planted star law is
\[
 S_K(y_1,\dots,y_K)
 =\frac1K\sum_{i=1}^K a(y_i)\prod_{\ell\ne i}b(y_\ell).
\]

Once the degree sequence and joint edge profile are fixed at their
planted limits, the law of a single edge incident to a degree-\(K\)
vertex is already forced to match its planted marginal. Because \(1\)
of the \(K\) edges at such a vertex is planted and \(K-1\) are noise,
this single-edge law on the other endpoints is
\(m_K = \frac1K a + \frac{K-1}{K} b\). Under the null model, randomly
grouping these prescribed edge tuples into degree-\(K\) stars suggests
the independent product law \(m_K^{\otimes K}\) as the conditional
reference measure. 

\begin{figure}[htbp]
    \centering
    \usetikzlibrary{decorations.pathmorphing}

\begin{tikzpicture}[
    planted/.style={
        draw=red!75!black,
        line width=1.05pt
    },
    noise/.style={
        draw=blue!70!black,
        line width=0.95pt
    },
    vertex/.style={
        circle,
        fill=black,
        inner sep=1.5pt
    },
    line cap=round
]

\begin{scope}[shift={(-2.3,0)}]

    \foreach \angle in {0,45,90,135,180,225,270} {
        \draw[noise] (0,0) -- (\angle:1.35);
    }

    \draw[planted] (0,0) -- (315:1.35);

    \foreach \angle in {0,45,90,135,180,225,270,315} {
        \node[vertex] at (\angle:1.35) {};
    }

    \node[vertex] at (0,0) {};

\end{scope}

\begin{scope}[shift={(2.3,0)}]

    \foreach \angle in {0,45,90,135,180,225,270,315} {

        \draw[noise]
            (0,0) -- (\angle:0.55);

        \draw[
            planted,
            decorate,
            decoration={
                zigzag,
                segment length=2.8pt,
                amplitude=0.9pt
            }
        ]
            (\angle:0.55) -- (\angle:0.95);

        \draw[noise]
            (\angle:0.95) -- (\angle:1.35);

        \node[vertex] at (\angle:1.35) {};
    }

    \node[vertex] at (0,0) {};

\end{scope}

\end{tikzpicture}
    \caption{
        Star refinement for a vertex of
        degree $K=8$. Left: exactly one incident edge is planted (red),
        while the remaining edges are noise (blue).
        Right: conditional on the central degree alone,
        each incident edge is equally likely to be planted,
        with probability $1/K$. Red zigzags indicate
        the possible planted edges.
    }
    \label{fig:star-refinement}
\end{figure}
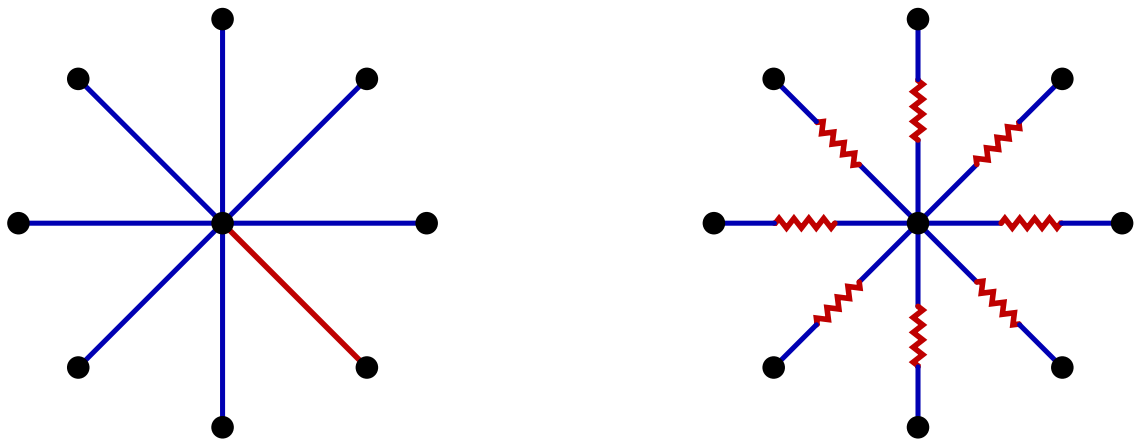

Although a star is naturally unordered, both
\(S_K\) and \(m_K^{\otimes K}\) are symmetric in their \(K\)
coordinates, so the random ordering cancels out and leaves the KL divergence unchanged. In the with-replacement null model, conditional on the degree sequence and the joint edge profile, incident edge tuples are assigned to
vertices independently across the \(k\) parts. Since each part
contains asymptotically \(n\pi_d(K)\) vertices of degree \(K\),
Sanov's theorem predicts the additional exponential rate
\[
 I_{\mathrm{star}}(d)
 = k\sum_{K\ge1}\pi_d(K)\,
   D_{\mathrm{KL}}\!\left(S_K\,\middle\|\,m_K^{\otimes K}\right).
\]
For \(k=3\), the equation \(H_3(d)+I_{\mathrm{star}}(d)=0\) yields
\(d\approx6.714\). A rigorous proof would require counting the ways a
prescribed multiset of edge profiles can be grouped into stars of each center degree;
we therefore present \(I_{\mathrm{star}}(d)\) as a Sanov prediction
and use the edge-level condition \(H_k(d)>0\) for the rigorous
converse.

\subsection{Cavity Prediction}

One can continue these neighborhood calculations but the corresponding counting arguments become very involved. As the neighborhood depth grows, we conjecture that these refinements converge to the prediction of the cavity method, which describes the system through recursive distributional equations on the limiting random tree. Here we present the cavity method and the corresponding replica-symmetric calculations for the unweighted model with $k=3$.

For a vertex $v$ incident to a hyperedge $e$, let $r_{v\to e}$ be the ratio of cavity partition functions in which $v$ is available to be matched through $e$ and in which it is matched through another hyperedge, with $e$ removed. Under the planted matching model, since each vertex must be covered by exactly one hyperedge, matching $v$ through an alternative hyperedge $f$ requires all other vertices of $f$ to be available. Assuming the contributions from different neighboring branches factorize (which is exact on trees and approximate on locally tree-like hypergraphs), we obtain the belief-propagation equation

\[
r_{v\to e}^{-1}
= \sum_{f\in \partial v\setminus \{e\}} \prod_{w\in f\setminus \{v\}} r_{w\to f}.
\]

We first iteratively peel degree-one vertices, selecting their unique incident hyperedges and removing all incident vertices and edges, until no degree-one vertices remain. Since each selected hyperedge must be planted, this procedure does not change the number of feasible perfect matchings. Let $u$ be the largest solution of $u=1-e^{-du^4}$ and set $\lambda = du^4$. The remaining core after peeling has asymptotically $3u^3 n$ vertices, $u^3 n$ planted hyperedges, and $du^6 n$ unplanted hyperedges. Write $h_{v\to e} = \log r_{v \to e}$. Let $X$ and $Y$ denote the cavity fields directed toward planted and unplanted hyperedges respectively. Their distributions satisfy the recursive distributional equations
\begin{align*}
X & \stackrel{d}{=} -\log \left (\sum_{a\leq D_+} e^{Y_{a1}+Y_{a2}}\right),
& D_+ &\sim \operatorname{Pois}(\lambda) \mid (D_+ \ge 1),\\
Y & \stackrel{d}{=} -\log \left(e^{X_1+X_2}+\sum_{a\leq D} e^{Y_{a1}+Y_{a2}}\right), 
& D & \sim \operatorname{Pois}(\lambda),
\end{align*}
where $X_1,X_2,X_3$ are i.i.d. copies of $X$, $Y_{a1},Y_{a2}$ are i.i.d. copies of $Y$, and all are independent of $D$ and $D_+$.

The replica-symmetric Bethe approximation estimates $n^{-1}\log Z(G)$ by a sum of vertex terms minus twice the hyperedge terms (each hyperedge belongs to three vertex constraints). Define
\begin{align*}
Z_v &= e^{X_1+X_2} +\sum_{a\le D_+} e^{Y_{a1}+Y_{a2}},\\
Z_{\mathrm p} & = 1+e^{X_1+X_2+X_3}, \qquad
Z_{\mathrm n} = 1+e^{Y_1+Y_2+Y_3}.
\end{align*}
The resulting predicted free entropy per planted hyperedge is
\begin{equation}
\label{eq:bethe}
s_{\mathrm B}(d)
= 3 u^3 \mathbb E \log Z_v - 2u^3 \mathbb E \log Z_{\mathrm p} - 2 du^6 \mathbb E\log Z_{\mathrm n}.
\end{equation}

The planted solution has free entropy zero. Numerically solving the distributional equations and
evaluating~\eqref{eq:bethe}, we find that the Bethe free entropy
of the competing solution crosses zero at \(d\approx6.70\).
This crossing predicts the onset of exponentially many competing
perfect matchings.

Both the joint-degree
converse at \(6.73061\) and the star prediction near \(6.714\) are
consistent with this value. Preliminary calculations using larger neighborhoods suggest a boundary near
\(d\approx6.7001\) for \(k=3\), though we do not rigorously justify
the corresponding large-deviation bounds here. Whether these neighborhood predictions converge to the recovery threshold
as the depth grows remains open; see Question~\ref{q:local-conditioning}.

\section{Shape of the MMSE curve and the vanishing-overlap regime}
\label{sec:partial_inf}
In this section we study the behavior of the normalized minimum mean squared error (MMSE) as a function of $d$. We recall the notions of $\operatorname{MMSE}_n$ defined in Section~\ref{sec:introduction}, relate it to hard estimation, and establish its monotonicity in $d$. We then show that the curve stays bounded away from $1$ for fixed $d>0$, and prove that in the unweighted model it approaches $1$ at the sharp rate $1-\Theta(1/d)$ as $d\to\infty$, ruling out nontrivial partial recovery whenever $d_n\to\infty$.

\subsection{Hard estimation and monotonicity}
Recall $X_e = \mathbf{1}_{\{e \in M^*\}}$ for each possible hyperedge $e \in \mathcal{E}$ and $\pi_e(G) := \plant(e \in M^* \mid G) = \E_{\plant}[X_e \mid G]$ denotes the posterior edge marginals at noise degree $d$. As the posterior mean $\pi(G)$ minimizes squared error over all real-valued estimators
\[
A_n(d) := 1 - \operatorname{MMSE}_n(d) = \frac{1}{n}\E_{\plant}\!\left[\sum_{e \in \mathcal{E}} \pi_e(G)^2\right].
\]
The RHS is the expected normalized overlap between $M^*$ and an independent sample from the posterior given $G$. Upper bounds on $A_n(d)$ automatically control the performance of hard estimators (estimators returning $n$ edges). Indeed, for any deterministic estimator $\widehat{M}(G)$ with $|\widehat{M}(G)| = n$, Cauchy--Schwarz gives
\[
\E_{\plant}\!\left[\frac{|\widehat{M}(G) \cap M^*|}{n}\,\middle|\, G\right]
= \frac{1}{n}\sum_{e \in \widehat{M}(G)} \pi_e(G)
\le \left(\frac{1}{n}\sum_{e \in \mathcal{E}} \pi_e(G)^2\right)^{1/2}.
\]
Taking expectations and applying Jensen's inequality yields
\begin{equation}
\sup_{\widehat{M}:\, |\widehat{M}| = n}
\E_{\plant}\frac{|\widehat{M}(G) \cap M^*|}{n}
\le \sqrt{A_n(d)}.
\label{eq:hard-est-reduc}
\end{equation}
The same bound holds for randomized estimators by first conditioning on their independent randomness. Hence, it suffices to analyze $A_n(d)$ to deduce both soft and hard-estimation guarantees. We next mention a basic property of the MMSE curve that will also be used in our large-$d$ analysis.

\begin{lemma}[Monotonicity of the MMSE]
\label{lem:mmse-monotonicity}
For every $n \ge 1$, the map $d \mapsto \operatorname{MMSE}_n(d)$ is nondecreasing on $[0, n^{k-1}]$ (equivalently, $d \mapsto A_n(d)$ is nonincreasing). The same holds in the weighted case for any fixed edge-weight distributions $P, Q$.
\end{lemma}
\begin{proof}
    Fix $0 \le d_1 < d_2 \le n^{k-1}$ and set $p_i = d_i/n^{k-1}$. Given a graph $G$ drawn from $\plant$ at level $p_1$, construct a graph $G'$ by adding each edge absent from $G$ independently with probability $(p_2 - p_1)/(1 - p_1)$. Clearly, $(M^*, G')$ has the planted law at $p_2$. As we have only used the observed graph $G$, any estimator $\widehat{x}(G')$ defines a randomized estimator of $M^*$ given $G$. Since randomization cannot reduce squared error below that of the posterior mean, $\operatorname{MMSE}_n(d_1) \le \operatorname{MMSE}_n(d_2)$. The same argument applies for fixed weight laws \(P,Q\) by assigning
    each newly added edge an independent weight with law \(Q\).
\end{proof}

\subsection{Partial recovery for fixed $d$}
Fix $d>0$, a simple statistic recovers a constant fraction of the planted matching keeping the MMSE strictly bounded away from $1$. Consider vertices $v \in V_1$. Any vertex of degree one in $G$ immediately reveals its unique incident hyperedge as planted. Let $F(G) \subseteq M^*$ be the set of such revealed edges. Since each edge meets
$V_1$ exactly once, $|F(G)|$ equals the number of degree-one
vertices in $V_1$. Conditional on $M^*$ each vertex in \(V_1\) belongs to
\(n^{k-1}-1\) possible noise edges, and these sets of possible
edges are disjoint. Hence,
\[
|F(G)| \sim \mathrm{Bin}(n, q_n),
\]
with success probability $q_n = (1-d/n^{k-1})^{n^{k-1} -1} \to e^{-d}$. It follows that $|F(G)|/n \to e^{-d}$ in probability. Extending the set $F(G)$ to $n$ edges gives a hard estimator with asymptotic overlap at least $e^{-d}$. For soft estimation, take \(\widehat x_e=\mathbf1_{\{e\in F(G)\}}\). It follows that $\limsup_{n\to\infty}\operatorname{MMSE}_n(d)\le 1-e^{-d}<1$. Thus a positive fraction of the planted matching is recoverable for every fixed \(d>0\). Because this argument ignores edge weights, it applies to both the unweighted and weighted models (Theorems~\ref{thm:main_unweighted} and~\ref{thm:main_weighted}).

\subsection{Large and diverging $d$} \label{sec:large_d}
We now focus on the unweighted model and determine the exact rate at which the MMSE approaches $1$ for large $d$.

\begin{proposition}[Sharp $\Theta(1/d)$ tail of the MMSE]
\label{prop:mmse-rate}
In the unweighted model, for every $n \ge 1$, every $k\ge 2$, and every $0 < d \le n^{k-1}$,
\begin{equation}
\frac{1}{1+d}
\le 1 - \operatorname{MMSE}_n(d)
\le \frac{2e^{k-1}}{d}.
\end{equation}
\end{proposition}
\begin{proof}
    For the lower bound, since $\sum_{e \in E(G)} \pi_e(G) = n$ and $\E_{\plant}|E(G)| = n + (n^k - n)d/n^{k-1} \le n(1+d)$, Cauchy--Schwarz and Jensen's inequality give
    \[
    A_n(d) = \frac{1}{n}\E_{\plant}\!\left[\sum_{e \in E(G)} \pi_e(G)^2\right]
    \ge \E_{\plant}\!\left[\frac{n}{|E(G)|}\right]
    \ge \frac{n}{\E_{\plant}|E(G)|}
    \ge \frac{1}{1+d}.
    \]
    For the upper bound, let $\plant_u$ and $\nulll_u$ denote the planted and null laws at noise degree $u \in (0, n^{k-1}]$ (edge probability $p = u/n^{k-1}$), and set $D_n(u) := D_{\mathrm{KL}}(\plant_u \,\|\, \nulll_u)$. Using an I--MMSE relation analogous to \cite[Lemma~5.9]{mossel2023}, proved in Appendix~\ref{app:immse}, we have for all $u \in (0, n^{k-1})$,
    \[
        -\frac{d}{du} D_n(u) \ge \frac{n}{2u}\, A_n(u).
    \]
    Integrating over $[d/e, d]$ and using $D_n(d) \ge 0$ yields 
    \begin{equation}
        D_n(d/e) \ge D_n(d/e) - D_n(d)
        = \int_{d/e}^d \left(-\frac{d}{du} D_n(u)\right) du
        \ge \int_{d/e}^d \frac{n}{2u}\, A_n(u)\,du.
    \label{eq:kl-int}
    \end{equation}
    We now upper-bound $D_n(u)$. Writing $L_u(G) := \plant_u(G)/\nulll_u(G) = Z(G)/\mu(u)$, Jensen's inequality gives
    \[
    D_n(u) = \E_{\plant_u}[\log L_u(G)] \le \log \E_{\plant_u}[L_u(G)] = \log\frac{\E_{\plant_u}[Z]}{\mu(u)}.
    \]
    Indexing feasible matchings by the number of shared edges $s \in \{0, \dots, n\}$ with $M^*$, there are at most $\binom{n}{s}((n-s)!)^{k-1}$ matchings sharing $s$ edges with $M^*$, each occurring with probability $p^{n-s}$ under $\plant_u$. Since $\mu(u) = (n!)^{k-1}p^n$ and $p = u/n^{k-1}$,
    \[
    \frac{\E_{\plant_u}[Z]}{\mu(u)}
    \le \sum_{s=0}^n \frac{\binom{n}{s}((n-s)!)^{k-1} p^{n-s}}{(n!)^{k-1} p^n}
    = \sum_{s=0}^n \frac{1}{s!}\left(\frac{n^s (n-s)!}{n!}\right)^{k-2}\left(\frac{n}{u}\right)^s.
    \]
    For $0\le s \le n-1$,
    \[
    \log\frac{n^s (n-s)!}{n!} = \sum_{j=0}^{s-1} -\log(1 - j/n) \le \int_0^s -\log(1 - x/n)\,dx = s + (n-s)\log(1-s/n) \le s,
    \]
    so we have ${n^s(n-s)!}/{n!} \le e^s$; for $s = n$, the same bound holds directly from $n! \ge (n/e)^n$. Substituting this bound back for $k \ge 2$ yields ${\mathbb{E}_{\mathbb{P}_u}[Z]}/{\mu(u)} \le \exp\!\left({e^{k-2} n}/{u}\right)$ which implies $D_n(u) \le {e^{k-2} n}/{u}$.
    Finally, combining the monotonicity of $A_n(\cdot)$ from Lemma~\ref{lem:mmse-monotonicity} with~\eqref{eq:kl-int} and the KL upper bound at $u = d/e$ gives
    \[
    \frac{n}{2} A_n(d) = \frac{n}{2} A_n(d) \int_{d/e}^d \frac{du}{u}
    \le \int_{d/e}^d \frac{n}{2u}\, A_n(u)\,du
    \le D_n(d/e)
    \le \frac{e^{k-1} n}{d}.
    \]
    Hence, $A_n(d) \le 2e^{k-1}/d$.
\end{proof}

Taking $d = d_n \to \infty$ in Proposition~\ref{prop:mmse-rate} and applying~\eqref{eq:hard-est-reduc} immediately yields the following result for the diverging-degree regime.
\begin{corollary}[Vanishing overlap for $d_n \to \infty$]
\label{cor:vanishing-overlap}
In the unweighted model, whenever $d = d_n \to \infty$,
\[
\operatorname{MMSE}_n(d_n) = 1 - \Theta_k(1/d_n) \longrightarrow 1.
\]
Moreover, every (possibly randomized) estimator $\widehat{M}(G)$ returning $n$ hyperedges satisfies
\[
\E_{\plant}\frac{|\widehat{M}(G) \cap M^*|}{n}
\le \sqrt{A_n(d_n)}
= O_k(d_n^{-1/2})
\longrightarrow 0,
\]
and hence $|\widehat{M}(G) \cap M^*|/n \to 0$ in probability by Markov's inequality.
\end{corollary}

Collectively, our results describe the main features of the MMSE curve $d \mapsto \operatorname{MMSE}_n(d)$ in the unweighted model. It is nondecreasing in $d$ for every $n$, tends to $0$ in the exact-recovery regime, remains bounded away from $0$ under our almost-exact recovery converse, remains bounded away from $1$ for every fixed $d > 0$, and approaches $1$ at the exact rate $1 - \Theta(1/d)$ as $d \to \infty$. A more refined picture of this behavior is the subject of Question~\ref{q:mmse_shape} in Section~\ref{sec:conclusion}.

\section{Algorithms for recovery}
\label{sec:algs}
We now turn to the computational aspect of recovery. We give two simple polynomial time algorithms that achieve exact recovery using only the observed hypergraph $G$, hence they work in both the weighted and unweighted models. 

\subsection{Peeling algorithm}
\label{sec:peeling}
A simple \emph{peeling algorithm} recovers planted edges using vertices of degree $1$. Whenever such a vertex appears, its unique incident hyperedge must belong to $M^*$. We record this edge, remove its $k$ vertices and every edge incident to them, and repeat until no degree-one vertex remains. Every recorded
edge is planted. Peeling therefore achieves exact recovery whenever it removes all vertices.

~\cite{lenka_2022} derived the tree equations for this pruning
rule in a related planted hypergraph model. In our $k$-partite model, let $u_t$ be the probability that a vertex has noise support to depth $t$ on the limiting tree. Then
\[
u_{t+1}=1-\exp\{-d\,u_t^{(k-1)^2}\}, \quad u_0=1.
\]
Define the threshold for a positive tree fixed point by
\[
 d_{\mathrm{peel}}(k)=\inf_{0<u<1}\frac{-\log(1-u)}{u^{(k-1)^2}}.
\]
\begin{theorem}[Peeling recovery]
\label{thm:peeling-recovery}
For every fixed $k\ge3$ and $0\le d < d_{\mathrm{peel}}(k)$, peeling recovers the entire planted matching with probability tending to one as $n\to\infty$. Moreover, $d_{\mathrm{peel}}(3)\approx3.50890$ and $d_{\mathrm{peel}}(k)=2\log k+\log\log k+O(1)$ as $k\to\infty$.
\end{theorem}
Appendix~\ref{app:peeling} proves the guarantee by coupling finitely many rounds to a branching process and excluding small stopping sets in the original graph.

\subsection{Incidence Matrix Algorithm}
\label{sec:incidence-recovery}

We now present a simple efficient algorithm that achieves exact recovery using the vertex--edge incidence matrix, improving on the $O(\log k)$ rate from the peeling algorithm to $O(k)$ for sufficiently large $k$.  

Let $A \in \{0, 1\}^{kn \times (n+m)}$ denote the incidence matrix of the hypergraph $G$, where rows correspond to vertices in $\bigcup_{j=1}^k V_j$ and columns correspond to hyperedges $e \in E(G)$. If $x^* \in \{0, 1\}^{n+m}$ is the indicator vector of the planted hyperedges, then by definition of a perfect matching ($\sum_{e\ni v}x_e^*=1$ for every $v$):
\begin{equation}
A x^* = \mathbf{1}.
\label{eq:incidence-system}
\end{equation}
If $A$ has full column rank, this system has the unique
solution $x^*$, which basic Gaussian elimination recovers.
We show that, for fixed $k\ge3$, when $d < ({k-1})/{4}$, $A$ has full column rank with high probability. We sketch the argument below and give the details in
Appendix~\ref{app:incidence-matrix}.

It suffices to establish full column rank over $\mathbb F_2$,
which implies full column rank over $\mathbb R$. A nonzero kernel vector over $\mathbb F_2$ corresponds to a nonempty subset of columns whose sum is zero, equivalently every vertex
occurs an even number of times among the selected edges.
Because the planted columns have disjoint supports, such
a subset must contain $\ge 1$ noise edge.

For a selected subset of $\ell$ noise edges, let
$\pi_j\in\{0,1\}^n$ record their occupancy parities in part
$V_j$. After relabeling the planted matching selecting planted edges with indicator $b$ adds $b$ in every part. Consequently, the noise
subset can be completed to a dependence precisely when
\[
\pi_1=\cdots=\pi_k.
\]
Their common value exactly specifies the planted columns needed to be added. Of course if the parities across parts are all zero then the noise columns already form a dependence.

Condition on $m$ and use the auxiliary model of independent
uniform noise tuples. For a fixed subset of $\ell$ labels,
the parity vectors are independent across parts. Let $p_\ell(\sigma):=\Pr\{\pi_j=\sigma\}$, and $q_\ell:=\max_{\sigma}p_\ell(\sigma)$,
then the agreement probability $a_\ell:=\Pr\{\pi_1=\cdots=\pi_k\}
=\sum_\sigma p_\ell(\sigma)^k$. A union bound therefore gives
\[
\Pr\{\ker_{\mathbb F_2}A\ne\{0\}\}
\le\sum_{\ell=1}^m\binom m\ell a_\ell.
\]
For large subsets we use $a_\ell\le q_\ell^{k-1}$.
For small subsets, we retain the sharper bound $
a_\ell
\le q_\ell^{k-2}\sum_\sigma p_\ell(\sigma)^2
=q_\ell^{k-2}p_{2\ell}(0)$.
Occupancy-parity estimates show that the resulting sum
is $o(1)$ uniformly for $m\le\bar d n$, for any fixed
$d<\bar d<(k-1)/4$. Lemma~\ref{lem:simplicity} and the removal of conditioning in
Section~\ref{sec:conditional-recovery} then give the claimed
full-rank guarantee.

\subsection{A Heuristic Algorithmic Threshold via Belief Propagation}
The Incidence Matrix algorithm achieves exact recovery for $d<(k-1)/4$. We conjecture that this linear-in-$k$ scaling is optimal up to constant factors among polynomial-time algorithms. To provide heuristic evidence, we examine belief propagation (BP) on the limiting hypertree, which was previously studied for planted hypergraph matching in~\cite{lenka_2022}. Their cavity analysis predicts an algorithmic recovery transition and a statistical-computation gap under the weighted model. Here we give a heuristic second-moment calculation suggesting a large-$k$ threshold for BP in the unweighted model.

For each vertex-hyperedge incidence $(v,e)$, let $L_{v\to e}^{(t)}$ denote the likelihood ratio of the observed depth-$t$ branch under the hypotheses that $e$ is planted versus unplanted. The BP update rule is
\[
L_{v\to e}^{(t+1)} = \frac{d}{\sum_{f\in \partial v\setminus \{e\}}\prod_{u\in f\setminus \{v\}}L_{u\to f}^{(t)}},
\]
initialized at $L_{v\to e}^{(0)}=1$. Writing $U_t = 1/L_t$, under the planted-parent law the recursion becomes
\[
U_{t+1}\overset{d}{=} \frac{1}{d}\sum_{i=1}^D \prod_{j=1}^{k-1} L_{t,ij}^{(N)}, \qquad D\sim \mathrm{Pois}(d),
\]
where the incoming probability ratios are independent and sampled under the unplanted-parent law. Set $V_t = \mathbb{E}_N (L_t^2) = \mathbb{E}_P (\1\{U_t>0\}/U_t)$. We have the exact identity
\[
\mathrm{Var}_P(U_{t+1}) = \frac{V_t^{k-1}}{d}.
\]
Heuristically, for large $k$, $U_{t+1}$ is expected to concentrate around $1$. Expanding $1/U_{t+1}$ on $\{U_{t+1}>0\}$ around one, and ignoring the exponentially small singular message corrections,
\[
V_{t+1}-1 \approx \frac{V_t^{(k-1)}}{d}.
\]
Taking $d=c(k-1)$ and $v_t = (k-1)(V_t-1)$, the approximation above reduces to
\[
v_{t+1}\approx \frac{e^{v_t}}{c}, \qquad v_0=0
\]
in the large-$k$ limit. Its fixed points satisfy $v e^{-v} = 1/c$. Since $\max_{v\ge 0}ve^{-v}=1/e$, the iteration remains bounded for $c>e$ but diverges for $c<e$. This suggests a BP recovery threshold
\[
d_{\mathrm{BP}}(k)\sim e(k-1),
\]
with the divergence below the threshold signaling amplification of initially weak information toward almost-exact recovery.

We emphasize that this calculation is heuristic, and a rigorous analysis of the BP algorithm is beyond the scope of this paper. Moreover, a predicted BP threshold does not establish a computational lower bound for general efficient algorithms. Nonetheless, these calculations provide some evidence that the efficient recovery threshold scales as $\Theta(k)$, suggesting that the Incidence Matrix algorithm is order-optimal in the large-$k$ limit among polynomial-time algorithms.

\section{Detection}
\label{sec:detection}
We next study the hypothesis testing (\emph{detection}) problem between the planted law $\P_m$ and the null law $\mathbb{Q}_s$, both conditioned on having $s=m+n$ hyperedges. A test $\phi(G)\in\{0,1\}$ achieves \emph{strong detection} if its total error $\P_m(\phi=0)+\mathbb Q_s(\phi=1)$ tends to $0$, whereas detection is \emph{impossible} if this sum tends to $1$ for every test. By Neyman--Pearson, the optimal error sum is $1-d_{\mathrm{TV}}(\P_m,\mathbb Q_s)$, and by Cauchy--Schwarz, $d_{\mathrm{TV}}(\P_m,\mathbb Q_s)\le \frac12\sqrt{\chi^2(\P_m\|\mathbb Q_s)}$. Because both models have identical edge counts, a trivial total-edge test fails. Nevertheless, detection in this setting is much easier than recovery. At any fixed $d$, a positive fraction of vertices remain isolated under $\mathbb{Q}_s$. Even above the isolation threshold, planting reduces degree fluctuations because the matching contributes exactly one to every vertex degree. A test based on the empirical degree variance achieves strong detection whenever \(d=o(\sqrt n)\). Conversely, when $d=\omega(\sqrt n)$, $d_{\mathrm{TV}}(\P_m, \mathbb Q_s)$ tends to zero, so every test
has a sum of type I and type II errors tending to one. Finally, at the critical scale $d\sim c\sqrt n$, the second moment of the likelihood ratio remains bounded, which rules out strong detection.

Recall $N = n^k$, $s  = m+n$, $d = m/n$, and $\lambda = s/n = d+1$. We start by showing that the isolated-vertex test succeeds up to the classic Erd\H{o}s--R\'enyi isolation threshold $\lambda \approx \log n$.

\subsection{Detection by isolated vertices}
We declare null if there is an isolated vertex and planted otherwise. Under \(\P_m\), this rule is always correct because every vertex belongs to its planted edge. It remains to find when the null has an isolated vertex with high probability. A fixed vertex $v$ belongs to $b:=N/n = n^{k-1}$ possible hyperedges. It is isolated precisely when all \(s\) chosen edges avoid those \(b\) edges. Thus, for \(s\le N-b\),
\[
a_n:=\mathbb Q_s(D_v=0)
=\frac{\binom{N-b}{s}}{\binom Ns}
=\prod_{j=0}^{s-1}\left(1-\frac {b}{N-j}\right).
\]
Around the proposed threshold, \(s=O(n\log n)\). In this range, \(b/(N-j)=1/n+O(j/(nN))\). Taking logarithms and using \(\log(1-x)=-x+O(x^2)\) gives $\log a_n=-s/n+
O\!\left(s^2/(nN)+s/n^2\right)
=-\lambda+o(1)$. If \(I\) counts isolated vertices in one part \(V_1\), then $\E_{\mathbb Q_s}I=na_n
=\exp\!\bigl(\log n-\lambda+o(1)\bigr)$.
This explains the location of the threshold: at \(\lambda=\log n\), the expected number of isolated vertices in one part is of order one.

Now suppose \(\lambda\le\log n-w_n\) with \(w_n\to\infty\). Then \(\E I\to\infty\). To conclude that \(I>0\) with high probability, consider two distinct vertices \(u,v\in V_1\). No hyperedge can meet both, so their sets of incident possible edges are disjoint. Consequently,
\[
\mathbb Q_s(D_u=D_v=0)
=\prod_{j=0}^{s-1}\left(1-\frac{2b}{N-j}\right)
\le a_n^2,
\]
where the inequality uses \(1-2x\le(1-x)^2\). The isolation indicators therefore have nonpositive covariance (intuitively, forcing one vertex to be isolated leaves fewer vertices to absorb the $s$ edges), and $\Var_{\mathbb Q_s}(I)\le na_n=\E_{\mathbb Q_s}I$. By Chebyshev, $\mathbb Q_s(I=0) \to 0$. 

For fixed $d$, the same variance bound and the limit
$\E_{\mathbb Q_s}I/n\to e^{-(1+d)}$ give
$I/n\xrightarrow{\mathbb P}e^{-(1+d)}$.
By symmetry, this convergence holds in each part, and a union bound
over the fixed number $k$ of parts gives simultaneous convergence.
Thus the fraction of all $kn$ vertices that are isolated also converges
in probability to $e^{-(1+d)}$.

Now suppose \(\lambda\ge\log n+w_n\). The product formula gives \(a_n\le(1-1/n)^s\le e^{-\lambda}\), with \(a_n=0\) if \(s>N-b\). A union bound gives $\mathbb Q_s(\exists v:D_v=0)
\le k e^{-w_n} \to 0$. Thus above \(\log n+\omega(1)\), the isolation rule declares planted with high probability under both laws.

\subsection{Detection by degree fluctuations}
Motivated by \cite{berry2026} we consider the degree statistic
\[
T(G) = \frac{1}{kn} \sum_v D_v(D_v-1).
\]
A vertex of degree \(D_v\) contributes one for every ordered pair of distinct edges meeting there. Thus \(T\) counts how often pairs of edges meet, averaged over vertices. Since the mean degree is exactly \(\lambda=s/n\),
\[
\frac1{kn}\sum_v(D_v-\lambda)^2=T(G)+\lambda-\lambda^2.
\]
A small value of \(T\) means that the degrees are more evenly spread. Planting favors smaller values because the \(n\) matching edges cover each vertex exactly once. Declare planted if
\[
T(G)\le \tau_n,\quad
\tau_n=\frac{s(s-1)}{n^2}-\frac12\left(1-\frac1n\right)
\]
and null otherwise. If \(d=o(\sqrt n)\), each error probability is \(O_k((1+d)^2/n)=o(1)\).

First sample hyperedges independently with replacement ($s$ edges under the auxiliary null, and $M^*$ plus $m$ edges under the auxiliary planted law). In one part (take $V_i$), $r$ independent uniform endpoints $U_1,\ldots,U_r$ yield counts $C_v$ and ordered collisions
\[
A_r=\sum_{v\in V_i}C_v(C_v-1)=2\sum_{a<b}\mathbf{1}_{\{U_a=U_b\}},
\]
with $\E A_r={r(r-1)}/{n}$. Each part contributes $A_s$ under the auxiliary null, whereas under planting $D_v=1+C_v$ gives $\sum_v(1+C_v)C_v=A_m+2m$. Averaging over the $k$ parts yields auxiliary means
\[
\mu_0=\frac{s(s-1)}{n^2},\quad
\mu_1=\frac{m(m-1)}{n^2}+\frac{2m}{n},
\]
so $s=m+n$ gives $\mu_0-\mu_1=1-\frac{1}{n}$ and $\tau_n=(\mu_0+\mu_1)/2$. In the auxiliary model, distinct pair indicators in $A_r$ have zero
covariance: disjoint pairs are independent, and pairs sharing one index
both collide with probability $1/n^2$. Thus
$
\Var(A_r)
=4\binom r2\frac1n\left(1-\frac1n\right)$.
The contributions from the $k$ parts are independent, and the planted
term $2m$ is deterministic. Hence
\[
\Var_0(T)
=\frac{2s(s-1)}{kn^3}\left(1-\frac1n\right),\quad
\Var_1(T)
=\frac{2m(m-1)}{kn^3}\left(1-\frac1n\right).
\]
Under either auxiliary law, $\Var(T) = O_k((1+d)^2/n)$. Crossing the cutoff $\tau_n$ requires $T$ to deviate from its auxiliary mean by at least $(1-1/n)/2$, so Chebyshev's inequality bounds each auxiliary error probability by $O_k((1+d)^2/n)$. As in Lemma~\ref{lem:simplicity}, conditioning on distinct draws
and, in the planted model, avoidance of \(M^*\) gives the original laws. The conditioning event has probability \(1-O(s^2/N)=1-o(1)\)
because \(k\ge3\) and \(d=o(\sqrt n)\). Thus the same error bound holds under the original laws.

\subsection{Impossibility of detection}

In the fixed-edge setting, we give a direct alternative to the weighted Poisson argument of \cite{berry2026} by indexing perfect matchings via $n$-subsets of observed edges and tracking their hypergeometric overlap. Recall from the change-of-measure identity that
\[
L(G)=\frac{Z(G)}{\E_{\mathbb Q_s}Z(G)}, \quad
\chi^2(\P_m\|\mathbb Q_s)
=\frac{\operatorname{Var}_{\mathbb Q_s}Z(G)}
       {(\E_{\mathbb Q_s}Z(G))^2}.
\]
Thus, showing $d_{\mathrm{TV}}(\P_m,\mathbb Q_s)\to 0$ reduces to showing that $Z(G)$ concentrates around its mean under $\mathbb Q_s$.

For intuition, randomly order the $s$ edges of $G$ and consider two $n$-subsets of positions $I,J\subseteq[s]$ with overlap $R:=|I\cap J|=r$. Conditioned on the edges in $I$ forming a perfect matching, the $r$ shared edges are guaranteed to have distinct endpoints in every part. For $r$ independent uniform edges, this occurs with probability $((n)_r/n^r)^k$, so conditioning on $I$ boosts the probability that $J$ forms a matching by roughly
\[
B(r):=\left(\frac{n^r}{(n)_r}\right)^k \approx \exp\!\left(\frac{kr^2}{2n}\right)
\]
When $r\ll\sqrt{n}$, we have $B(r)\approx 1$ because $r$ random edges would not have collided anyway. Since $R\sim\operatorname{Hypergeometric}(s,n,n)$ has mean $\mu=\E R = n^2/s = n/(1+d)$, the typical overlap falls below the birthday scale $\sqrt{n}$ precisely when $d\gg\sqrt{n}$. We now show that \(d_{\mathrm{TV}}(\plantcond,\nullcond)\to0\) whenever \(d/\sqrt n\to\infty\). The proof reduces to showing that rare large overlaps do not dominate $\E[B(R)]$.

\begin{proof}
    Let \(A_I\) be the event that the edges in positions \(I\) form a perfect matching. Write $Z(G) = \sum_{|I| =n, I\subset[s]} \1_{A_I}$, and $\pi := \mathbb Q_s(A_I) = (n!)^k/(N)_n$ for a fixed subset $I$. Then ${\E_{\mathbb Q_s}Z(G)} = \binom s n \pi $ and $
    \E_{\mathbb Q_s}Z(G)^2 = \sum_{|I|=|J|=n}\mathbb Q_s(A_I\cap A_J)$. Then 
    \begin{align*}
        \E_{\mathbb Q_s}[L(G)^2] &= \frac{1}{\binom s n^2} \sum_{|I|=|J|=n} \frac{\mathbb Q_s (A_I \cap A_J) }{\pi^2}\\
        & = \E_{I,J}\left[\frac{\Pr(A_J\mid A_I,I,J)}{\pi}\right]\\
        & = \E_R \left[ \frac{\Pr(A_J \mid A_I, R)}{\pi} \right].
    \end{align*}
    Here $\Pr$ denotes the joint law of the randomly ordered edges under $\mathbb Q_s$ together with independent uniform $n$-subsets $I,J\subseteq[s]$. By symmetry, the conditional probability depends on \(I,J\) only through \(r=|I\cap J|\). Fix \(I,J\) with this overlap and condition on \(A_I\). We count the ways to fill the \(n-r\) positions in \(J\setminus I\) so that \(A_J\) occurs. The number of legal completions is $h_{n-r} ((n-r)!)^k$ where $h_{n-r}\in[0,1]$ is the fraction of perfect matchings on the remaining $n-r$ vertices in each part that avoid the $n-r$ edges in $I\setminus J$. Hence $\Pr(A_J | A_I, R = r) = \frac{h_{n-r}((n-r)!)^k}{(N-n)_{n-r}}$ and thus
    \[
       \frac{\Pr(A_J | A_I, R = r)}{\pi} = h_{n-r} \frac{(N)_n}{(N-n)_{n-r}(n)_r^k} = h_{n-r} \underbrace{\frac{(N)_n}{N^r (N-n)_{n-r}}}_{(1)} \underbrace{\left(\frac{n^r}{(n)_r} \right)^k}_{B(r)}.
    \]
    For $(1)$, the first $r$ factors satisfy $(N-j)/N\le 1$, and each of the remaining $n-r$ factors satisfies $(N-r-j)/(N-n-j)\le 1+O(n/N)$, so $(1)\le (1+O(n/N))^n=1+O(n^{2-k})$. Hence $\Pr(A_J|A_I, R =r) /\pi \le (1 +O(n^{2-k}))B(r)$. Now we bound $\E[B(R)]$ in two pieces ($\E[B(R)] = \E[B(R)\1_{R\le t}] + \E[B(R)\1_{R > t}]$). Now $\mu = \E R = n/(1+d)$, when $d \gg \sqrt{n}$ we have $\mu = o(\sqrt{n})$. Choose $t \in \mathbb Z$ between $\max(1,\mu)$ and $\sqrt{n}$ for example the floor of the geometric mean ($t = \lfloor \max(1,\mu)^{1/2} n^{1/4} \rfloor$) so that $\mu/t \to 0$ and $t^2 /n \to 0 $.

    \casebox{R \leq t}
    \[
    B(r) = \prod_{j=0}^{r-1} \left( \frac{n}{n-j}\right)^k = \prod_{j=0}^{r-1} \left( 1- \frac{j}{n}\right)^{-k}.
    \]
    Hence, $\log B(r) = k \sum_{j=0}^{r-1} (-\log (1-j/n))$. For $r \le t \ll n$ we have $j/n =o(1)$, so $-\log(1-j/n) = j/n + O(j^2/n^2) = O(j/n)$. Thus 
    \[
    \log B(r) = O_k(r^2/n) \le O_k(t^2/n)  = o(1).
    \]
    So $B(r) \le e^{o(1)} = 1 + o(1)$ for every $r \le t$ so $\E[B(R)\1_{\{R\le t\}}] \le 1+ o(1)$.
    
    \casebox{R > t}\\
    Using $(n)_r^{1/r} \ge (n!)^{1/n}$, $n! \ge (n/e)^n$ we have $(n)_r \ge (n/e)^r$. Hence,
    \[
    B(r) = \left( \frac{n^r}{(n)_r}\right)^k \le e^{kr}.
    \]
    For the hypergeometric tail bound $\Pr(R \ge r)$ we can simply use that there must be a $r$ sized subset and union bound over them.
    \[
    \Pr(R \ge r) \le \binom n r \frac{\binom{s-r}{n-r}}{\binom s n } \le \left(\frac{en}{r}\right)^r\left(\frac{n}{s} \right)^r = \left(\frac{e\mu}{r} \right)^r.
    \]
    Hence,
    \[
    \E[B(R)\1_{\{R > t\}}] = \sum_{r>t} B(r) \Pr(R=r) \le \sum_{r>t} e^{kr} \Pr(R \ge r) \le \sum_{r>t} \left(\frac{e^{k+1}\mu}{r}\right)^r.
    \]
    As $r>t\ge 1$ and $\mu/t \to 0$, for large $n$ we have $e^{k+1}\mu/r \le e^{k+1}\mu/t < 1/2$, so the sum is $O(\mu/t)=o(1)$. Hence,
    \[
    \E_{\mathbb Q_s}[L(G)^2] \le (1+O(n^{2-k}))(1+o(1)+o(1)) = 1+o(1).
    \]
    Thus $\chi^2(\P_m\|\mathbb Q_s) \to 0$ and $d_{\mathrm{TV}}(\P_m, \mathbb Q_s) \to 0$.
\end{proof}

\begin{remark}
    The scale \(\sqrt n\) also separates two regimes for the matching
    count under \(\mathbb Q_s\). When \(d\gg\sqrt n\), \(Z(G)\)
    concentrates around its mean in relative terms, whereas when
    \(d\ll\sqrt n\), \(Z(G)/\E_{\mathbb Q_s}Z(G)\to0\) in probability.
    Note that at \(d=\Theta(\sqrt n)\), the mean
    \(\E_{\mathbb Q_s}Z(G)=n^{n/2}e^{O(n)}\) is already
    super-exponentially large.
\end{remark}

\subsection{No strong detection at the critical scale}

Suppose $d\sim c\sqrt n$ for a fixed $c>0$. We show that no test
achieves strong detection. Recall that the overlap $R$ has mean
$\mu=n/(1+d)\sim\sqrt n/c$. Choose a constant $A>2e^{k+1}/c$
and set $t=\lfloor A\sqrt n\rfloor$. For $r\le t$, the estimate
$\log B(r)=O_k(r^2/n)$ gives $B(r)=O_{k,c}(1)$. For $r>t$,
we have $e^{k+1}\mu/r\le 1/2$ for all sufficiently large $n$,
so the tail bound from the preceding proof gives $\E[B(R)\mathbf 1_{\{R>t\}}] \le \sum_{r>t}2^{-r} = o(1)$. Consequently, $\E_{\mathbb Q_s}[L^2]=O_{k,c}(1)$. Now let $E_n$ be the event that a test declares planted. Cauchy--Schwarz gives 
\[
\P_m(E_n)=\E_{\mathbb Q_s}[L\mathbf 1_{E_n}]\le (\E_{\mathbb Q_s}[L^2]\,\mathbb Q_s(E_n))^{1/2},
\] 
so $\mathbb Q_s(E_n)\to 0$ implies $\P_m(E_n)\to 0$ (i.e., $\P_m$ is contiguous with respect to $\mathbb Q_s$). Thus no sequence of tests can
make both error probabilities tend to zero.

\section{Conclusions and future work}
\label{sec:conclusion}

In this paper we studied the problem of recovering a planted perfect matching from a noisy hypergraph. We provide sufficient conditions and necessary conditions for exact and almost-exact recovery. The conditions almost match under the unweighted observation model. We further characterize the partial-recovery regime under the unweighted model.  We also analyze two efficient algorithms and provide sufficient conditions for them to achieve exact/almost-exact recovery. We also briefly study the related detection problem and establish $\sqrt{n}$ as the average noise degree threshold for strong detection. Our results leave several open questions for future work. 
\begin{enumerate}
    \item \textbf{The recovery threshold at fixed \(k\).}
    For \(k=3\), the degree-refined recovery bound and the joint-degree
    converse place the transition between approximately \(6.65849\)
    and \(6.73061\). Can one identify a sharp threshold for each fixed
    \(k\ge3\) and determine its location?
    \item \textbf{The reach of local conditioning.}
    \label{q:local-conditioning}
    How far can the converse bound be pushed by conditioning on successively larger neighborhoods? For \(k=3\), the rigorous joint-degree bound
    gives \(6.73061\), the star calculation predicts approximately
    \(6.714\), and the cavity calculation predicts approximately \(6.70\).
    Can one justify the neighborhood exponents at every fixed depth,
    identify their limit as the depth grows, and determine whether it
    equals the recovery threshold?
    \item \textbf{The shape of the MMSE curve.}
    \label{q:mmse_shape}
    For fixed \(k\ge3\), does \(d_n[1-\operatorname{MMSE}_n(d_n)]\) converge to a limiting constant as \(d_n\to\infty\)? At the other end of the curve, does the limiting MMSE jump when almost-exact recovery first fails or rise continuously? A related motivation is the first-order algorithmic
    transition found in the weighted hypergraph model
    of~\cite{lenka_2022}.
    \item \textbf{The role of edge weights.}
    Our weighted recovery bound involves the Bhattacharyya affinity
    \(B(P,Q)\), while the converse involves \(D_{\mathrm{KL}}(P\|Q)\).
    Are there natural families of weight distributions for which one
    can obtain matching conditions? When \(d_n\to\infty\), how does
    weight information affect the decay of the recoverable overlap?
    
\end{enumerate}

\section*{Disclosure of AI Use}

GPT-6 assisted with numerical calculations for the deeper
neighborhood refinements and with the heuristic
belief-propagation analysis. AI tools also assisted with editing. The authors have checked and
substantially revised the AI-generated material and take
full responsibility for the contents of this paper.

\section*{Acknowledgments}
We thank Jeff Kahn for his insightful comments on the connection between
our work and Shamir's problem, and for the helpful discussions on proof
techniques.

\label{section--References}
\bibliographystyle{alpha}
\bibliography{ref}

\clearpage
\appendix
\section{Proofs}
\label{app:proofs}
\subsection{Auxiliary models and conditioning on the edge count}
\label{app:auxcond}
Fix \(m\ge 0\) and let \(s=m+n\) and \(N=n^k\). Let $\nullaux$
be the with-replacement null law formed by \(s\) independent uniform draws from
\([n]^k\), and let $\plantaux$ be the with-replacement planted
law formed by adding \(m\) independent uniform draws from \([n]^k\) to a
uniformly chosen perfect matching \(M^*\).

\begin{lemma}[Conditioning on simplicity]\label{lem:simplicity}
Let \(S_{\mathrm{null}}\) be the event that the \(s\) draws under
$\nullaux$ are distinct, and let \(S_{\mathrm{pl}}\) be the
event that the \(m\) noise draws under $\plantaux$ are
distinct and disjoint from \(M^*\). Then
\[
 \nullaux(S_{\mathrm{null}}^c)\le \frac{\binom{s}{2}}{N},
 \quad
 \plantaux(S_{\mathrm{pl}}^c)\le \frac{\binom{m}{2}+mn}{N}
\]
and both bounds are at most \(\frac{s^2}{2N}\). Conditioned on
\(S_{\mathrm{null}}\) and \(S_{\mathrm{pl}}\), the laws
$\nullaux$ and $\plantaux$ coincide with
the simple models $\nullcond$ and $\plantcond$, respectively.
Consequently, for either simple-auxiliary pair ($\P_{\mathrm{simple}}, \P$) with corresponding event \(S\), whenever \(s^2 < 2N\) and \(F\ge 0\),
\[
 \E_{\mathrm{simple}}[F]
 =\frac{\widetilde{\mathbb{E}}[F\mathbf{1}_S]}{\widetilde{\mathbb{P}}(S)}
 \le \frac{\widetilde{\mathbb{E}}[F]}{\widetilde{\mathbb{P}}(S)}
 \le \frac{\widetilde{\mathbb{E}}[F]}{1-s^2/(2N)}
\]
In particular, taking \(F=\mathbf{1}_B\) gives
\(\mathbb{P}_{\mathrm{simple}}(B)\le \widetilde{\mathbb{P}}(B)/(1-s^2/(2N))\),
and whenever \(s^2/N=o(1)\) we have \(1/\widetilde{\mathbb{P}}(S)=1+O(s^2/N)=1+o(1)\).
\end{lemma}

\begin{proof}
Each pair of independent uniform draws from \([n]^k\) collides with probability
\(1/N\), and each noise draw hits \(M^*\) with probability \(n/N\). A union
bound gives \(\widetilde{\mathbb{Q}}_s(S_{\mathrm{null}}^c)\le \binom{s}{2}/N\)
and \(\widetilde{\mathbb{P}}_m(S_{\mathrm{pl}}^c)\le (\binom{m}{2}+mn)/N\).
Since \(\binom{m}{2}+mn=\binom{s}{2}-\binom{n}{2}\le \binom{s}{2}\le s^2/2\),
both failure probabilities are at most \(s^2/(2N)\). Conditioned on
\(S_{\mathrm{null}}\) (resp.\ \(S_{\mathrm{pl}}\)), the unordered set of
draws is uniform over all \(s\)-subsets of \([n]^k\) (resp.\ all \(m\)-subsets
of \([n]^k\setminus M^*\)), yielding \(\mathbb{Q}_s\) (resp.\ \(\mathbb{P}_m\)).
The inequality for \(F\ge 0\) then follows immediately from
\(F\mathbf{1}_S\le F\) and \(\widetilde{\mathbb{P}}(S)\ge 1-s^2/(2N)\).
\end{proof}

\subsection{Derivation of the elementary first-moment bound}
\label{app:first-moment-threshold}

Write $\varphi_{k,d}(\alpha)=\alpha \log (d/D_k(\alpha))$ where $D_k(\alpha) 
=e^{k-1}\alpha^{-(k-2)}
(1-\alpha)^{(1-\alpha)/\alpha}$ for $0<\alpha \le 1$ with the value $\alpha=1$ defined by continuity. So if $d <\inf_{\alpha\in(0,1]}D_k(\alpha)$ then $
\varphi_{k,d}(\alpha)<0$ for every $\alpha>0$. Hence, $d_{\mathrm{FM}}(k)
=\inf_{0<\alpha\le1}
D_k(\alpha)$. For $k\ge3$
the minimizing point is interior. Since
\[
\partial_\alpha\varphi_{k,d}(\alpha)
=\log\!\left(d\alpha^{k-2}(1-\alpha)\right)
\]
the tangency equations $\varphi=\partial_\alpha\varphi=0$ yield
\[
d=\frac1{\alpha^{k-2}(1-\alpha)},
\quad -\log(1-\alpha)=(k-1)\alpha
\]
The latter equation has a unique solution $\alpha_k\in(0,1)$.
Numerical solution at $k=3$ gives
$\alpha_3\approx0.7968121300$ and
$d_{\mathrm{FM}}(3)\approx6.1765546095$. For the large-$k$ expansion, put $a=k-1$ and $y=1-\alpha_k$.
The nontrivial root lies in $(0,1/a)$ and satisfies
\[
y=e^{-a}e^{ay}=e^{-a}+O(ae^{-2a})
\]
Consequently,
\[
\log d_{\mathrm{FM}}(k)
=-\log y-(a-1)\log(1-y)
=a-y+O(ay^2)
\]
and exponentiating gives
\[
d_{\mathrm{FM}}(k)=e^a-1+O(ae^{-a})
\]
For the weighted bound, condition on $(G,M^*)$ and fix a feasible
matching $M$ with $\rho(M,M^*)=t$. The shared edges cancel in the
likelihood ratio. The $t$ weights on $M\setminus M^*$ have law $Q$,
and the $t$ weights on $M^*\setminus M$ have law $P$, all independently.
Writing $L=dP/dQ$, Markov's inequality gives
\[
\begin{aligned}
\mathbb P\!\left(w_Y(M)\ge w_Y(M^*)\mid G,M^*\right)
&\le \mathbb E\!\left[
  \left(\frac{w_Y(M)}{w_Y(M^*)}\right)^{1/2}
  \,\middle|\,G,M^*\right] \\
&=\left(\mathbb E_Q[L^{1/2}]\,\mathbb E_P[L^{-1/2}]\right)^t
=B(P,Q)^{2t}
\end{aligned}
\]
where $\mathbb E_P[L^{-1/2}]=\mathbb E_Q[L^{1/2}]=B(P,Q)$.
Summing over the $Z_t(G)$ feasible alternatives gives
\[
\mathbb E[\widetilde Z_t\mid G,M^*]\le B(P,Q)^{2t}Z_t(G)
\]
Taking expectations yields
$\mathbb E\widetilde Z_t\le A_t(dB(P,Q)^2)$.
The first-moment bound from Section~\ref{sec:elementary-recovery}
therefore gives exact recovery whenever $dB(P,Q)^2<d_{\mathrm{FM}}(k)$.

\subsection{Log Recovery Refinement}
\label{app:log-refine}
Recall
\[
\mathbb E_m Z_t
\le A_{t,m}
:=\binom nt(t!)^{k-1}\frac{(m)_t}{(N-n)_t}
\]
$$
(m)_t=m^t\prod_{j=0}^{t-1}\left(1-\frac jm\right),
\quad
(N-n)_t=(N-n)^t\prod_{j=0}^{t-1}\left(1-\frac{j}{N-n}\right)
$$
Taking logs and dividing by \(n\),
$$
\begin{aligned}
\frac1n\log A_{t,m}
={}&\underbrace{\frac1n\log\left[\binom nt(t!)^{k-1}
\left(\frac{m}{N-n}\right)^t\right]}_{(1)}\\
&+\underbrace{\frac1n\sum_{j=0}^{t-1}\log\left(1-\frac jm\right)}_{(2)}
-\underbrace{\frac1n\sum_{j=0}^{t-1}\log\left(1-\frac{j}{N-n}\right)}_{(3)}
\end{aligned}
$$
It follows that $(1)$ yields the rate function $\varphi_{k,d}(\alpha)+o(1)$, and if \(m/n\to d\) and \(t/n\to\alpha\), then (2) converges to \(\int_0^\alpha\log(1-x/d)\,dx\), where the assumption \(d>\alpha\) keeps the logarithm away from its singularity. $(3)$ vanishes, since \(j\le n\) while \(N-n\) is of order \(n^k\) and \(|\log(1-u)|\le2u\) for \(0\le u\le1/2\):
$$
\frac1n\sum_{j=0}^{t-1}
\left|\log\left(1-\frac{j}{N-n}\right)\right|
=O\left(\frac{t^2}{n(N-n)}\right)=o(1)
$$
The correction comes from the substantial depletion of the \(m\) available noise edges, contrasted with the change to the much larger \(N-n\). The integral computation yields:
$$
\psi_{k,d}(\alpha)
=(k-2)\alpha\log\alpha
-(1-\alpha)\log(1-\alpha)
-k\alpha+d\log d-(d-\alpha)\log(d-\alpha)
$$
More precisely, writing \(r=m/n\) and \(\alpha=t/n\), the preceding
estimates give
\[
 \frac1n\log A_{t,m}
 =\psi_{k,r}(\alpha)+O\!\left(\frac{\log n}{n}\right)
\]
uniformly for \(\beta\le\alpha\le1\) and \(r\) in a fixed compact
neighborhood of \(d\) contained in \((1,\infty)\). Indeed, Stirling's
estimate in (1) is uniform in this range, and the integrand
\(x\mapsto\log(1-x/r)\) in (2) has uniformly bounded derivative
on \([0,1]\). For \(1<d<d_{\mathrm{cond}}(k)\), we have
\(\max_{\alpha\in[\beta,1]}\psi_{k,d}(\alpha)<0\).
By joint continuity and compactness of \([\beta,1]\), there exist
\(c,\delta>0\) such that \(\psi_{k,r}(\alpha)\le -c\) for every
\(\alpha\in[\beta,1]\) whenever \(|r-d|<\delta\).
Finally, to compute \(d_{\mathrm{cond}}(k)\), observe that for $0 < \alpha < 1$
\[
 \partial_\alpha\psi_{k,d}(\alpha)
 =\log\!\bigl[\alpha^{k-2}(1-\alpha)(d-\alpha)\bigr],
 \quad
 \partial_d\psi_{k,d}(\alpha)
 =\log\frac{d}{d-\alpha}>0
\]
For \(d\) in a bounded neighborhood of the threshold,
\(\psi_{k,d}(\alpha)/\alpha=(k-2)\log\alpha+O(1)\) as
\(\alpha\downarrow0\), and \(\partial_\alpha\psi_{k,d}(\alpha)\to-\infty\)
as \(\alpha\uparrow1\). Thus the first zero at positive \(\alpha\)
occurs at an interior maximum, where
\(\psi_{k,d}(\alpha)=\partial_\alpha\psi_{k,d}(\alpha)=0\).
For \(k=3\), the stationarity equation gives
\(d=\alpha+1/[\alpha(1-\alpha)]\). Substitution into
\(\psi_{3,d}(\alpha)=0\) gives numerically $\alpha\approx0.77834147$, $d_{\mathrm{cond}}(3)\approx6.57456847$.

\subsection{Recovery refinement via vertex degrees}
\label{app:degree-recovery}
Fix $M^*$ and work under \(\plantaux\) along any
sequence \(m/n\to d>1\). Fix \(z>0\) and write
\(Y_i=\log(1+zw_i)\). For each planted edge \(i\), the variables
\(D_{i1},\ldots,D_{ik}\) are independent
\(\operatorname{Bin}(m,1/n)\) variables. Thus \(w_i\) converges in
distribution to \(W=\prod_{j=1}^k X_j\), where the \(X_j\) are
independent \(\operatorname{Pois}(d)\) variables. For two distinct
planted edges, the corresponding degrees within each part satisfy
\[
(D_{1j},D_{2j},m-D_{1j}-D_{2j})
\sim \operatorname{Mult}\left(m;\frac1n,\frac1n,1-\frac2n\right)
\]
The first two counts converge jointly to independent
\(\operatorname{Pois}(d)\) variables. By independence across parts,
\((w_1,w_2)\) therefore converges in distribution to two independent copies of \(W\). To then pass to expectations first observe that $0\le Y_i\le zw_i$ and $\widetilde{\E}_m[w_i^4]
=\left(\widetilde{\E}_m[D_{i1}^4]\right)^k=O(1)$
since \(m/n\) is bounded. Thus \(Y_1\) is uniformly integrable and so is \(Y_1Y_2\) by Cauchy--Schwarz. Hence, $\widetilde{\E}_m Y_1\to\E\log(1+zW)$ and $\Cov_{\plantaux}(Y_1,Y_2)\to0$. By exchangeability,
\[
\operatorname{Var}_{\plantaux}\left(\frac1n\sum_{i=1}^nY_i\right)
=
\frac1n\operatorname{Var}_{\plantaux}(Y_1)
+\frac{n-1}{n}\Cov_{\plantaux}(Y_1,Y_2)
\longrightarrow0
\]
Chebyshev's inequality now gives the claimed convergence for fixed \(z\). We now need to make the estimate uniform over \(\alpha=t/n\). Fix \(0<\beta<1\). As \(\alpha\) ranges over \([\beta,1]\),
the choice \(z=(\alpha/(d-\alpha))^{k-1}\) ranges over a compact
interval in \((0,\infty)\). For every \(w\ge0\),
\[
0\le \frac{\partial}{\partial\log z}\log(1+zw)
=\frac{zw}{1+zw}\le1
\]
Thus both the empirical average and its limiting expectation are \(1\)-Lipschitz in \(\log z\). Use a fixed finite grid of mesh
\(\delta\) in \(\log z\). Clearly the largest error converges to zero in
probability by the fixed-\(z\) result. Between grid points, the
error increases by at most \(2\delta\). Since \(\delta>0\) is
arbitrary, the convergence is uniform over the chosen interval. Finally, writing \(r=m/n\), Stirling's formula gives
\[
\frac1n\log\binom mt
=r\log r-\alpha\log\alpha-(r-\alpha)\log(r-\alpha)
+O\left(\frac{\log n}{n}\right)
\]
uniformly for \(\beta\le\alpha\le1\). Since \(r\to d>1\), replacing
\(r\) by \(d\) on the right incurs a uniform \(o(1)\) error.
With \(z=(\alpha/(d-\alpha))^{k-1}\), the deterministic terms then simplify to
\[
-\frac{k-1}{n}\log\binom mt-\alpha\log z
=(k-1)d\log\left(1-\frac{\alpha}{d}\right)+o(1)
\]
Combining this with the uniform empirical convergence proves the bound in~\eqref{eq:degree-rate-function} uniformly over
\(\beta n\le t\le n\).

\subsection{Peeling}
\label{app:peeling}

Write $B(v)$ for the planted edge containing $v$. A nonempty set $S\subseteq M^*$
is a \emph{stopping set} if every vertex of $U(S)=\bigcup_{B\in S}B$ lies in a
noise edge contained in $U(S)$. Let $R$ be the number of planted edges left at
termination. If $R>0$, these edges form a stopping set in the original graph,
since each remaining vertex retains its planted edge and at least one noise edge
within the remainder.

Let $N_s$ count stopping sets of size $s$. For fixed $S$ of size $s$, there are
$s^k-s$ possible noise edges in $U(S)$. At least $s$ of them must be present
to cover its $ks$ vertices. A union bound over choices of $s$ such edges gives,
with $p_n=d/n^{k-1}$,
\[
 \mathbb E N_s
 \le \binom ns\binom{s^k-s}{s}p_n^s
 \le \left[e^2d\left(\frac{s}{n}\right)^{k-2}\right]^s
\]
Since $k\ge3$, choose $\delta\in(0,1)$ with $e^2d\delta^{k-2}\le 1/2$.
For every $2\le s\le\delta n$, we have $\mathbb E N_s \le 2^{-s}$, while $\lim_{n\to\infty}\mathbb E N_s = 0$ for each fixed $s$. Since $N_1=0$ and $\sum_{s=2}^\infty 2^{-s} < \infty$, the dominated convergence theorem yields
\begin{equation}\label{eq:peeling-small-remainder}
 \mathbb P(1\le R\le\delta n)
 \le \mathbb P\!\left(\sum_{s=2}^{\lfloor\delta n\rfloor}N_s\ge1\right)
 \le \sum_{s=2}^{\lfloor\delta n\rfloor}\mathbb E N_s=o(1)
\end{equation}

For the tree calculation, say that every vertex has support to depth zero.
A vertex $v$ has support to depth $t+1$ if it has an incident noise edge $e$
such that, for each $w\in e\setminus\{v\}$, every vertex of
$B(w)\setminus\{w\}$ has support to depth $t$. The edge $e$ itself supplies
support at $w$. By induction, every vertex of a stopping set has support to
every depth, since at each step one may choose a noise edge internal to the set.

Fix $t$ and explore these tests from the $k$ vertices of one planted edge.
Stop if a new endpoint repeats a planted-edge label or if more than $L$ planted
edges have been seen. Before stopping, no previously exposed noise edge meets
the vertex being queried, since an edge entering $B(w)$ at $w$ leads to queries
only at its other vertices. Each earlier query has tested at most $n^{k-2}$
tuples through the current vertex, leaving $N=n^{k-1}+O_k(Ln^{k-2})$ untested
candidates. Conditionally on the history, the number present is $\operatorname{Bin}(N,p_n)$, which lies within $Np_n^2+|Np_n-d|=O_{k,d}(L/n)$ in total variation of $\operatorname{Pois}(d)$ by Le~Cam's inequality and standard Poisson coupling. Given this count, reveal the present
tuples in uniform order without replacement. At each reveal, only
$O_k(Ln^{k-2})$ choices hit a previously seen planted edge among the other
endpoints or use the same new planted edge twice. Thus the collision probability
per reveal is $O_k(L/n)$. With at most $kL$ queries and $O(L)$ reveals before
the cutoff, the exploration couples to independent $\operatorname{Pois}(d)$
offspring counts with error $O_{k,d}(L^2/n)$. The depth-$t$ tree is finite
almost surely, so letting $n\to\infty$ and then $L\to\infty$ removes the cutoff.

On this tree, a candidate noise edge requires $k-1$ independent support tests
in each of the $k-1$ planted edges it reaches. Thus, writing $a=(k-1)^2$ and
$u_t$ for the probability of support at one vertex, Poisson thinning gives
$\operatorname{Pois}(d u_t^a)$ successful candidates. The probability of at
least one success is $u_{t+1}=1-\exp(-d u_t^a)$, with $u_0=1$. The $k$ vertices
of the root planted edge use independent branches, so all have support to depth
$t$ with probability $u_t^k$. For a uniformly chosen $B\in M^*$, the coupling
and the stopping-set condition therefore give, for each fixed $t$,
\[
 \frac{\mathbb E R}{n}
 =\mathbb P(B\text{ remains at termination})\le u_t^k+o(1)
\]
If $d<d_{\mathrm{peel}}(k)$, then $1-\exp(-d u^a)<u$ for $0<u\le1$ by the
definition in Section~\ref{sec:peeling}. Hence $u_t$ decreases to zero, the
only fixed point. Taking $n\to\infty$ and then $t\to\infty$ gives
$\mathbb E R=o(n)$. Markov's inequality yields $\mathbb P(R>\delta n)=o(1)$,
which together with \eqref{eq:peeling-small-remainder} proves exact recovery.

Finally, substituting $x=-\log(1-u)$ in the definition of $d_{\mathrm{peel}}(k)$
gives the objective $g_a(x)=x/(1-e^{-x})^a$. Its logarithmic derivative is
$1/x-a/(e^x-1)$. By strict convexity, $e^x-1-ax$ changes sign from negative
to positive at its unique positive zero $x_a$. Thus $g_a$ is minimized at
$x_a$, and
\[
 e^{x_a}=1+a x_a,\quad
 d_{\mathrm{peel}}(k)=x_a\left(1+\frac{1}{a x_a}\right)^a
\]
For $k=3$ this gives $d_{\mathrm{peel}}(3)\approx3.50890133$. Let $L=\log a$. Since $L<x_a<2L$ for large $a$, the equation
$x_a=L+\log(x_a+a^{-1})$ gives $x_a=L+\log L+O(1)$.
Hence, $x_a/L\to1$, so
\[
 x_a-L-\log L=\log\!\left(\frac{x_a+a^{-1}}{L}\right)=o(1)
\]
To evaluate the threshold, observe that
\[
 1+\frac1{x_a}
 \le \left(1+\frac{1}{a x_a}\right)^a
 \le e^{1/x_a}
 =1+\frac1{x_a}+O(x_a^{-2})
\]
Multiplying by $x_a$ gives
$d_{\mathrm{peel}}(k)=x_a+1+O(x_a^{-1})=L+\log L+1+o(1)$.
Finally, $a=(k-1)^2$ gives $L=2\log k+o(1)$ and
$\log L=\log\log k+\log 2+o(1)$. Hence,
\[
 d_{\mathrm{peel}}(k)=2\log k+\log\log k+1+\log 2+o(1)
\]

\subsection{Incidence Matrix}
\label{app:incidence-matrix}

We give the full proof of the incidence-matrix recovery guarantee. \(m\) counts the
number of noise edges and we let 
\[
A\in\{0,1\}^{kn\times(n+m)}
\]
be the vertex--edge incidence matrix of the observed hypergraph. For every fixed $k\ge 3$ and $0\le d < (k-1)/4$ the incidence matrix \(A\) has full column rank over
\(\mathbb F_2\), and hence over \(\mathbb R\), with probability
\(1-o(1)\). Consequently, Gaussian elimination recovers the
planted perfect matching exactly with probability \(1-o(1)\).

\begin{proof}
Fix a constant \(\bar d\) satisfying $d<\bar d<\frac{k-1}{4}$. We first prove a uniform conditional statement for every integer
\(m\le\bar d n\), then remove the conditioning.

By relabeling the vertices within each part, we may assume that the planted edges are
\[
e_i^*=\{v_{1,i},\ldots,v_{k,i}\},
\quad i\in[n]
\]
Order the rows by vertex part and place the planted columns first. Then $A=[P\mid B]$, $P = [I_n | I_n | ... I_n]^\top$
where \(B\) contains the noise columns. We use this ordering in the analysis but the algorithm need not know which columns
are planted.

A kernel vector over \(\mathbb F_2\) can be written as
\((b,z)\in\mathbb F_2^n\times\mathbb F_2^m\).
Because the columns of \(P\) are linearly independent,
a nonzero kernel vector must have \(z\ne0\).
Thus it must select a nonempty subset of noise columns. For such a subset, let
\(\pi_j\in\mathbb F_2^n\) record the occupancy parities of its
endpoints in part \(V_j\). Its column sum is $Bz = (\pi_1, \pi_2,...,\pi_k)^\top$, and $Pb = (b,b,...,b)^\top$. Every sum of planted columns therefore has the same vector
stacked in all \(k\) parts. It can cancel the noise column sum
modulo two exactly when that sum has the same form
\[
A\binom bz=0
\quad\Longleftrightarrow\quad
\pi_1+b=\cdots=\pi_k+b=0
\quad\Longleftrightarrow\quad
\pi_1=\cdots=\pi_k=b
\]
Consequently, a nonempty noise subset can be completed to a
dependence if and only if its parity vectors agree across all
parts. The common value uniquely specifies the planted columns
to add. If the common value is zero, no planted columns are needed. Condition on \(m\). Under the auxiliary law
\(\widetilde{\mathbb P}_m\), sample \(m\) labeled noise tuples
independently and uniformly from \(V_1\times\cdots\times V_k\),
allowing repetitions and planted tuples. For a fixed subset of \(\ell\) labels, the parity vectors in
different parts are IID.
For \(\sigma\in\mathbb F_2^n\), define $p_\ell(\sigma)
:=
\mathbb P\!\left\{
\sum_{a=1}^{\ell}e_{X_a}=\sigma
\right\}$,
$q_\ell:=\max_{\sigma\in\mathbb F_2^n}p_\ell(\sigma)$,
where \(X_1,\ldots,X_\ell\) are independent and uniform on
\([n]\), and \(e_i\) is the \(i\)-th standard basis vector.
Put \(p_0(0)=1\). The agreement probability is
\[
a_\ell
:=
\widetilde{\mathbb P}_m\{\pi_1=\cdots=\pi_k\}
=
\sum_{\sigma\in\mathbb F_2^n}p_\ell(\sigma)^k
\]
The parity characterization and a union bound give
\begin{equation}
\widetilde{\mathbb P}_m
\{\ker_{\mathbb F_2}A\ne\{0\}\}
\le
\sum_{\ell=1}^{m}\binom m\ell a_\ell
\label{eq:incidence-kernel-union}
\end{equation}
We use the convention \(\binom m\ell=0\) for \(\ell>m\). Cauchy--Schwarz implies for $\ell\ge 1$
\[
p_{2\ell}(\sigma) = \sum p_\ell(\tau) p_\ell(\tau + \sigma) \le \left(\sum_\tau p_\ell(\tau)^2 \right)^{1/2} \left(\sum_\tau p_\ell(\sigma +\tau)^2 \right)^{1/2} = p_{2\ell}(0)
\]
Hence $q_{2\ell} = p_{2\ell} (0)$, so at every even time $\vec{0}$ is a most likely pattern. Also,
\[
p_{\ell+1}(\sigma) = \frac{1}{n}\sum_{i=1}^n p_\ell (\sigma + e_i) \le q_\ell
\]
so $q_{\ell+1} \le q_\ell$, the maximal point probability is nonincreasing in the number of endpoints. 

To bound \(p_{2r}(0)\), observe that all occupancies are even
only if the \(2r\) endpoint labels can be paired so that
the two endpoints in every pair coincide. There are
\((2r-1)!!\) pairings. For any fixed pairing, its \(r\)
coincidence requirements concern disjoint endpoint labels,
so their joint probability is \(n^{-r}\). A union bound gives
\begin{equation}
p_{2r}(0)\le\frac{(2r-1)!!}{n^r}
\label{eq:incidence-pairing}
\end{equation}

We will use both a blunt and a sharper bound on this probability. First as \((2r-1)!!\le(2r)^r\), for
\(2\le\ell\le n/4\), the even-time bound and monotonicity give
\begin{equation}
q_\ell
\le
\left(\frac{\ell}{n}\right)^{\lfloor\ell/2\rfloor}
\le
\left(\frac{\ell}{n}\right)^{\ell/3}
\label{eq:incidence-q-small}
\end{equation}
For odd \(\ell\), apply the even-time bound at \(\ell-1\)
and then replace \(\ell-1\) by \(\ell\) in the numerator.
The last inequality uses \(\lfloor\ell/2\rfloor\ge\ell/3\)
and \(\ell/n<1\). For the sharper inequality, use the two-sided Stirling formula $r!=\sqrt{2\pi r}\left(\frac re\right)^r e^{\varepsilon_r}$, $
\frac1{12r+1}<\varepsilon_r<\frac1{12r}$.
It yields
\[
(2r-1)!! =\frac{(2r)!}{2^r r!}
=\sqrt2\left(\frac{2r}{e}\right)^r
e^{\varepsilon_{2r}-\varepsilon_r}
\le\sqrt2\left(\frac{2r}{e}\right)^r
\]
Hence $p_{2\ell}(0)
\le
\sqrt2\left(\frac{2\ell}{en}\right)^\ell$. Finally, $a_\ell$ has the two bounds
\begin{align}
a_\ell
&\le q_\ell^{k-1}
\sum_\sigma p_\ell(\sigma)
=q_\ell^{k-1},
\label{eq:incidence-agreement-crude}\\
a_\ell
&\le q_\ell^{k-2}
\sum_\sigma p_\ell(\sigma)^2
=q_\ell^{k-2}p_{2\ell}(0)
\label{eq:incidence-agreement-sharp}
\end{align}
The second bound preserves the return-probability factor
needed for small subsets.

For \(\ell=1\), the parity pattern is uniform among
\(e_1,\ldots,e_n\), so $a_1=n^{1-k}$
Thus, uniformly for \(m\le\bar d n\), $\binom m1a_1\le\bar d\,n^{2-k}=o(1)$. These tuples are permitted only in the auxiliary model.

For \(2\le\ell\le\lfloor n/4\rfloor\), combine
\eqref{eq:incidence-q-small}, and
\eqref{eq:incidence-agreement-sharp} with
\(\binom m\ell\le(em/\ell)^\ell\). Uniformly for
\(m\le\bar d n\),
\begin{align}
\binom m\ell a_\ell
&\le
\left(\frac{e\bar d n}{\ell}\right)^\ell
\left(\frac{\ell}{n}\right)^{(k-2)\ell/3}
\sqrt2\left(\frac{2\ell}{en}\right)^\ell
=
\sqrt2\left[
2\bar d\left(\frac{\ell}{n}\right)^{(k-2)/3}
\right]^\ell
\label{eq:incidence-small-subsets}
\end{align}
Since \(\bar d<(k-1)/4\), the bracket is bounded above by
\[
2\bar d\,4^{-(k-2)/3}
<
\rho_k:=
\frac{k-1}{2}\,4^{-(k-2)/3}<1
\]
Indeed, \(\rho_3=4^{-1/3}<1\), and $\rho_{k+1}/\rho_k < 1$ for $k\ge 3$. For every fixed \(\ell\ge2\), the right-hand side of
\eqref{eq:incidence-small-subsets} tends to zero because
\((k-2)/3>0\). It is also bounded by the summable sequence
\(\sqrt2\,\rho_k^\ell\), independently of \(n\) and
\(m\le\bar d n\). More explicitly, for every fixed \(R\ge2\),
\[
\limsup_{n\to\infty}
\sup_{0\le m\le\bar d n}
\sum_{\ell=2}^{\lfloor n/4\rfloor}
\binom m\ell a_\ell
\le
\sqrt2\sum_{\ell=R+1}^{\infty}\rho_k^\ell
=
\frac{\sqrt2\,\rho_k^{R+1}}{1-\rho_k}
\]
The finitely many terms with \(\ell\le R\) vanish first.
Letting \(R\to\infty\), we obtain
\begin{equation}
\sup_{0\le m\le\bar d n}
\sum_{\ell=2}^{\lfloor n/4\rfloor}
\binom m\ell a_\ell=o(1)
\label{eq:incidence-small-sum}
\end{equation}

Now to handle large subsets choose the even integer $L:=2\lfloor n/8\rfloor=\frac n4+O(1)$.
For sufficiently large \(n\), \(L\ge2\), and every
\(\ell>\lfloor n/4\rfloor\) satisfies \(\ell\ge L\).
By monotonicity, the even-time maximum, and
\eqref{eq:incidence-pairing},
\[
q_\ell\le q_L=p_L(0)
\le\frac{(L-1)!!}{n^{L/2}}
\le\left(\frac Ln\right)^{L/2}
=
\exp\left\{-\frac{\log2}{4}\,n+O(1)\right\}.
\]
Using \eqref{eq:incidence-agreement-crude} and
\(\sum_{\ell=0}^m\binom m\ell=2^m\), it follows that
\[
\sum_{\ell=\lfloor n/4\rfloor+1}^{m}
\binom m\ell a_\ell
\le 2^m q_L^{k-1}
\le
\exp\left\{
n\log2\left(\bar d-\frac{k-1}{4}\right)+O_k(1)
\right\}
=o(1)
\]
uniformly for \(m\le\bar d n\). The exponent is strictly
negative because \(\bar d<(k-1)/4\). Combining proves
\begin{equation}
\sup_{0\le m\le\bar d n}
\widetilde{\mathbb P}_m
\{\ker_{\mathbb F_2}A\ne\{0\}\}=o(1)
\label{eq:incidence-aux-rank}
\end{equation}
By Lemma~\ref{lem:simplicity}, the bound
in~\eqref{eq:incidence-aux-rank} also holds under \(\plantcond\),
uniformly for \(m\le\bar d n\). Since \(m/n\xrightarrow{\mathbb P}d\)
and \(d<\bar d\), removing the conditioning as in
Section~\ref{sec:conditional-recovery} gives full column rank over
\(\mathbb F_2\) with high probability in the original model. Finally, full column rank over \(\mathbb F_2\) implies that some
\((n+m)\times(n+m)\) minor of the integer matrix \(A\)
has odd determinant. Its determinant is therefore nonzero
over \(\mathbb R\), proving full column rank over
\(\mathbb R\) as well. On the full-rank event, the planted indicator vector \(x^*\) is the unique solution to \(Ax^*=\mathbf1\) over \(\mathbb R\), and also the
unique solution over \(\mathbb F_2\). Gaussian elimination over
\(\mathbb F_2\) therefore efficiently returns \(x^*\) exactly.
\end{proof}

\subsection{Degree Converse Gap}
\label{app:degree-converse-gap}
With \(a=k-1\), $q = d^{-1}$, \(X_1,\ldots,X_k\) independent \(\operatorname{Pois}(d)\), and \(W=\prod_j X_j\), the degree-refined recovery function is
\begin{equation}
U_{k,d}(\alpha)
=ad\log(1-\alpha/d)
+\mathbb E\log\!\left[1+W\left(\frac{\alpha}{d-\alpha}\right)^a\right]
\label{eq:recovery-uexp}
\end{equation}
The recovery criteria is \(U_{k,d}(\alpha)<0\) for every \(0<\alpha\le1\), with the linear isolation property handling small exchanges. \(d_{\mathrm{deg}}^-(k)\) occurs when the maximum on the positive-\(\alpha\) branch reaches zero, where \(U_{k,d}(0)=0\) for every \(d\).
The degree-refined impossibility exponent is
\begin{equation}
h_k(d)=k\mathcal{L}(d)-(k-1)f(d)
\label{eq:converse-hexp}
\end{equation}
where $\mathcal{L}(d)=\mathbb E\log(1+X)$, $f(d)=(d+1)\log(d+1)-d\log d$. \(h_k(d)>0\) is the impossibility criterion, and \(h_k(d_{\mathrm{deg}}^+)=0\) is the boundary value. We simplify notation using $d_{\pm}:=d_{\mathrm{deg}}^\pm(k)$.

Let $X\sim\operatorname{Pois}(d)$ and
$M_r(d):=\mathbb E(X-d)^r$. We can compute $M_r(d)$ via the following recurrence
\[
M_r'(d)=-rM_{r-1}(d)+\frac{M_{r+1}(d)}d
\]
Starting from $M_0=1$ and $M_1=0$, this yields
\[
M_2=M_3=d,\quad
M_4=3d^2+d,\quad
M_5=10d^2+d,\quad
M_6=15d^3+25d^2+d
\]
The recurrence also shows by induction that $M_r$ is a polynomial of degree at most $\lfloor r/2\rfloor$. Let \(T=(X-d)/d\), the moments needed through order \(q^3\) are
\begin{equation}
\begin{aligned}
\mathbb E T^2 &= q,
&
\mathbb E T^3 &= q^2,
&
\mathbb E T^4 &= 3q^2+q^3,
\\
\mathbb E T^5 &= 10q^3+O(q^4),
&
\mathbb E T^6 &= 15q^3+O(q^4),
&
\mathbb E T^7 &= O(q^4)
\end{aligned}
\label{eq:poisson-central-moments}
\end{equation}
On \(\lvert T\rvert\le 1/2\), Taylor expansion through degree seven
has expected remainder \(O(\mathbb E T^8)=O(q^4)\) for all the functions
used below. The complement has exponentially small probability by a Poisson-Chernoff bound. Its contribution is also exponentially small
up to polynomial factors as on \(X>0\), $(d/X)^r\le d^r$, and $\lvert\log(X/d)\rvert\le X+d$ for $d \ge 1$ and all fixed raw Poisson moments are polynomial in \(d\).
The same tail argument applies to the Taylor polynomials and to
\((1+T)\log(1+T)\). Conditioning on \(X>0\) divides by \(1-e^{-d}\), which doesnt affect any
of the coefficients shown.

The Poisson identity
$\mathbb E[Xg(X)]=d\,\mathbb E[g(X+1)]$ implies $\mathcal{L}(d)=\frac1d\mathbb E[X\log X]$. Expanding $(1+T)\log(1+T)$ to order $q^3$ yields
\begin{align*}
\mathcal{L}(d)-\log d
&=\frac{\mathbb ET^2}{2}
-\frac{\mathbb ET^3}{6}
+\frac{\mathbb ET^4}{12}
-\frac{\mathbb ET^5}{20}
+\frac{\mathbb ET^6}{30}+O(q^4)\\
&=\frac q2+\frac{q^2}{12}+\frac{q^3}{12}+O(q^4)
\end{align*}
Now define the conditional moments
\[
\ell(d):=\mathbb E[\log(X/d)\mid X>0],
\quad
\mu_r(d):=\mathbb E[(d/X)^r\mid X>0]
\]
The same calculation gives
\begin{align}
\ell(d)&=-\frac q2-\frac{5q^2}{12}-\frac{3q^3}{4}+O(q^4),
\notag\\
\mu_1(d)&=1+q+2q^2+O(q^3),\quad
\mu_2(d)=1+3q+O(q^2),\quad
\mu_3(d)=1+O(q), \quad \mu_4(d) = 1 + O(q)
\label{eq:poisson-log-inverse-expansions}
\end{align}
Expanding
$f(d)=\log d+(q^{-1}+1)\log(1+q)$ gives
\[
f(d)=\log d+1+\frac q2-\frac{q^2}{6}
+\frac{q^3}{12}+O(q^4)
\]
Hence by definition (\ref{eq:converse-hexp})
\begin{equation}
h_k(d)=k\mathcal{L}(d)-(k-1)f(d)
=\log d-a+\frac q2+\frac{3k-2}{12}q^2
+\frac{q^3}{12}+O(kq^4)
\label{eq:degree-converse-expansion}
\end{equation}
We will also use the slope of this exponent. For any (integrable) function $g$
independent of $d$, differentiating its Poisson expectation and
reindexing the resulting sum gives, $
\frac{d}{dd}\mathbb E[g(X)]
=\mathbb E[g(X+1)-g(X)]$,
in particular,
\[
\mathcal{L}'(d)=\mathbb E\log\left(1+\frac1{X+1}\right)
\]
For each positive integer $r$, factorial cancellation gives
\[
\mathbb E\frac{1}{(X+1)\cdots (X+r)}=q^r\P(X\ge r)
\]
Moreover for $x\ge 0$,
\[
\frac1{(x+1)^2}-\frac1{(x+1)(x+2)}
\le\frac3{(x+1)(x+2)(x+3)}
\]
Also, $(x+1)^{-3} \le 6/[(x+1)(x+2)(x+3)]$. The first three inverse moments of $X+1$ are therefore $q(1-e^{-d})$, $q^{2}+O(q^3)$, and $O(q^3)$ respectively. Taylor expansion yields  $\mathcal{L}'(d)=q-q^2/2+O(q^3)$. Since $f'(d)=\log(1+q)$,
\begin{equation}
h_k'(d)=q-\frac{1}{2}q^2 + O(kq^3)
\label{eq:degree-converse-slope}
\end{equation}
For large $k$ the positive zero is unique. For $0<d\le k^2$, Jensen gives 
\[
h_k(d) \le \log(1+d) - ad\log(1+1/d) < 0
\]
Negativity follows from casework on $d$. For $d \le 1$ use $\log(1+d) \le d$ and $\log(1+1/d) \ge \log 2$. For $1 \le d \le k^2$, use $d\log(1+1/d) \ge \log2$ and $\log(1+d)\le \log(1+k^2)$. The slope in (\ref{eq:degree-converse-slope}) is positive for $d \ge k^2$. At $d = e^a + c$ with bounded $c$, 
(\ref{eq:degree-converse-expansion}) gives
\[
h_k(e^a + c) = \frac{c+1/2}{e^a} + O(k/e^{2a})
\]
The zero lies within $c = -1$ and $c = 0$. Evaluating at the $0$ gives $d_+ = e^a - \frac{1}{2} + O(k/e^a)$.  

Now we want to match this to the recovery exponent. We work on the window $e^a -2k \le d \le e^a + 1 $, where $q \sim e^{-a}$ and $kq \to 0$. We will verify that the first crossing lies in this window. Write $A = W(\alpha/(d-\alpha))^a$. Jensen's inequality and $\E W = d^k$ give
\[
U_{k,d}(\alpha) \le J_{k,d}(\alpha):= ad\log(1-\alpha/d) + \log(1+d\alpha^a (1-\alpha/d)^{-a})
\]
For $0<\alpha \le 1/4$, the positive term is at most $O(d\alpha^a) = o(\alpha)$, uniformly while the first term is at most $-a\alpha$. On $[1/4, 1-\varepsilon]$ with fixed $0<\varepsilon<3/4$, use $\log(1+e^u) \le \log(2) +\max(0,u)$ to get 
\[
J_{k,d}(\alpha) \le \log 2 + \max \{-a\alpha, a(1+\log \alpha - \alpha) + O(kq) \}
\]
The right side is negative for large $k$, since $1 + \log \alpha - \alpha <0$ uniformly on that interval. Thus a nonnegative max attained at $\alpha^* > 0$ must satisfy $\alpha^* = 1 -o(1)$. 

Differentiating (\ref{eq:recovery-uexp}) yields
\[
\partial_\alpha U_{k,d}(\alpha) = \frac{ad}{\alpha(d-\alpha)} \left(\E \frac{A}{1+A} - \alpha \right)
\]
At $\alpha = 1$ the left derivative is strictly negative, since $A/(1+A) < 1$. A nonnegative positive $\alpha$ maximum is therefore interior and satisfies the stationary equation $\delta:=1-\alpha^* = \E (1+A)^{-1}$ where $A$ is evaluated at $\alpha^*$. 

We now expand this stationary equation, let $B = (1-\alpha^* q) / \alpha^* = (1- \delta)^{-1} - q$. Conditional on $W > 0$, the $X_j$ remain independent each with the Poisson law conditioned on being positive. Since $A^{-1} = qB^a \prod_j(d/X_j)$ on that event,
\[
T_r:= \E[A^{-r}|W>0] = q^rB^{ar}\mu_r(d)^k
\]
A union bound gives $\P(W =0 ) \le ke^{-d}$. Using $(1+A)^{-1} \le A^{-1}$ on $W>0$ we have 
\[
\delta \le ke^{-d} + qB^a \mu_1(d)^k
\]
by splitting on $W = 0$. Initially $\delta = o(1)$ gives $B^a = e^{o(k)}$, and $\mu_1^k = e^{O(kq)}$. Thus $\delta \le ke^{-d} +qe^{o(k)}$ which implies $k\delta = o(1)$ because $q \sim e^{-(k-1)}$. It follows that $B^a = 1+o(1)$ so the same bound now gives $\delta = O(q)$. 

For $x\ge 0$, $x/(1+x) = x-x^2 + x^3/(1+x)$. On $W>0$ set $x = A^{-1}$, and we obtain from the stationary equation 
\[
\delta = T_1-  T_2 + O(T_3+ke^{-d})
\]
With $\delta = O(q)$, $T_1 = q +O(kq^2)$, $T_2 = O(q^2)$, $T_3 = O(q^3)$. Substituting $\delta = q + O(kq^2)$, so $B = 1 + O(kq^2)$. Using this improved estimate gives $T_1 = q + kq^2 + O(k^2q^3)$, $T_2 = q^2 + O(kq^3)$ and therefore 
\[
\delta = q + aq^2 + O(k^2q^3), \quad B =1+kq^2 + O(k^2q^3)
\]
where we expanded $B = 1 + \delta + \delta^2 - q + O(\delta^3)$. 

We now evaluate \(U_{k,d}\) at \(\alpha^*=1-\delta\).
For \(x\ge0\), Taylor's theorem applied to $\log(1+x)$ at $x = A^{-1}$ on $W>0$ gives
\[
\log(1+A)
=\log A+A^{-1}-\frac12A^{-2}+\frac13A^{-3}
+O(A^{-4})
\]
Since
\[
\mathbb E[\log A\mid W>0]
=\log d+a\log\alpha^*
-a\log(1-\alpha^*q)+k\ell(d)
\]
combining the logarithmic terms in
\eqref{eq:recovery-uexp} yields
\begin{equation}
U_{k,d}(\alpha^*)
=\log d+aG(\alpha^*)+k\ell(d)
+T_1-\frac12T_2+\frac13T_3+O(q^4)
\label{eq:recovery-height}
\end{equation}
where $
G(\alpha):=(q^{-1}-1)\log(1-\alpha q)+\log\alpha$. Here the Taylor remainder is \(O(T_4)=O(q^4)\), since
\(T_4=q^4B^{4a}\mu_4(d)^k\) and both factors following \(q^4\)
are bounded. On \(W=0\) the contribution is zero.
Replacing the prefactor \(\mathbb P(W>0)\) by \(1\) introduces
an error \(O(k^2e^{-d})=o(q^4)\), because
\(\mathbb P(W=0)\le ke^{-d}\) and
\(\mathbb E[\log(1+A)\mid W>0]=O(k)\). To expand \(G(\alpha^*)\), note that
\[
G(1)=-1+\frac q2+\frac{q^2}{6}+\frac{q^3}{12}+O(q^4),\quad
G'(1)=0,\quad
G''(1)=-\frac1{1-q},\quad
G'''(1)=2+O(q^2)
\]
The fourth derivative is bounded near \(1\). Thus, using
\(\delta=q+aq^2+O(k^2q^3)\),
\begin{align*}
G(\alpha^*)
&=G(1)-\frac{\delta^2}{2(1-q)}
-\frac{\delta^3}{3}+O(q^4)\\
&=-1+\frac q2-\frac{q^2}{3}
-\left(a+\frac34\right)q^3+O(k^2q^4)
\end{align*}
The last equality follows because $\delta^2=q^2+2aq^3+O(k^2q^4)$ and $\delta^3=q^3+O(kq^4)$.
Next, \(B=1+kq^2+O(k^2q^3)\) and
\eqref{eq:poisson-log-inverse-expansions} give
\[
B^a=1+akq^2+O(k^3q^3),
\quad
\mu_1(d)^k
=1+kq+\left(2k+\binom{k}{2}\right)q^2
+O(k^3q^3)
\]
The remainders are uniform since \(kq\to0\).
Substituting into \(T_r=q^rB^{ar}\mu_r(d)^k\) yields
\[
T_1=q+kq^2+\frac{3k^2+k}{2}q^3+O(k^3q^4),\quad T_2=q^2+3kq^3+O(k^2q^4),\quad T_3=q^3+O(kq^4)
\]
For \(T_2\), use
\(\mu_2(d)^k=1+3kq+O(k^2q^2)\) and
\(B^{2a}=1+O(k^2q^2)\). For \(T_3\),
\(B^{3a}\mu_3(d)^k=1+O(kq)\). Substituting these expansions and the expansion of \(\ell(d)\)
into \eqref{eq:recovery-height}, and using \(a=k-1\), gives
\[
U_{k,d}(\alpha^*)
=\log d-a+\frac q2+\frac{3k-2}{12}q^2
+\left(\frac1{12}+\frac{k(k-1)}2\right)q^3
+O(k^3q^4)
\]
Comparing with \eqref{eq:degree-converse-expansion}, we conclude
\begin{equation}
U_{k,d}(\alpha^*)
=h_k(d)+\frac{k(k-1)}{2d^3}
+O\!\left(\frac{k^3}{d^4}\right)
\label{eq:degree-exponent-comparison}
\end{equation}
Thus the two exponents agree through order \(d^{-2}\). 

Now we justify the window chosen for $d$. We first show that $U_{k,d}(\alpha) < 0$ for every $0<\alpha \le 1$ and $1 < d  \le e^a - 2k$, for sufficiently large $k$. For $1 < d \le a-1$, rewrite the Jensen bound as 
\[
J_{k,d}(\alpha) = a(d-1)\log(1-\alpha/d) + \log((1-\alpha/d)^a + d\alpha^a)
\]
The expression inside the second log is convex in $\alpha$ so we can bound it by $1+ \alpha[(1-1/d)^a + d - 1]$. Using $(1-1/d)^a \le (d-1)/d$ and $d+1 \le a$, the log is at most $\alpha a (d-1)/d$. Since $\log(1-x) < -x$ for $0<x<1$ and $a(d-1)>0$ the Jensen bound is strictly negative. For \(a-1\le d\le k\), the factor
\((1-\alpha/d)^{-a}\) is uniformly bounded on \(0\le\alpha\le1\).
Thus, on \(0<\alpha\le1/4\), the positive term in the original
expression for \(J_{k,d}\) is at most $O(k\alpha^a)=o(\alpha)$
since \(k\alpha^{a-1}\le k4^{-(a-1)}\to0\).
On \(1/4\le\alpha\le1\), that term is \(O(\log k)\).
The negative term satisfies
\[
ad\log(1-\alpha/d)\le-a\alpha
\]
which dominates the positive term in both ranges. Hence
\(J_{k,d}(\alpha)<0\) throughout \(1<d\le k\). For \(d\ge k\), \(J_{k,d}(\alpha)\) is nondecreasing in \(d\)
for each fixed \(\alpha\in(0,1]\). We can see this as the derivative of $d \log (1-\alpha /d)$ is nonnegative, using \(\log(1-x)+x/(1-x)\ge0\) for \(0\le x<1\), and the log-derivative of $d\alpha^a(1-\alpha/d)^{-a}$ is $(d-k\alpha)/[d(d-\alpha)] \ge 0$, and the omitted factors are positive. Hence we only need to prove negativity at \(d_0=e^a-2k\). Suppose \(J_{k,d_0}\) had a nonnegative maximum attained at
some \(\alpha_0>0\). The earlier localization argument gives
\(\alpha_0=1-o(1)\). For this calculation, put \(q=d_0^{-1}\) and $A_0(\alpha):=d_0\alpha^a(1-\alpha/d_0)^{-a}$. The same differentiation as for \(U_{k,d}\) gives
\[
\partial_\alpha J_{k,d_0}(\alpha)
=\frac{ad_0}{\alpha(d_0-\alpha)}
\left(\frac{A_0(\alpha)}{1+A_0(\alpha)}-\alpha\right)
\]
At \(1\) this derivative is strictly negative, so the maximum
is interior. Let $\delta_0 := 1-\alpha_0$ and $B_0:=\frac{1-\alpha_0q}{\alpha_0}$,
the stationary equation implies
\[
\delta_0=\frac1{1+A_0(\alpha_0)}
\le A_0(\alpha_0)^{-1}=qB_0^a
\]
Initially, \(\delta_0=o(1)\) gives \(B_0^a=e^{o(k)}\), so
\(\delta_0\le qe^{o(k)}\) and hence \(k\delta_0=o(1)\).
It follows that \(B_0^a=1+o(1)\), and the same inequality
now gives \(\delta_0=O(q)\). At this maximum, the definition of \(G\) gives the exact identity
\[
J_{k,d_0}(\alpha_0)
=\log d_0+aG(\alpha_0)+\log(1+qB_0^a)
\]
Since \(G'(1)=0\), \(\delta_0=O(q)\), and
\(B_0^a=1+O(kq)\), we have $G(\alpha_0)=-1+\frac q2+O(q^2)$ and $\log(1+qB_0^a)=q+O(kq^2)$. Consequently,
\[
J_{k,d_0}(\alpha_0)
=\log d_0-a+\left(\frac a2+1\right)q+O(kq^2)
\]
Now
\[
\log d_0-a=-\frac{2k}{e^a}+O(k^2/e^{2a}),
\quad
q=\frac1{e^a}+O(k/e^{2a})
\]
so
\[
J_{k,d_0}(\alpha_0)
=-\frac{3k-1}{2e^a}+O(k^2/e^{2a})<0
\]
for sufficiently large \(k\), a contradiction.
Together with monotonicity and the preceding bounds for \(d\le k\),
this proves $U_{k,d}(\alpha)\le J_{k,d}(\alpha)<0$ on the range $1<d\le e^a-2k$ for $0<\alpha\le1$.

At the other endpoint \(d=e^a\), take the test point
\(\alpha=1-q\), where now \(q=e^{-a}\).
The decomposition leading to \eqref{eq:recovery-height}
also applies at this point, without requiring stationarity.
Here
\[
G(1-q)=-1+\frac q2+O(q^2),
\quad
B=\frac1{1-q}-q=1+O(q^2)
\]
and therefore
\[
k\ell(d)=-\frac{kq}{2}+O(kq^2),
\quad
T_1-\frac12T_2+\frac13T_3=q+O(kq^2)
\]
It follows that $U_{k,e^a}(1-q)
=\frac q2+O(kq^2)>0$.

By localization, all nonnegative values with \(\alpha>0\)
lie in \([1/2,1]\), uniformly for \(d\in[e^a-2k,e^a]\).
The function
\(d\mapsto\max_{\alpha\in[1/2,1]}U_{k,d}(\alpha)\)
is continuous, negative at \(e^a-2k\) and positive at \(e^a\).
Thus the first recovery crossing \(d_-\) lies in this interval,
and its maximum is zero at an interior point \(\alpha^*\). Combining \eqref{eq:degree-exponent-comparison} with
\eqref{eq:degree-converse-expansion} gives
\[
0=\log(d_-/e^a)+\frac1{2d_-}+O(k/e^{2a})
\]
Since \(d_-\in[e^a-2k,e^a]\), this implies
\(\log(d_-/e^a)=O(e^{-a})\), hence \(d_-=e^a+O(1)\).
Expanding again,
\[
0=\frac{d_- - e^a+1/2}{e^a}+O(k/e^{2a})
\]
so \(d_- = e^a -\tfrac12+O(k/e^a)\). At \(d_-\), \eqref{eq:degree-exponent-comparison} gives
\[
h_k(d_-)
=-\frac{k(k-1)}{2d_-^3}
+O\!\left(\frac{k^3}{d_-^4}\right)<0
\]
for large \(k\), since \(k/d_-\to0\).
As \(h_k(d_+)=0\) and \(h_k\) is increasing in this window,
we have \(d_-<d_+\).
The mean value theorem therefore gives some
\(\xi\in(d_-,d_+)\) such that
\[
d_+-d_-
=\frac{h_k(d_+)-h_k(d_-)}{h_k'(\xi)}
=\frac{k(k-1)/(2d_-^3)+O(k^3/d_-^4)}{h_k'(\xi)}
\]
Both roots are \(e^a+O(1)\), so \(\xi=e^a+O(1)\) and
\eqref{eq:degree-converse-slope} yields
\(h_k'(\xi)=e^{-a}(1+O(e^{-a}))\).
Substituting these estimates and recalling \(a=k-1\), we obtain
\[
d_+-d_-
=\frac{k(k-1)}2e^{-2(k-1)}
+O\!\left(k^3e^{-3(k-1)}\right)
\]

\subsection{Typical Degree Statistics}
\label{app:typical-rigorous}
Fix \(k\ge3\), $M^*$ and a sequence \(m/n\to d>0\).
Use the distributions and events defined in
Section~\ref{sec:edge-degree-converse}. In the auxiliary models ($\plantaux, \nullaux$),
degrees and empirical edge profiles count edges with multiplicity. In each part, the noise degrees have distribution
\(\operatorname{Mult}(m;1/n,\ldots,1/n)\), independently across
parts. Thus a single noise degree converges to
\(\operatorname{Pois}(d)\), and the noise degrees at two distinct
vertices in the same part converge jointly to independent copies.
For each fixed degree \(a\), the corresponding indicators therefore
have covariance \(o(1)\). By exchangeability,
\[
\Var_{\plantaux}\bigl(\widehat\pi_{n,j}(a)\bigr)
=\frac1n\Var_{\plantaux}
  \bigl(\mathbf1_{\{\deg(v_1)=a\}}\bigr)
+\frac{n-1}{n}\Cov_{\plantaux}
  \bigl(\mathbf1_{\{\deg(v_1)=a\}},
        \mathbf1_{\{\deg(v_2)=a\}}\bigr)
=o(1)
\]
Hence \(\widehat\pi_{n,j}(a)\to\pi_d(a)\) in probability.
Restricting first to some finite set carrying arbitrarily high
\(\pi_d\)-mass gives
\(\|\widehat\pi_{n,j}-\pi_d\|_{\mathrm{TV}}\to0\) in probability. For the log-degree average, note that $\sum_{v \in V_j} \deg(v) = s$ in each part $V_j$. Thus, for every $L \ge 1$,
\[
\frac{1}{n}\sum_{v \in V_j} \log\deg(v)\,\mathbf{1}_{\{\deg(v) > L\}}
\le \frac{s}{n}\sup_{a > L}\frac{\log a}{a}
\]
which tends to zero as $L \to \infty$, uniformly for large $n$. For any fixed $L$, the truncated function $a \mapsto (\log a)\mathbf{1}_{\{a \le L\}}$ is bounded, so $\|\widehat\pi_{n,j} - \pi_d\|_{\mathrm{TV}} \xrightarrow{\plantaux} 0$ implies $\frac{1}{n}\sum_{v \in V_j} \log\deg(v)\,\mathbf{1}_{\{\deg(v) \le L\}} \xrightarrow{\plantaux} \sum_{a=1}^L \pi_d(a)\log a$. Letting $L \to \infty$ yields
\[
\frac{1}{kn}\log W(G) \xrightarrow{\plantaux} \mathcal{L}(d)
\]
A binomial Chernoff bound and a union bound over the $kn$ vertices give $\max_v \deg(v) \le C\log n$ with probability tending to one for every fixed $C > 0$. For the empirical edge profile, write
\[
\widehat R_n = \frac{n}{s}\,\widehat R_n^{\mathrm{plant}}
+ \frac{m}{s}\,\widehat R_n^{\mathrm{noise}}
\]
where $\widehat R_n^{\mathrm{plant}}$ and $\widehat R_n^{\mathrm{noise}}$ denote the empirical excess-degree profiles of the $n$ planted and $m$ labeled noise edges, respectively. At a single planted edge, the excess degrees of its $k$ endpoints are independent $\operatorname{Bin}(m,1/n)$ variables, so their joint law converges to $q^{\otimes k}$. At a single labeled noise edge, conditioning on its endpoints and removing it leaves one planted edge and $\operatorname{Bin}(m-1,1/n)$ other noise edges at each endpoint, independently across parts, so its excess-degree vector converges in law to $r^{\otimes k}$.

To establish concentration within each edge type, consider two distinct edges of the same kind. Two planted edges are automatically vertex-disjoint; two distinct labeled noise edges are vertex-disjoint with probability $(1-1/n)^k \ge 1 - k/n$. On this event, exposing the endpoints of the two edges leaves the remaining noise-edge counts at their endpoints in each part distributed as two cells of $\operatorname{Mult}(m;1/n,\dots,1/n)$ (for planted edges) or $\operatorname{Mult}(m-2;1/n,\dots,1/n)$ (for noise edges), independently across parts. In both cases, these counts converge jointly to independent $\operatorname{Pois}(d)$ variables. Consequently, for every fixed profile $x \in \mathbb{N}_0^k$, the indicators of observing profile $x$ at two distinct edges of the same kind have covariance $o(1)$. By the same exchangeability and variance calculation as above,
\[
\widehat R_n^{\mathrm{plant}}(x) \xrightarrow{\plantaux} q^{\otimes k}(x),\quad
\widehat R_n^{\mathrm{noise}}(x) \xrightarrow{\plantaux} r^{\otimes k}(x)
\]
Since $n/s \to \frac{1}{1+d}$ and $m/s \to \frac{d}{1+d}$, it follows that $\widehat R_n(x) \to R(x)$ in probability for every fixed $x \in \mathbb{N}_0^k$. Applying the same finite-set truncation argument as for $\widehat\pi_{n,j}$ upgrades this coordinatewise convergence to total variation:
\[
\|\widehat R_n - R\|_{\mathrm{TV}} \xrightarrow{\plantaux} 0
\]
Combining the degree-histogram, maximum-degree, empirical log-degree, and edge-profile bounds via a union bound, and choosing $\varepsilon_n \downarrow 0$ sufficiently slowly, we obtain $\plantaux(D_n \cap A_n) \to 1$. Lemma~\ref{lem:simplicity} then yields
\[
\plantcond(D_n \cap A_n) \longrightarrow 1
\]
For the joint null bound, work under $\nullaux$ and condition on the full degree sequence $\mathbf{t} = (t_{j,v})$. In each part $j$, the sequence of $s$ edge endpoints is a uniformly random permutation of the multiset in which each vertex $v \in V_j$ appears $t_{j,v}$ times, independently across parts. Assign each occurrence of $v \in V_j$ the color $t_{j,v} - 1$ (the excess degree). The empirical color distribution in part $j$ is then
\[
p_j(x) = \frac{x+1}{s}\,\#\{v \in V_j : t_{j,v} = x+1\}.
\]
Viewing the $k$ color sequences as the columns of an $s \times k$ array, each row is the excess-degree profile of a single edge. Independently for each $j$, there are $s! / \prod_a (s p_j(a))!$ equally likely color sequences for column $j$. For any feasible joint empirical profile $\gamma$ (having marginals $p_j$ and integer counts $s\gamma(x)$), there are $s! / \prod_x (s\gamma(x))!$ arrays with row counts $s\gamma(x)$. Dividing the favorable count by the total gives
\[
\nullaux(\widehat{R}_n = \gamma \mid \mathbf{t})
= \frac{\prod_{j=1}^k \prod_a (s p_j(a))!}{(s!)^{k-1}\prod_x (s\gamma(x))!}.
\]
On $D_n$, every vertex has degree at most $C\log n$, so at most $J_n = (1 + \lceil C\log n\rceil)^k$
distinct row profiles can occur. Applying Stirling's formula to each factorial, where the linear terms and $s\log s$ terms cancel, leaving the product distribution $\bigotimes_{j=1}^k p_j$ in the denominator, yields uniformly over $\mathbf{t} \in D_n$ and feasible $\gamma$,
\[
\log \nullaux(\widehat{R}_n = \gamma \mid \mathbf{t})
= -s\,D_{\mathrm{KL}}\!\left(\gamma \,\middle\|\, \bigotimes_{j=1}^k p_j\right)
+ O_k\bigl(J_n \log(s+1)\bigr).
\]
Since $J_n = O((\log n)^k)$, the error term is $o(n)$, and the total number of feasible profiles $\gamma$ is at most $(s+1)^{J_n} = \exp\{o(n)\}$. For $\mathbf{t} \in D_n$ and $\gamma \in A_n$, we have $\gamma \to R$ and $p_j \to c$ in total variation. We claim that, uniformly over such $\mathbf{t}$ and $\gamma$,
\[
D_{\mathrm{KL}}\!\left(\gamma \,\middle\|\, \bigotimes_{j=1}^k p_j\right)
\ge D_{\mathrm{KL}}(R \| c^{\otimes k}) - o(1).
\]
To see this, fix $L \ge 1$ and coarsen each part by merging all colors greater than $L$ into a single overflow class. By the log-sum inequality, the full KL divergence is bounded below by the resulting finite-alphabet divergence. For fixed $L$, every cell of the coarsened reference law $c^{\otimes k}$ has strictly positive mass, so this finite-alphabet divergence converges uniformly to its value at $(R, c^{\otimes k})$. As $L \to \infty$, these coarsened divergences increase monotonically to $D_{\mathrm{KL}}(R \| c^{\otimes k})$, which is finite because $q/c$ and $r/c$ are both bounded. Summing over all feasible $\gamma \in A_n$ now yields, uniformly over $\mathbf{t} \in D_n$,
\[
\nullaux(A_n \mid \mathbf{t})
\le (s+1)^{J_n}\exp\bigl\{-s\,D_{\mathrm{KL}}(R \| c^{\otimes k}) + o(n)\bigr\}
= \exp\bigl\{-n I_{\mathrm{edge}}(d) + o(n)\bigr\}.
\]
Since $D_n$ depends only on $\mathbf{t}$, averaging over $\mathbf{t} \in D_n$ gives
\[
\nullaux(D_n \cap A_n)
\le \nullaux(D_n)\exp\bigl\{-n I_{\mathrm{edge}}(d) + o(n)\bigr\}.
\]
The auxiliary degree-product calculation in Section~\ref{sec:typical}, together with $D_n \subseteq T_{\deg}$, gives $\nullaux(D_n) \le \exp\{-n I_{\deg}(d) + o(n)\}$. Finally, applying Lemma~\ref{lem:simplicity} to the joint event yields
\[
\nullcond(D_n \cap A_n)
\le (1+o(1))\nullaux(D_n \cap A_n)
\le \exp\bigl\{-n\bigl[I_{\deg}(d) + I_{\mathrm{edge}}(d)\bigr] + o(n)\bigr\}.
\]

\subsection{I--MMSE Relation}
\label{app:immse}
Since $p = u/n^{k-1}$, we have $u\,\frac{d}{du} = p\,\frac{d}{dp}$, so proving $-\frac{d}{dp}D_n(p) \ge \frac{n}{2p}\,A_n(p)$ in terms of $p$ immediately yields the desired inequality in $u$ (with a slight abuse of notation of $D_n$ and $A_n$).

Let $D_n(p) := D_{\mathrm{KL}}(\mathbb{P}_p \,\|\, \mathbb{Q}_p) = \mathbb{E}_{\mathbb{P}_p}[\log L_p(G)]$, where $L_p(G) := \frac{\mathbb{P}_p(G)}{\mathbb{Q}_p(G)} = \frac{Z(G)}{\mu(p)}$ and $N := |\mathcal{E}|$. Differentiating $D_n(p) = \sum_G \mathbb{P}_p(G)\log\frac{\mathbb{P}_p(G)}{\mathbb{Q}_p(G)}$ with respect to $p \in (0, 1)$ and using $\sum_G \mathbb{P}_p(G)\frac{d}{dp}\log \mathbb{P}_p(G) = \frac{d}{dp}\sum_G \mathbb{P}_p(G) = 0$ gives
\[
\frac{d}{dp} D_n(p) = \underbrace{\sum_G \left(\frac{d}{dp}\mathbb{P}_p(G)\right)\log L_p(G)}_{(1)} - \underbrace{\mathbb{E}_{\mathbb{P}_p}\!\left[\frac{d}{dp}\log \mathbb{Q}_p(G)\right]}_{(2)}
\]

For $(2)$, note that $\mathbb{Q}_p(G) = p^{|E(G)|}(1-p)^{N - |E(G)|}$, so $\frac{d}{dp}\log\mathbb{Q}_p(G) = \frac{|E(G)| - Np}{p(1-p)}$ and $\mathbb{E}_{\mathbb{P}_p}[|E(G)|] = n + (N-n)p = Np + n(1-p)$. It follows that $(2) =  n/p$.

For $(1)$, we unmarginalize $M^*$. Since the uniform prior $\mathbb{P}(M^*)$ does not depend on $p$, the log-derivative identity gives
\[
\frac{d}{dp}\mathbb{P}_p(G)
= \sum_{M^*} \mathbb{P}(M^*)\frac{d}{dp}\mathbb{P}_p(G \mid M^*)
= \sum_{M^*} \mathbb{P}_p(M^*, G)\,\frac{d}{dp}\log \mathbb{P}_p(G \mid M^*)
\]
where the sum is over matchings $M^* \subseteq G$ (so that $\mathbb{P}_p(G \mid M^*) > 0$). Substituting this into $(1)$,
\[
(1) = \sum_G \left(\frac{d}{dp}\mathbb{P}_p(G)\right)\log L_p(G)
= \mathbb{E}_{\mathbb{P}_p}\!\left[\left(\frac{d}{dp}\log \mathbb{P}_p(G \mid M^*)\right)\log L_p(G)\right]
\]
Conditioned on $M^*$, the edge indicators $G_e := \mathbf{1}_{\{e \in E(G)\}}$ satisfy $G_e = 1$ for $e \in M^*$, while $\{G_e : e \notin M^*\}$ are i.i.d.\ $\mathrm{Bern}(p)$. Hence, on the event $M^* \subseteq G$,
\[
\log \mathbb{P}_p(G \mid M^*) = \sum_{e \notin M^*} \bigl[G_e \log p + (1 - G_e)\log(1 - p)\bigr]
\]
and differentiating in $p$ yields the score
\[
\frac{d}{dp}\log \mathbb{P}_p(G \mid M^*)
= \sum_{e \notin M^*} \left(\frac{G_e}{p} - \frac{1 - G_e}{1 - p}\right)
= \sum_{e \notin M^*} \frac{G_e - p}{p(1 - p)}
\]
Since $\mathbb{E}_{\mathbb{P}_p}[G_e - p \mid M^*] = 0$ for every $e \notin M^*$, this score has mean zero under $\mathbb{P}_p$. Using $\log L_p(G) = \log Z(G) - \log \mu(p)$, the deterministic constant $-\log \mu(p)$ drops out of $(1)$, leaving
\[
(1) = \sum_{e \in \mathcal{E}} \mathbb{E}_{\mathbb{P}_p}\!\left[\mathbf{1}_{\{e \notin M^*\}}\,\frac{G_e - p}{p(1 - p)}\,\log Z(G)\right]
\]
where rewriting the sum over the deterministic edge set $\mathcal{E}$ allows us to apply linearity of expectation. Now fix $e \in \mathcal{E}$, and let $G^{+e}$ and $G^{-e}$ denote the hypergraphs obtained from $G$ by setting $G_e = 1$ and $G_e = 0$, respectively (leaving the remaining edges $G_{-e}$ unchanged). Conditioned on $(M^*, G_{-e})$ on the event $\{e \notin M^*\}$, the indicator $G_e \sim \mathrm{Bern}(p)$ is independent of $(M^*, G_{-e})$. Applying the Bernoulli identity $\mathbb{E}\!\left[\frac{G_e - p}{p(1-p)}\,f(G_e)\right] = f(1) - f(0)$ to $f(G_e) = \log Z(G)$ yields
\[
\mathbb{E}_{\mathbb{P}_p}\!\left[\mathbf{1}_{\{e \notin M^*\}}\,\frac{G_e - p}{p(1-p)}\,\log Z(G)\right]
= \mathbb{E}_{\mathbb{P}_p}\!\left[\mathbf{1}_{\{e \notin M^*\}}\,\log\frac{Z(G^{+e})}{Z(G^{-e})}\right]
\]
which is well-defined since $M^* \subseteq G^{-e}$ on $\{e \notin M^*\}$, guaranteeing $Z(G^{-e}) \ge 1$. The feasible matchings of $G^{+e}$ that avoid $e$ are precisely the feasible matchings of $G^{-e}$. Since the posterior over $M^*$ given $G^{+e}$ is uniform over all feasible matchings in $G^{+e}$,
\[
\frac{Z(G^{-e})}{Z(G^{+e})} = 1 - \pi_e(G^{+e})
\]
and therefore $\log\frac{Z(G^{+e})}{Z(G^{-e})} = -\log\bigl(1 - \pi_e(G^{+e})\bigr)$. Since $G_e \sim \mathrm{Bern}(p)$ is independent of $(M^*, G_{-e})$ on $\{e \notin M^*\}$ and $G^{+e} = G$ whenever $G_e = 1$, inserting $\frac{1}{p}\mathbf{1}_{\{G_e = 1\}}$ lets us replace $G^{+e}$ with $G$:
\[
\mathbb{E}_{\mathbb{P}_p}\!\left[\mathbf{1}_{\{e \notin M^*\}}\bigl(-\log(1 - \pi_e(G^{+e}))\bigr)\right]
= \frac{1}{p}\,\mathbb{E}_{\mathbb{P}_p}\!\left[\mathbf{1}_{\{e \notin M^*\}}\,\mathbf{1}_{\{G_e = 1\}}\bigl(-\log(1 - \pi_e(G))\bigr)\right]
\]
Conditioning on $G$ replaces $\mathbf{1}_{\{e \notin M^*\}}$ by $1 - \pi_e(G)$ (with $0\log 0 := 0$), and $\mathbf{1}_{\{G_e=1\}}$ can be dropped since $\pi_e(G)=0$ when $G_e=0$. Combining $(1)$ and $(2)$ using $n = \sum_{e \in \mathcal{E}} \pi_e(G)$:
\[
-\frac{d}{dp} D_n(p) = \frac{1}{p}\mathbb{E}_{\mathbb{P}_p}\!\left[\sum_{e \in \mathcal{E}} \Big(\pi_e(G) + \big(1 - \pi_e(G)\big)\log\big(1 - \pi_e(G)\big)\Big)\right]
\]
Using the Taylor inequality $x + (1-x)\log(1-x) \ge \frac{1}{2}x^2$ for $x \in [0,1]$, we have
\[
-\frac{d}{dp} D_n(p) \ge \frac{1}{2p}\mathbb{E}_{\mathbb{P}_p}\!\left[\sum_{e \in \mathcal{E}} \pi_e(G)^2\right] = \frac{n}{2p} A_n(p)
\]

\subsection{The unipartite model}
\label{app:unipartite-case}

On a single set of \(kn\) vertices, choose the planted matching
uniformly among all partitions into \(n\) sets of size \(k\), and
include each remaining \(k\)-set independently with probability \(p_n\).
The first-moment argument has the same starting point: an alternative
that replaces \(t\) planted edges must repartition their \(kt\) vertices. There are \((kt)!/((k!)^t t!)\) such partitions, overcounting those that retain at least one planted edge. The change-of-measure
identity also carries over cleanly; since every feasible perfect matching is
equally likely to be the plant given the unweighted graph, we again have $\frac{d\plant(G)}{d\nulll(G)} = \frac{Z(G)}{\mathbb{E}_{\nulll}[Z(G)]}$. These simple
observations give a route to recovery and converse bounds in the unipartite model. Extending the joint-degree refinement, however, requires analyzing the degrees of \(k\) vertices on a common edge.

\begin{figure}[htbp]
    \centering
    \begin{tikzpicture}[
  line cap=round, line join=round,
  vertex/.style={circle,fill=black,inner sep=2.1pt},
  planted/.style={draw=red!82!black,fill=red!5,line width=1.15pt},
  noise/.style={draw=blue!62!black,fill=blue!3,line width=0.85pt,
    preaction={draw=white,line width=2.5pt,fill=none}},
  every node/.style={font=\small}
]

\def\triple#1#2#3#4{%
  \path let \p1=(#2), \p2=(#3), \p3=(#4) in
    coordinate (h) at ({(\x1+\x2+\x3)/3},{(\y1+\y2+\y3)/3});
  \path[#1]
    (#2) .. controls ($(#2)!0.62!(h)$) and ($(#3)!0.62!(h)$) .. (#3)
         .. controls ($(#3)!0.62!(h)$) and ($(#4)!0.62!(h)$) .. (#4)
         .. controls ($(#4)!0.62!(h)$) and ($(#2)!0.62!(h)$) .. cycle;
}

\foreach \i in {0,...,5} {
  \pgfmathsetmacro{\angle}{90-60*\i}
  \coordinate (a\i) at ({\angle-17}:3.30);
  \coordinate (b\i) at ({\angle+17}:3.30);
  \coordinate (c\i) at (\angle:1.85);
}

\foreach \i/\j in {0/1,1/2,2/3,3/4,4/5,5/0} {
  \triple{noise}{a\i}{b\j}{c\j}
}

\triple{noise}{b0}{c0}{c5}
\triple{noise}{b2}{c2}{c1}
\triple{noise}{b4}{c4}{c3}

\triple{noise}{c0}{c2}{c4}
\triple{noise}{c1}{c3}{c5}

\foreach \i in {0,...,5} {
  \triple{planted}{a\i}{b\i}{c\i}
}

\foreach \i in {0,...,5}
  \foreach \letter in {a,b,c}
    \node[vertex] at (\letter\i) {};

\end{tikzpicture}
    \caption{A planted perfect matching (red) and noise hyperedges (blue) on a single vertex set.}
\end{figure}
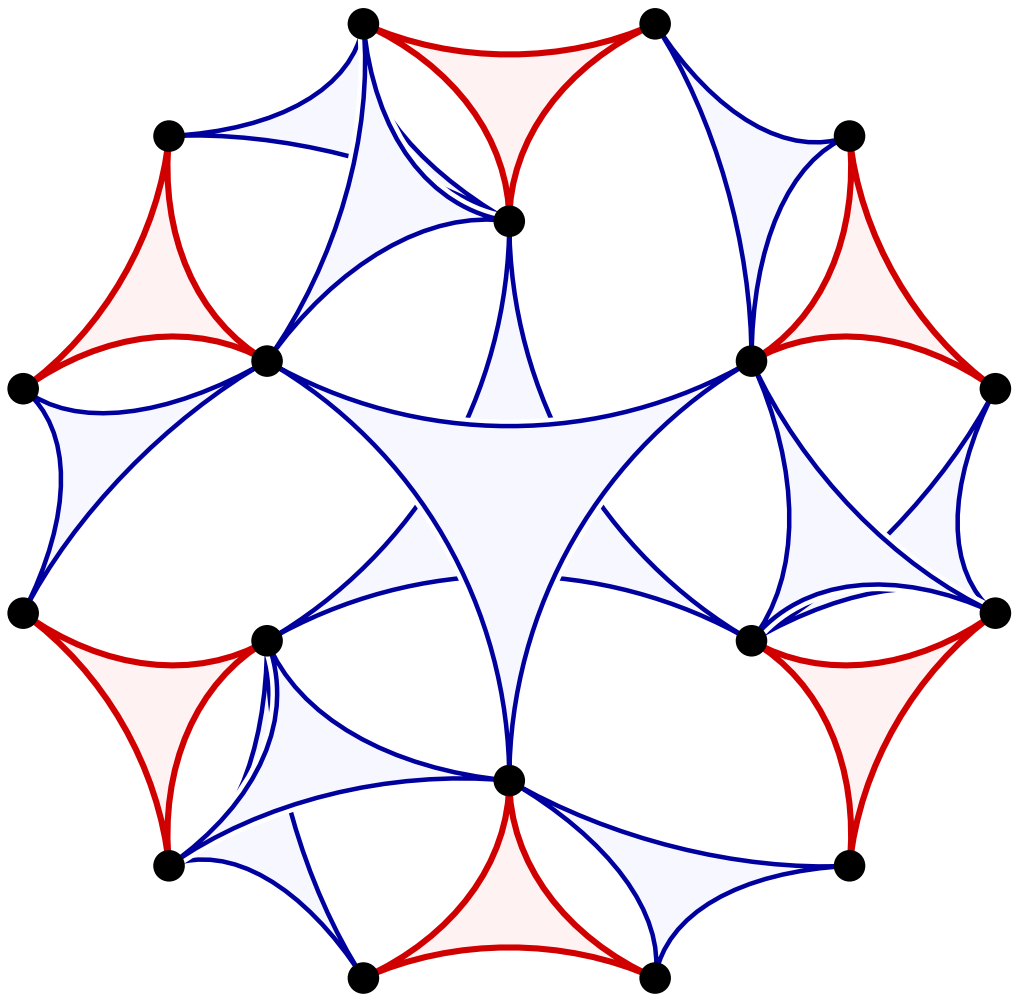

\end{document}